\documentclass[11pt,reqno]{amsart}
\usepackage[T1]{fontenc}
\usepackage{lmodern,microtype,mathtools,amssymb}
\usepackage[margin=1.1in]{geometry}
\usepackage{xcolor}
\usepackage[colorlinks=true,linkcolor=blue,citecolor=blue]{hyperref}

\numberwithin{equation}{section}
\newtheorem{theorem}{Theorem}[section]
\newtheorem{proposition}[theorem]{Proposition}
\newtheorem{lemma}[theorem]{Lemma}
\newtheorem{corollary}[theorem]{Corollary}

\newcommand{\Ad}{\operatorname{Ad}}
\newcommand{\HH}{\mathbb H}
\newcommand{\II}{\mathcal I}
\newcommand{\PP}{\mathcal P}
\newcommand{\RR}{\mathbb R}
\newcommand{\XX}{\mathbb{X}}
\newcommand{\arccosh}{\operatorname{arcosh}}
\newcommand{\cD}{\mathcal D}
\newcommand{\cR}{\mathcal R}
\newcommand{\cV}{\mathcal V}
\newcommand{\dd}{\,\mathrm d}
\newcommand{\dnu}{\dd\nu}
\newcommand{\eps}{\varepsilon}
\newcommand{\ind}{\mathbf 1}
\newcommand{\supp}{\operatorname{supp}}
\allowdisplaybreaks[2]

\title[The fourth moment of Hecke--Maass forms]
{The random wave conjecture for the fourth moment of Hecke--Maass forms}

\author{Tengyou Zhu}

\address{Data Science Institute, Shandong University, Jinan, Shandong 250100, China}

\email{tengyou.zhu@sdu.edu.cn}

\date{}



\begin{document}

\begin{abstract}
We establish an asymptotic formula for the fourth moment of Hecke--Maass cusp forms 
on the modular surface as the Laplace eigenvalue tends to infinity. 
This asymptotic holds for every fixed bounded continuous weight and 
confirms the fourth moment prediction of Berry's random wave model.
\end{abstract}

\maketitle

\setcounter{tocdepth}{1}
\vspace{-10pt}
\tableofcontents
\vspace{\baselineskip}
\vspace{-10pt}

\section{Introduction}\label{sec:intro}

\subsection{The fourth moment}

The value distribution of Hecke--Maass cusp forms for the full
modular group is a central problem in analytic number theory
and quantum chaos.
Let $\HH$ be the upper half-plane $\{z=x+iy:x\in\RR,\ y>0\}$ with
hyperbolic measure ${\dd\mu(z)=\dd x\dd y/y^2}$. The modular group
$\Gamma=\mathrm{SL}_2(\mathbb Z)$ acts on $\HH$ by fractional
linear transformations. The modular surface
$\XX=\Gamma\backslash\HH$ is noncompact and has area $\pi/3$.
We equip $\XX$ with the probability measure
${\dnu(z)=\frac{3}{\pi}\dd\mu(z)=\frac{3\dd x\dd y}{\pi y^2}}$
and~write
\[
 \langle f,g\rangle
 =\int_{\XX}f(z)\overline{g(z)}\dnu(z)
 =\frac3\pi\int_{\XX}f(z)\overline{g(z)}\dd\mu(z),
 \qquad
 \|f\|_p=\|f\|_{L^p(\XX,\nu)}.
\]
The hyperbolic Laplacian
$\Delta=-y^2\left(\frac{\partial^2}{\partial x^2}+\frac{\partial^2}{\partial y^2}\right)$ has both discrete and
continuous spectrum. The discrete subspace of $L^2(\XX,\nu)$
has an orthonormal basis consisting of the constant function $1$
and real Hecke--Maass cusp forms $\{u_j\}$. Each $u_j$ is a
joint eigenfunction of $\Delta$ and all Hecke operators, decays
exponentially at the cusp, and is either even or odd under the
reflection $z\mapsto-\overline z$.

Let $f$ be a Hecke--Maass cusp form of either parity with
$\|f\|_2=1$ and $\Delta f=(1/4+T^2)f$, $T\ge2$.
We choose the phase of $f$ so that $f$ is real, as we may by
multiplicity one.

Berry's random wave model \cite{Be} suggests that the values of
$f$ on a fixed compact subset of $\XX$ of positive area should
be asymptotically Gaussian as the Laplace eigenvalue tends to
infinity. More precisely, one expects the moments of $f$ with
respect to normalized area on such a set to approach those of
a standard Gaussian random variable.

The fourth moment is of particular interest from the point of
view of analytic number theory. In the spectral expansion of
$\|f^2\|_2^2$, the constant eigenfunction contributes
$|\langle f^2,1\rangle|^2=1$. By Watson's triple product formula
\cite[Theorem~3]{W}, the cuspidal contribution is a weighted sum
of the products of central values
$L(1/2,u_j)L(1/2,u_j\times\operatorname{sym}^2 f)$
over the even $u_j$ (see \cite[(2.4)]{BK}). Assuming the generalized
Lindel\"of hypothesis, Buttcane and Khan \cite[Theorem~1.1]{BK}
proved the predicted asymptotic over the whole modular surface
with an error of $O(T^{-\delta})$ for some $\delta>0$.

In this paper we prove the fourth moment conjecture
unconditionally. More generally, we allow an arbitrary fixed
bounded continuous weight. Our main result is the following.

\begin{theorem}\label{goal}
For every fixed bounded continuous function $\psi$ on $\XX$, we have
\[
 \int_{\XX} \psi(z) f(z)^4\dnu(z)
   =3\int_{\XX}\psi(z)\dnu(z)+o_\psi(1),
 \qquad\text{as } T\to\infty.
\]
In particular,
\[
 \int_{\XX} f(z)^4\dnu(z)
   =3+o(1),
 \qquad\text{as } T\to\infty.
\]
\end{theorem}

By weak convergence, Theorem~\ref{goal} extends to every bounded Borel
function $\psi$ that is continuous $\nu$-almost everywhere. Thus for
any fixed Borel set $\mathcal D\subset\XX$ with $\nu(\partial\mathcal D)=0$, we have
\[
 \int_{\mathcal D}f(z)^4\dnu(z)=3\nu(\mathcal D)+o_{\mathcal D}(1).
\]

\subsection{Gaussian moments on the modular surface}

The random wave conjecture can be formulated in terms of
Gaussian moments (see Humphries \cite[Conjecture~1.1]{Hu}).
For smooth weights, Hua, Huang and Li
\cite[Conjecture~1.1 and Remark~1.2]{HHL} conjecture that for
each fixed integer $k\ge1$ and $\psi\in C_c^\infty(\XX)$,
\begin{samepage}
\[
 \int_{\XX}\psi(z)f(z)^k\dnu(z)
 =c_k\int_{\XX}\psi(z)\dnu(z)+o_{\psi,k}(1),
 \qquad\text{as } T\to\infty,
\]
where $c_k$ is the $k$th Gaussian moment (see also Huang and Li
\cite[Conjecture~1]{HL}),
\[
 c_k=\frac1{\sqrt{2\pi}}\int_{\RR}u^k e^{-u^2/2}\dd u
 =\begin{cases}
   (k-1)!!,& k\ \text{even},\\
   0,& k\ \text{odd}.
 \end{cases}
\]
\end{samepage}

For $k=1$ and any integer $A\ge1$, repeated integration by parts shows that
\[
 \int_{\XX}\psi(z)f(z)\dnu(z)
 =\frac{1}{(1/4+T^2)^A}
   \int_{\XX}(\Delta^A\psi)(z)f(z)\dnu(z)
 \ll_{\psi,A}T^{-2A}.
\]
The case $k=2$, predicted by the quantum unique ergodicity
conjecture of Rudnick and Sarnak \cite{RS}, was proved by
Lindenstrauss \cite{Li} and Soundararajan \cite{S}.
Recently, Huang \cite{H}, Thorner \cite{Th} and Zenz \cite{Ze} independently
obtained logarithmic savings.

For $k=3$, Watson \cite[Theorem~5]{W} proved
$\int_{\XX}f(z)^3\dnu(z)\ll_\eps T^{-1/6+\eps}$. The integral vanishes
for odd $f$. For smooth compactly supported weights, Huang
\cite[Theorem~1.1]{HC} proved
\[
 \int_{\XX}\psi(z)f(z)^3\dnu(z)\ll_{\psi,\eps}T^{-1/12+\eps}.
\]
Guo \cite[Theorem~1.12]{Guo} improved the exponent to $-1/6+\eps$.
Huang and Li \cite[Theorem~1.1]{HL} estimated the variance of the
unweighted cubic moment in short spectral intervals.

For $k=4$ and $\psi=1$, this is the $L^4$-norm problem.
Blomer, Khan and Young \cite[Conjecture~1.3]{BKY} formulated the
fourth moment conjecture in this case, and Huang \cite[\S1.1]{HC}
stated it for smooth compactly supported weights.

Humphries and Khan \cite[Theorem~1.9]{HK} proved an unconditional
asymptotic formula for a family of dihedral Maass forms of fixed level.
For level one, they obtained $\|f\|_4\ll_\eps T^{3/152+\eps}$ by
spectral reciprocity \cite[Theorem~1.1]{HKp}. Exploiting the oscillation
of the $K$-Bessel function, Ki \cite[Theorem~1]{Ki} proved
$\|f\|_4\ll_\eps T^\eps$.

\looseness=-1
Under the generalized Riemann hypothesis and the generalized
Ramanujan conjecture, Hua, Huang and Li \cite[Theorem~1.6]{HHL}
proved that $\int_{\XX}f(z)^2g(z)^2\dnu(z)=1+o(1)$ for orthogonal real
Hecke--Maass cusp forms $f,g$ of mean square one as the larger
spectral parameter tends to infinity.

Theorem~\ref{goal} proves the weighted moment conjecture for $k=4$.
To pass from compactly supported to bounded continuous weights, we
prove in Section~\ref{sec:cusp} that for every $Y_0\ge2$
\[
 \limsup_{T\to\infty}
 \int_{\substack{0\le x<1\\ y>Y_0}}|f(z)|^4\dnu(z)\ll Y_0^{-1}.
\]

\subsection{A mean square estimate for shifted convolution sums}

Let $\lambda_f(n)$ be the Hecke eigenvalues of $f$, so that
$T_n f=\lambda_f(n)f$ and $\lambda_f(1)=1$ with the normalization
of Section~\ref{sec:geom}. In terms of the adjoint $L$-function
$L(s,\Ad f)=L(s,\operatorname{sym}^2 f)$, define
\[
 \widetilde{\lambda}_f(n)=\begin{cases}
       \displaystyle\frac{\lambda_f(n)}{\sqrt{L(1,\Ad f)}} & (n\ge1),\\[6pt]
       0 & (n\le0).
      \end{cases}
\]
For $y>0$
and $n\in\mathbb Z$, let
\[
 \widehat f_y(n)=\int_0^1 f(x+iy)e(-nx)\dd x.
\]
Applying Parseval's identity to $|f|^2$ along the closed
horocycle at height $y$, we obtain
\begin{align*}
 \int_0^1|f(x+iy)|^4\dd x
 &=\sum_{h\in\mathbb Z}\left|\int_0^1 |f(x+iy)|^2e(-hx)\dd x\right|^2\\
 &=\sum_{h\in\mathbb Z}\left|\sum_{n\in\mathbb Z}
        \widehat f_y(n+h)\overline{\widehat f_y(n)}\right|^2.
\end{align*}
For $n,n+h>0$, the Fourier expansion in
Section~\ref{sec:fouriernorm} shows that
\[
 \widehat f_y(n+h)\overline{\widehat f_y(n)}
 =\frac{\pi y}{3T}(1+e^{-2\pi T})\widetilde{\lambda}_f(n)\widetilde{\lambda}_f(n+h)
 W\left(\frac{2\pi ny}{T}\right)W\left(\frac{2\pi(n+h)y}{T}\right).
\]
In the oscillatory range, we linearize the difference of the
two Bessel phases on a short interval $I$. This introduces
a factor $e(a_Ihn)$, while Fourier inversion contributes
$e(b_In)$. We therefore need a mean square estimate in $h$
with $a_I$ and $b_I$ fixed.

\begin{theorem}\label{thm:joint}
Let $c\ge1$. Assume $H$ is sufficiently large in terms of $c$
and that
\begin{equation}\label{range}
 H\le D\le cT,\qquad D\ge T^{0.4},\qquad T(\log H)^{-c}\le HD\le T(\log H)^c.
\end{equation}
Let $I$ run over pairwise disjoint half-open intervals in
$[1,cT]$, each of length $D$ except possibly the first and last,
which may be shorter. For each $I$, choose $a_I,b_I\in\RR$
independently of $h$, subject to $|a_I|HD\le(\log H)^c$.
Then, uniformly in these choices, we have
\begin{equation}\label{eq:joint}
 \frac1{HDT}\sum_I\sum_{H\le h<2H}
 \left|\sum_{n\in I}\widetilde{\lambda}_f(n)\widetilde{\lambda}_f(n+h)e\big((a_I h+b_I)n\big)\right|^2
 \ll_c (\log H)^{-1.04}.
\end{equation}
\end{theorem}

In Section~\ref{sec:rect}, we use the uniformity in $b_I$
and sum \eqref{eq:joint} over dyadic $H$ starting at a fixed
$H_0$, independent of $T$.

\subsection{Outline of the proof}\label{sec:outline}

For $y\asymp Y$, let $N=T/Y$ and $z_v=2\pi vy/T$. The Fourier
expansion is effectively of length $O(N)$ by the exponential
decay of $W(z)$ for $z\ge2$. For $0<z_n<1$ and
$T(1-z_n)^{3/2}\gg1$, the phases in \eqref{wkb} are
\[
 F(n)=\sigma T\Psi(z_n),\qquad
 z\Psi'(z)=-\sqrt{1-z^2},\qquad \sigma=\pm1 .
\]
Consider the fourth moment of the sum over $n>0$ for one sign.
Integration in $x$ imposes $n_1+n_2=n_3+n_4$. Off the diagonal,
up to permutation and conjugation, the four indices are
\[
 (n_1,n_2,n_3,n_4)=(n+h,n+d,n,n+h+d),\qquad h,d>0 .
\]
With $\phi_h(v)=F(v+h)-F(v)$, the phase is
\[
 \phi_h(n)-\phi_h(n+d)
 =-\int_0^h\int_0^d F''(n+u+v)\dd v\dd u .
\]
Suppose that $1-z_v\asymp r$ at all four indices. Since
$y\frac{\partial F}{\partial y}(v)=-\sigma T\sqrt{1-z_v^2}$, we have
\[
 \Big|y\frac{\partial}{\partial y}(\phi_h(n)-\phi_h(n+d))\Big|
 \asymp \frac{Thd}{N^2r^{3/2}}=\frac{hd}{rM},
 \qquad M=\frac{N^2\sqrt r}{T}.
\]
The range of $\log y$ has length $O(r)$. Integrating by
parts as in Section~\ref{sec:rectangle-identity}, we obtain for any $B>0$
\[
 K(n,h,d)\ll_B(1+hd/M)^{-B}.
\]
By symmetry and a smooth dyadic partition it suffices to
consider $H/2<h<2H$ and $d>H/2$. The effective length of
the $d$-sum is $M/H$. For large $H$, we therefore use a common partition
of the $n$-sum into intervals $I$ of length
$D=M(\log H)^{0.001}/H$.

We bound the terms with $D<H$ or small $n$
in absolute value. For each remaining $I$, the phase $F$ is
smooth throughout $I+[0,2H]$ at every contributing height.
Writing $m_I$ for the midpoint of $I$, we have
\begin{align*}
 \phi_h(n)-\phi_h(m_I)
 &=\int_{m_I}^n\int_0^h F''(v+u)\dd u\dd v\\
 &=2\pi ah(n-m_I)+O\left(HD^2\sup_{I+[0,2H]}|F^{(3)}|\right),
 \qquad a=\frac{F''(m_I)}{2\pi}.
\end{align*}
At each height $a$ is independent of $h$. Fourier inversion
in $d$ supplies the frequency $b_I$. Let $B_H$ denote the
contribution of the shifts $H/2<h<2H$. For $H\ge H_1$ with $H_1$
sufficiently large in terms of $Y,r$, we deduce from \eqref{eq:joint},
as in \eqref{sixfour}, that
\[
 |B_H|\ll\frac{HDT}{N^2}(\log H)^{-1.04}
       =\sqrt r\,(\log H)^{-1.039}.
\]
Summing over dyadic $H$ gives
\[
 \sum_{H\ge H_1}|B_H|
 \ll\sqrt r\sum_{H\ge H_1}(\log H)^{-1.039}
 \ll\sqrt r\,(\log H_1)^{-0.039}.
\]

For $0<h<2H_1$, we use arithmetic quantum unique ergodicity
on the unit tangent bundle. In Section~\ref{sec:micro}, we show
that for fixed $h\in\mathbb Z$ and $w\in C_c((0,\infty))$,
\[
 \lim_{T\to\infty}\frac1T\sum_{n\ge1}
 \widetilde{\lambda}_f(n)\widetilde{\lambda}_f(n+h)w(n/T)
 =\ind_{h=0}\frac6{\pi^2}\int_0^\infty w(p)\dd p .
\]
Thus $B_H=o(1)$ for each fixed $H<H_1$ (see \eqref{sixsix}), and
\[
 \limsup_{T\to\infty}\sum_H |B_H|
 \le\sum_{H<H_1}\limsup_{T\to\infty}|B_H|
      +O\big(\sqrt r\,(\log H_1)^{-0.039}\big)
 \longrightarrow0,\qquad\text{as } H_1\to\infty.
\]

We turn to the proof of Theorem~\ref{thm:joint}. Let
\[
 \PP_H=\{p\text{ prime}:(\log H)^{0.36}\le\log p\le(\log H)^{0.99}\}
\]
and, for $n\ge1$, define
\[
 \omega_H(n)=\sum_{\substack{p\in\PP_H\\p\mid n}}1,\qquad
 \widetilde{\lambda}_f^+(n)=\widetilde{\lambda}_f(n)\ind_{\omega_H(n)>0},\qquad
 \widetilde{\lambda}_f^-(n)=\widetilde{\lambda}_f(n)\ind_{\omega_H(n)=0}.
\]
Extend both sequences by zero for $n\le0$. We have
\[
 \widetilde{\lambda}_f(n)\widetilde{\lambda}_f(n+h)=\widetilde{\lambda}_f^-(n)\widetilde{\lambda}_f^-(n+h)+\widetilde{\lambda}_f^+(n)\widetilde{\lambda}_f(n+h)+\widetilde{\lambda}_f^-(n)\widetilde{\lambda}_f^+(n+h).
\]
For the first term, we sieve in $n$ and then in $h$ with $n$
fixed. Interpolating between the moments of orders $1$ and $39/10$
in Section~\ref{sec:sieve}, we obtain
\[
 \frac1{HDT}\sum_I\sum_{H\le h<2H}
 \left(\sum_{n\in I}
 |\widetilde{\lambda}_f^-(n)\widetilde{\lambda}_f^-(n+h)|\right)^2
 \ll_c (\log H)^{-119763/114550}\ll_c(\log H)^{-1.04}.
\]
For the remaining two terms, we use
\[
 e\big((a_I h+b_I)n\big)
 =e\left(b_I n-\frac{a_I n^2}{2}\right)
  e\left(\frac{a_I(n+h)^2}{2}\right)e\left(-\frac{a_I h^2}{2}\right).
\]
Let $x_I=\inf I$. On each interval $U\subset I+[0,2H]$
of length $J=H(\log H)^{-c-404}$, we have
\[
 \sup_{m,n\in U}|a_I((m-x_I)^2-(n-x_I)^2)|
 \ll |a_I|DJ\le(\log H)^{-404}.
\]
Linearizing the two quadratic phases and applying Parseval's
identity as in Section~\ref{sec:joint}, we are led to bound
\[
 \sum_I\sum_{U\in\mathcal U_I}
 \left|\sum_{n\in U}\widetilde{\lambda}_f^+(n)e(\alpha_I n)\right|.
\]
The supremum in \eqref{joint:parseval} is outside the sum over $U$.
Thus the same frequency $\alpha_I$ occurs on all the disjoint
intervals $U\in\mathcal U_I$.

Suppose this sum is large. Truncation and Fourier inversion
reduce the problem to a $1$-bounded multiplicative function.
Extracting a prime divisor in $\PP_H$ and applying Cauchy's
inequality, we obtain many relations of the form
\[
 |qx_I-px_{I'}|\ll PD,\qquad
 \|p\alpha_I-q\alpha_{I'}\|\le P H^{-1+o(1)},\qquad p,q\asymp P.
\]
The density of these
relations may be as small as a negative power of $\log H$.
Adapting Pilatte's argument \cite{P} to this range, we find
a subfamily on which
\[
 \left\|\alpha_I-\frac{a}{q_0}-\frac{t}{2\pi x_I}\right\|
 \le H^{-1+o(1)},\qquad
 1\le q_0\le H^{o(1)},\qquad |t|\le TH^{o(1)}
\]
with $a,q_0,t$ common to the subfamily. Choosing a representative
of $\alpha_I$ modulo one as in Section~\ref{sec:common}, we have
\[
 e(\alpha_I n)=e_{q_0}(an)n^{it}e(\varphi_I(n)),\qquad
 \varphi_I'(x)=\alpha_I-\frac{a}{q_0}-\frac{t}{2\pi x}
 \ll H^{-1/2}\quad(x\in I),
\]
where $\varphi_I(x)=(\alpha_I-a/q_0)x-\frac{t}{2\pi}\log x$.
Truncated inclusion-exclusion for $\omega_H(n)=0$ enlarges the
denominator by at most $H^{o(1)}$. The estimate for twisted sums
in Section~\ref{sec:geom} then contradicts the lower bound on
this subfamily.

The diagonal terms involve sums of $|\widetilde{\lambda}_f(n)|^2$
over intervals of length $O(rN)$. We estimate these sums in two
ways. First, we average $|f|^2$ over heights just below the turning
points $T/(2\pi n)$. The substitution $z\mapsto-1/z$ brings this
average to heights comparable to $Y^{-1}$, where the nonzero Fourier
coefficients of $|f|^2$ can be bounded by the shifted sums of
Section~\ref{sec:sieve}. A second estimate follows by grouping the
small prime factors of $n$ according to the size of their product.
With $\mathfrak D$ as in \eqref{sie:defect}, the two estimates
contain the factors $e^{-\mathfrak D}$ and $e^{3\mathfrak D/4}$,
respectively. Interpolation eliminates both factors and leads to
the truncations in \eqref{tailV}. By \eqref{eq:gsq} for the
diagonal terms and \eqref{sixsix} for the remaining terms, we may
further restrict $2\pi ny/T$ to a compact subinterval of $(0,1)$
for $n>0$.

Finally, for $p=n/T>0$, the direction of oscillation is
\[
 y\nabla_{x,y}\big(2\pi px+\sigma\Psi(2\pi py)\big)
 =\big(2\pi py,-\sigma\sqrt{1-(2\pi py)^2}\big).
\]
Conjugation reverses this unit vector. At a stationary point
the four vectors sum to zero, so they occur in opposite pairs.
For distinct pairs, \eqref{weak} leaves only the term in which
both shifts vanish. The terms with coincident directions contribute
$o(1)$ as the partition in $p$ is refined. Each of the three
pairings thus contributes $\int_{\XX}\psi(z)\dnu(z)$ (Section~\ref{sec:pair}).

\medskip
\noindent\textbf{Notation.}
We write $e(t)=\exp(2\pi it)$, $e_q(t)=e(t/q)$ and
$\|t\|=\min_{m\in\mathbb Z}|t-m|$. For a Schwartz function $u$ on $\RR$,
we normalize the Fourier transform and its inverse by
\[
 \widehat u(\xi)=\int_\RR u(t)e(-\xi t)\dd t,\qquad
 u(t)=\int_\RR \widehat u(\xi)e(\xi t)\dd\xi .
\]
For $v\in C^\infty(\RR/\mathbb Z)$, the Fourier coefficients and Fourier series are given by
\[
 \widehat v(n)=\int_0^1 v(t)e(-nt)\dd t,\qquad
 v(t)=\sum_{n\in\mathbb Z}\widehat v(n)e(nt).
\]
We denote the indicator of $E$ by $\ind_E$ and write $h\sim H$
for $H\le h<2H$. Unless otherwise specified, dyadic variables
run over powers of two.

Let $\Gamma_\infty$ be the stabilizer of $\infty$ in $\Gamma$. We write $\dnu(z)=\dd x\,\dnu_y$ with
$\dnu_y=3\dd y/(\pi y^2)$. Unless otherwise indicated, for any measurable
subset $E$ of $\HH$, $\XX$ or $(\RR/\mathbb Z)\times(0,\infty)$ we set
\[
 \|F\|_{L^p(E)}=\left(\int_E |F(z)|^p\dnu(z)\right)^{1/p}
 \quad(1\le p<\infty).
\]
We write $\|F\|_p$ when the domain and measure are clear.

Implied constants may depend on the fixed smooth weights and the
indicated parameters.

\section{The Fourier expansion and estimates for the coefficients}\label{sec:pre}

\subsection{Estimates for Hecke eigenvalues}

The Hecke eigenvalues are multiplicative. For every prime $p$, we have
\[
 \lambda_f(p^j)=\lambda_f(p)\lambda_f(p^{j-1})-\lambda_f(p^{j-2})
 \qquad (j\ge2),
\]
and the Kim--Sarnak bound \cite[Appendix~2]{KS} implies
\[
 |\lambda_f(p^j)|\le(j+1)p^{j\theta},\qquad\theta=7/64\qquad (j\ge1).
\]

\begin{lemma}\label{lem:primebounds}
For any fixed $C'>0$, we have
\begin{samepage}
\begin{subequations}\label{prime}
\begin{equation}\label{prime:a}
 \sum_{p\le T}\frac{|\lambda_f(p)|^2-1}{p}
 \le\log L(1,\Ad f)+O(1)
\end{equation}
and
\begin{equation}\label{prime:b}
 \sum_{p\le C'T^2}\frac{|\lambda_f(p)|^8\log p}{p}\ll_{C'}\log T.
\end{equation}
\end{subequations}
\end{samepage}
In particular,
\[
 L(1,\Ad f)^{-1}\ll\log T,\qquad
 |\widetilde{\lambda}_f(n)|\ll(\log T)^{1/2}d(n)n^\theta
 \qquad(n\ge1),
\]
where $d(n)$ is the divisor function.
\end{lemma}

\begin{proof}
Let $\pi_f$ be the representation attached to $f$.
The lift $\Pi=\operatorname{Sym}^4\pi_f$ of Kim \cite[Theorem~B]{KS}
is cuspidal by the criterion of Kim and Shahidi \cite[Theorem~3.3.7]{KSh}.
Each exception would give a nontrivial finite order self-twist of
$\pi_f$, $\Ad\pi_f$ or $\operatorname{Sym}^3\pi_f$. At level one the
twisting character is unramified at every finite prime and hence trivial.

We prove \eqref{prime:b} first. The archimedean parameters of $\Pi$ are
$0,\pm2iT,\pm4iT$, so its analytic conductor satisfies $C(\Pi)\ll T^4$.
For $\eta=1/\log(3T)$, the estimates of Soundararajan and Thorner
\cite[Lemmas~2.1 and~2.3]{ST} imply
\[
 \sum_p\sum_{k\ge1}\frac{\log p}{p^{k(1+\eta)}}
 \left|\sum_{j=1}^5\alpha_{p,j}^k\right|^2
 =-\frac{L'}{L}(1+\eta,\Pi\times\widetilde\Pi)
 \ll \eta^{-1}+\log T,
\]
where $\alpha_{p,j}$ are the Satake parameters of $\Pi$ at $p$.
For $k=1$, the inner sum is $\lambda_f(p^4)=\lambda_f(p)^4-3\lambda_f(p)^2+1$.
Since $p^\eta\ll_{C'}1$ for $p\le C'T^2$ and
$t^8\ll1+(t^4-3t^2+1)^2$ for real $t$, we obtain
\[
 \sum_{p\le C'T^2}\frac{|\lambda_f(p)|^8\log p}{p}
 \ll_{C'}\sum_{p\le C'T^2}\frac{\log p}p
       +\sum_p\frac{|\lambda_f(p^4)|^2\log p}{p^{1+\eta}}
 \ll_{C'}\log T.
\]

To prove \eqref{prime:a}, we retain a partial sum in the argument of
Hoffstein and Lockhart \cite[Proposition~1.1]{HoL}. For $\Re s>1$, let
\[
 F(s)=\zeta(s)L(s,\Ad f)
 =\zeta(2s)\sum_{n\ge1}\frac{|\lambda_f(n)|^2}{n^s}
 =\sum_{n\ge1}\frac{b(n)}{n^s}.
\]
Then $b(n)$ is nonnegative and multiplicative, with $b(p)=|\lambda_f(p)|^2$.
The residue of $F$ at $1$ is $L(1,\Ad f)>0$. Since $f$ is non-dihedral,
$L(s,\Ad f)$ has no real zero in $[\beta,1]$ for $\beta=1-c/\log T$
with $c>0$ sufficiently small \cite[p.~180]{GHL}. Hence $F(\beta)<0$.

Let $P=\prod_{p\le T}p$ and $E=\prod_{p\le T}(1+b(p)/p)$.
Since $b(p)\le 1+|\lambda_f(p)|^8$, we have by \eqref{prime:b}
and Mertens' formula
\[
 \frac1E\sum_{d\mid P}\frac{b(d)\log d}d
 =\sum_{p\le T}\frac{b(p)\log p}{p+b(p)}\ll\log T.
\]
As $E=\sum_{d\mid P}b(d)/d$, the terms with $d>T^B$ contribute
at most $E/2$ for any sufficiently large constant $B$.

By \cite[Lemma~1.2]{HoL}, $F(1/2+it)\ll T^A(1+|t|)^D$
for absolute constants $A,D$. Let $B>2A+2$ be sufficiently large
and write $X=T^B$. By positivity, we have
\[
 E\le 2\sum_{n\le X}\frac{b(n)}n
 \le 2e\sum_{n\ge1}\frac{b(n)}{n^\beta}\exp(-n/X).
\]
By Mellin inversion, we find that
\begin{align*}
 \sum_{n\ge1}\frac{b(n)}{n^\beta}\exp(-n/X)
 &=\frac1{2\pi i}\int_{(2)}F(s+\beta)\Gamma(s)X^s\dd s\\
 &=L(1,\Ad f)\Gamma(1-\beta)X^{1-\beta}
   +F(\beta)+O(T^AX^{1/2-\beta}).
\end{align*}
In the last step we shifted to $\Re s=1/2-\beta$, crossing
$1-\beta$ and $0$, and used Stirling's formula. Since
$F(\beta)<0$, $X^{1-\beta}=e^{Bc}$ and $\Gamma(1-\beta)\ll\log T$, we obtain
\[
 E\ll_B L(1,\Ad f)\log T+T^{A-B/2}\ll_B L(1,\Ad f)\log T,
\]
where $E\ge1$ allows us to absorb the error for large $T$.
By the Kim--Sarnak bound,
$\sum_p b(p)^2/p^2\ll\sum_p p^{-25/16}\ll1$, so
\[
 \sum_{p\le T}\frac{b(p)-1}p
 =\log E-\log\log T+O(1)\le\log L(1,\Ad f)+O(1).
\]
This proves \eqref{prime:a}. The remaining bounds follow from
$E\ge1$ and $|\lambda_f(n)|\le d(n)n^\theta$. Bounded $T$
is covered by the discreteness of the cuspidal spectrum.
\end{proof}

For each prime $p$ and $\Re s>2\theta$, let
\[
 D_p(s)=\sum_{j\ge0}\frac{|\lambda_f(p^j)|^2}{p^{js}}.
\]

\begin{lemma}\label{lem:weighted}
For each fixed $C'>0$, we have
\begin{equation}\label{sumharm}
 \sum_{n\le C'T}\frac{|\widetilde{\lambda}_f(n)|^2}{n}
 \le\frac{1}{L(1,\Ad f)}\prod_{p\le C'T}D_p(1)
 \ll_{C'}\log T.
\end{equation}
For every $\eps>0$, we also have, uniformly for $1\le N\le2T$,
\begin{equation}\label{arith}
 \sum_{n\le50N}|\widetilde{\lambda}_f(n)|^4\ll_\eps NT^\eps.
\end{equation}
\end{lemma}

\begin{proof}
For the primes above $T$, H\"older's inequality and
\eqref{prime:b} give
\[
 \sum_{T<p\le C'T}\frac{|\lambda_f(p)|^2}{p}
 \le\left(\frac1{\log T}\sum_{p\le C'T}
                \frac{|\lambda_f(p)|^8\log p}{p}\right)^{1/4}
    \left(\sum_{T<p\le C'T}\frac1p\right)^{3/4}
 \ll_{C'}1.
\]
By the Kim--Sarnak bound, $D_p(1)=1+|\lambda_f(p)|^2/p+O(p^{-25/16})$.
From \eqref{prime:a} and Mertens' formula we deduce
\[
 \log\prod_{p\le C'T}D_p(1)
 \le\sum_{p\le T}\frac{|\lambda_f(p)|^2-1}{p}
     +\log\log T+O_{C'}(1)
 \le\log L(1,\Ad f)+\log\log T+O_{C'}(1).
\]
Expanding the product and retaining only $n\le C'T$ proves
\eqref{sumharm}.

To prove \eqref{arith}, we use Cauchy's inequality and \eqref{prime:b} to obtain
\[
 \sum_{p\le100T}\frac{|\lambda_f(p)|^4}{p}
 \le\left(\sum_{p\le100T}\frac{|\lambda_f(p)|^8\log p}{p}\right)^{1/2}
     \left(\sum_p\frac1{p\log p}\right)^{1/2}\ll\sqrt{\log T}.
\]
The Kim--Sarnak bound for higher prime powers implies
\[
 \sum_p\sum_{j\ge2}\frac{|\lambda_f(p^j)|^4}{p^j}
 \ll\sum_p p^{-2+8\theta}=\sum_p p^{-9/8}\ll1.
\]
As $50N\le100T$, we obtain by Lemma~\ref{lem:primebounds}
\begin{align*}
 \sum_{n\le50N}|\widetilde{\lambda}_f(n)|^4
 &\le\frac{50N}{L(1,\Ad f)^2}
   \prod_{p\le100T}\left(1+\sum_{j\ge1}\frac{|\lambda_f(p^j)|^4}{p^j}\right)\\
 &\ll N(\log T)^2\exp\big(O(\sqrt{\log T})\big).
\end{align*}
This proves \eqref{arith} for every $\eps>0$.
\end{proof}

\subsection{Normalization of the Fourier coefficients}\label{sec:fouriernorm}

The Fourier expansion of $f$ at infinity is
\[
 f(x+iy)=\sqrt y\sum_{n\ne0}\rho_f(n)K_{iT}(2\pi|n|y)e(nx).
\]
For $n\ge1$, the Hecke relations and the reality of $f$ imply
\[
 \rho_f(n)=\rho_f(1)\lambda_f(n)
 =\rho_f(1)\sqrt{L(1,\Ad f)}\,\widetilde{\lambda}_f(n),\qquad
 \rho_f(-n)=\overline{\rho_f(n)}.
\]
We normalize the Bessel function and the first Fourier coefficient by
\[
 W(z)=\sqrt T\,e^{\pi T/2}K_{iT}(Tz),\qquad
 c_f=\rho_f(1)\sqrt{L(1,\Ad f)}\,e^{-\pi T/2}.
\]
The Whittaker function in \cite[(19)]{B} satisfies
$W_{0,iT}(4\pi y)=2\sqrt y\,K_{iT}(2\pi y)$.
Applying \cite[(20)]{B} to the $L^2(\XX,\mu)$-normalized form
$(3/\pi)^{1/2}f$, we obtain
\[
 |\rho_f(1)|^2=\frac{2\pi\cosh(\pi T)}{3L(1,\Ad f)},\quad
 |c_f|^2=\frac{2\pi}{3}e^{-\pi T}\cosh(\pi T)
        =\frac{\pi}{3}(1+e^{-2\pi T}).
\]
By parity $c_f$ is real for even $f$ and purely imaginary for odd
$f$. For $n\ge1$, we have
\[
 \widehat f_y(n)=c_f\sqrt{\frac yT}\,\widetilde{\lambda}_f(n)
 W\left(\frac{2\pi ny}T\right),\qquad
 \widehat f_y(-n)=\overline{\widehat f_y(n)}.
\]

\subsection{Estimates for the Bessel function}\label{sec:bessel}

For $0<z<1$, define
\[
 G(z)=\sqrt{1-z^2},\qquad
 \Psi(z)=\int_z^1G(u)\frac{\dd u}{u}
        =\arccosh(1/z)-G(z).
\]
Then $z\Psi'(z)=-G(z)$. For $1-z\asymp r$ and $Tr^{3/2}\gg1$,
Dunster's expansion \cite[Theorem~4.1]{Du} and the Airy
asymptotics \cite[(9.7.9)--(9.7.10)]{DLMF} give
\begin{equation}\label{wkb}
 W(z)=\sqrt{2\pi}\,G(z)^{-1/2}\sin(T\Psi(z)+\pi/4)
           +O(T^{-1}r^{-7/4}).
\end{equation}
Let $X=(3T\Psi(z)/2)^{2/3}$ and $\zeta=-X/T^{2/3}$.
In this notation, the expansion of Dunster
\cite[(2.2), (4.12) and (4.16)]{Du} becomes
\[
 \sqrt{G(z)}\,W(z)=\frac{\sqrt2\,\pi X^{1/4}}{1-e^{-2\pi T}}
 \bigl(A(T,z)\operatorname{Ai}(-X)+B(T,z)\operatorname{Ai}'(-X)\bigr).
\]
Away from $z=1$, we have by \cite[(4.22)--(4.23),
(4.34)--(4.35)]{Du}
\[
 A(T,z)-1\ll T^{-2},\qquad
 B(T,z)\ll T^{-4/3}|\zeta|^{-1/2}.
\]
These bounds are uniform as $z\to0^+$, since both
$(z^2-1)^{-1/2}$ and $\Psi(z)^{-1}$ remain bounded there.
On a small fixed circle about $1$, $|\zeta|\asymp1$.
By analyticity and the maximum modulus principle
\cite[(4.37)--(4.39)]{Du}, $A(T,z)-1\ll T^{-2}$ and $B(T,z)\ll T^{-4/3}$
inside the circle. Thus $X^{1/2}|B(T,z)|\ll T^{-1}$ for $0<z<1$.
Since
\[
 \Psi(z)\ge\int_z^1\sqrt{1-u}\dd u=\tfrac23(1-z)^{3/2},\qquad
 X^{-3/2}=\frac{2}{3T\Psi(z)}\ll T^{-1}r^{-3/2},
\]
the assumption $Tr^{3/2}\gg1$ implies $X\gg1$. By the Airy asymptotics, we have
\[
 X^{1/4}\operatorname{Ai}(-X)
 =\pi^{-1/2}\sin(T\Psi(z)+\pi/4)+O(X^{-3/2}),\quad
 X^{1/4}\operatorname{Ai}'(-X)\ll X^{1/2}.
\]
Substituting these estimates into Dunster's formula, we find that
\[
 \sqrt{G(z)}\,W(z)
 =\sqrt{2\pi}\sin(T\Psi(z)+\pi/4)+O(X^{-3/2}+T^{-1}).
\]
Division by $\sqrt{G(z)}\asymp r^{1/4}$ proves \eqref{wkb}.

We treat the transition through $z=1$ in Section~\ref{sec:turn}.
For $z\ge2$, the integral representation \cite[(10.32.9)]{DLMF}
and the inequality $\cosh u\ge1+u^2/2$ give
\[
 |W(z)|\le\sqrt{\frac{\pi}{2z}}\,e^{-T(z-\pi/2)}
 \ll e^{-(1-\pi/4)Tz}.
\]

\subsection{Second moments and a comparison inequality}

We first integrate $|f|^2$ over a fixed strip to bound the sum
up to $C'T$. For shorter sums, we use Soundararajan's theorem.

\begin{lemma}\label{lem:seconds}
For any fixed $C'>0$, we have
\begin{samepage}
\begin{equation}\label{second}
 \sum_{n\le C'T}|\widetilde{\lambda}_f(n)|^2
 \ll_{C'}T.
\end{equation}
For $1\le U\le X$, we also have
\begin{equation}\label{squares}
 \sum_{n\le X/U}|\widetilde{\lambda}_f(n)|^2
 \ll \frac{1+\log U}{\sqrt U}\sum_{n\le X}|\widetilde{\lambda}_f(n)|^2.
\end{equation}
\end{samepage}
In particular, setting $X=T$, we obtain for $1\le U\le T$
\begin{equation}\label{eq:gsq}
 \sum_{n\le T/U}|\widetilde{\lambda}_f(n)|^2
 \ll T\,\frac{1+\log U}{\sqrt U}.
\end{equation}
\end{lemma}

\begin{proof}
Choose $a>0$ so that $4\pi C'a<1/2$. For
$1\le n\le C'T$ and $a\le y\le2a$, let
\[
 z_n=2\pi ny/T,\qquad \theta_n(y)=T\Psi(z_n)+\pi/4 .
\]
Then $z_n<1/2$, $G(z_n)\asymp1$ and $y\theta_n'(y)=-TG(z_n)$.
In particular,
\[
 \int_a^{2a}\frac{\cos(2\theta_n(y))}{G(z_n)}\frac{\dd y}{y}
 =-\frac1{2T}\int_a^{2a}\frac{1}{G(z_n)^2}
              \frac{\dd}{\dd y}\sin(2\theta_n(y))\dd y
 \ll T^{-1},
\]
since $G(z_n)^{-2}$ is increasing and bounded. Squaring
\eqref{wkb}, we obtain uniformly for $n\le C'T$
\begin{align*}
 \int_a^{2a}|W(z_n)|^2\frac{\dd y}y
 &=\pi\int_a^{2a}\frac{1-\cos(2\theta_n(y))}{G(z_n)}
            \frac{\dd y}y+O(T^{-1})\\
 &=\pi\int_a^{2a}\frac{\dd y}{yG(z_n)}+O(T^{-1})\gg1 .
\end{align*}
Using $|c_f|\asymp1$, $|\widehat f_y(-n)|=|\widehat f_y(n)|$ and Parseval's
identity, we find
\begin{align*}
 \frac1T\sum_{n\le C'T}|\widetilde{\lambda}_f(n)|^2
 &\ll \int_a^{2a}\sum_{1\le n\le C'T}|\widehat f_y(n)|^2
                                       \frac{\dd y}{y^2}\\
 &\le\frac12\int_a^{2a}\int_0^1|f(x+iy)|^2
                              \frac{\dd x\dd y}{y^2}\ll_a1 .
\end{align*}
The last bound follows since the strip projects to $\XX$ with
bounded multiplicity.

By Soundararajan's comparison theorem \cite[Theorem~3]{S}, the Hecke relations
\[
 \lambda_f(1)=1,\qquad
 \lambda_f(m)\lambda_f(n)=\sum_{d\mid(m,n)}\lambda_f(mn/d^2)
\]
imply that for $1\le U\le X$
\[
 \sum_{n\le X/U}|\lambda_f(n)|^2
 \ll \frac{1+\log U}{\sqrt U}\sum_{n\le X}|\lambda_f(n)|^2.
\]
Division by $L(1,\Ad f)$ proves \eqref{squares}. For $X=T$,
\eqref{eq:gsq} now follows from \eqref{second}.
\end{proof}

After the change of variables $z\mapsto-1/z$ in
Section~\ref{sec:cusp}, the heights are of order $1/Y$.
We use the following bound for the constant Fourier coefficient
of $|f|^2$.

\begin{lemma}\label{lem:low}
For a compact interval $J\subset(0,\infty)$ and $Y\ge1/2$, we have
\[
 \int_J\int_0^1 |f(x+iV/Y)|^2\dd x\dd V\ll_J1.
\]
\end{lemma}

\begin{proof}
Let $\mathcal S=\{x+iy:0\le x<1,\ Yy\in J\}$.
For $z=x+iy$ in the standard fundamental domain and $\gamma z\in\mathcal S$,
the bottom row $(a,b)$ of $\gamma$ satisfies
\[
 |az+b|^2\asymp_J Yy,\qquad
 |a|\ll_J\sqrt{Y/y},\qquad |ax+b|\ll_J\sqrt{Yy}.
\]
For $a\ne0$, the number of such rows is
$O_J(\sqrt{Y/y}(1+\sqrt{Yy}))=O_J(Y)$.
For $a=0$, we have $b=\pm1$. Each row determines $\gamma z$ up to
integer translation, so the projection of $\mathcal S$ to $\XX$
has multiplicity $O_J(Y)$. Thus
\begin{align*}
 \int_J\int_0^1 |f(x+iV/Y)|^2\dd x\dd V
 &=Y\int_{\mathcal S}|f(z)|^2\dd x\dd y\\*
 &\ll_J\frac1Y\int_{\mathcal S}|f(z)|^2\dnu(z)
 \ll_J\int_{\XX}|f(z)|^2\dnu(z).
\end{align*}
The last integral equals one by normalization.
\end{proof}

\section{Lifting frequencies in sparse configurations}\label{sec:tower}

\subsection{Configurations and frequency approximation}

Let $C>0$. For $Y$ sufficiently large in terms of $C$, assume
\begin{equation}\label{tow:range}
 (\log Y)^{0.35}\le \log P\le(\log Y)^{0.995},\qquad \mathcal H\ge P^3.
\end{equation}
Let $\mathcal P$ consist of the primes in $[P,2P]$, so that
$d=|\mathcal P|\asymp P/\log P$. A \emph{configuration}
$\mathcal A=(A,(\alpha_x)_{x\in A},\mathcal H)$ consists of a nonempty
$1$-separated set $A\subset[Y,2Y)$, frequencies $\alpha_x\in\RR/\mathbb Z$
and a precision parameter $\mathcal H$. For $x,y\in A$ and
$p,q\in\mathcal P$, let
\[
 d_{p,q}(x,y)=\max\left\{\frac{|px-qy|}{P},
                    \mathcal H\|q\alpha_x-p\alpha_y\|\right\}.
\]
Define the directed edge set of $\mathcal A$ by
\[
 Q(\mathcal A)=\{(x,y,p,q)\in A^2\times\mathcal P^2:
                       d_{p,q}(x,y)\le 1/10\}.
\]
The reverse $(y,x,q,p)$ of each edge also belongs to $Q(\mathcal A)$.
For $(x,p,q)$, the possible $y$ lie in an interval of length
$P/(5q)<1$, so $y$ is unique if it exists.
For $\varnothing\ne X\subseteq A$, let $\mathcal A|_X$ be the restriction
of $\mathcal A$ to $X$. Thus $Q(\mathcal A|_X)$ consists of the edges
with both endpoints in $X$.

For $p_*\in\mathcal P$, a \emph{lift} on $X$ replaces $\mathcal H$ by
$p_*\mathcal H$ and assigns to each $x\in X$ a $\beta_x\in\RR/\mathbb Z$ with
\[
 p_*\beta_x\equiv\alpha_x\pmod 1.
\]
The prime set $\mathcal P$ is unchanged and the new edge set
is contained in $Q(\mathcal A|_X)$, since
\[
 \|q\alpha_x-p\alpha_y\|
 \le p_*\|q\beta_x-p\beta_y\|.
\]
For $(x,y,p,q)\in Q(\mathcal A)$ and $|t|\le Y^2/(P\mathcal H)$, we have
\[
 \left|q\frac tx-p\frac ty\right|
 =\frac{|t|\,|qy-px|}{xy}\le\frac{P|t|}{10Y^2}
 \le\frac{1}{10\mathcal H}.
\]

\begin{proposition}\label{base}
Suppose that \eqref{tow:range} holds and that
$|Q(\mathcal A)|\ge(\log Y)^{-C}|A|d^2$. Let
\begin{equation}\label{tow:cost}
 E=\exp\left(C'\left(\frac{\log Y\log\log Y}{\log P}+\log P\right)\right),
\end{equation}
where $C'=C'(C)$ is sufficiently large. Then there exist coprime
integers $a,b$ and a real number $t$ satisfying
\[
 1\le b\le E,\qquad |t|\le\frac{EY^2}{P\mathcal H},
\]
such that, for at least $Y/E$ points $x\in A$, we have
\begin{equation}\label{tow:conclusion}
 \left\|\alpha_x-\frac ab-\frac tx\right\|
 \le\frac{E}{P\mathcal H}.
\end{equation}
\end{proposition}

Pilatte \cite[Theorem~2.9]{P} obtained a similar conclusion under
the assumptions
\[
 \frac{|Q(\mathcal A)|}{|A|d^2}\ge(\log\log Y)^{-10},\qquad
 \log P=(\log Y)^{2/5+\eps},
\]
where $\eps_0<\eps<1/5$ for some fixed $\eps_0>0$.
With $\kappa=\exp((\log Y)^{2/5-\eps})$, he obtains an error of
$O(\kappa/(P\mathcal H))$ for at least $|A|/\kappa$ points of $A$.
In Section~\ref{sec:common}, we need a wider range of $P$ and
densities as small as $(\log Y)^{-C}$. Uniformly in \eqref{tow:range}, we have
\[
 \frac{\log E}{\log Y}\ll_C
 \frac{\log\log Y}{(\log Y)^{0.35}}+(\log Y)^{-0.005}=o(1).
\]

When $\mathcal H\ge Y^2$, a closed walk through $x$ provides
a rational approximation $a_x/b_x$ to $\alpha_x$. The term
$t/x$ comes from comparing the remainders along walks from a
common vertex. To reach this precision, we adapt Pilatte's
lifting argument, counting common neighbors to choose a single
root $\beta_x$ for all the edges retained at $x$.

\subsection{Counting walks and their endpoints}

We use a count of walks from a fixed vertex to prove the
following variant of Pilatte's expansion estimate
\cite[Proposition~5.4]{P}.

Let $W$ be a multiset of $M\ge1$ points in $[Y/3,3Y]$ with
at most $L\ll\log Y$ points in any unit interval, counting
copies of a point as distinct vertices.
Suppose that $Y^{-1}\le\varepsilon\le1$ and that
$\mathcal E\subset W^2\times\mathcal P^2$ is closed under reversal,
with
\[
 |pu-qv|\le P\varepsilon\quad ((u,v,p,q)\in\mathcal E),\qquad
 |\mathcal E|\ge\frac{Md^2}{12(\log Y)^C}.
\]
We claim that
\begin{equation}\label{highexp}
 \frac{\varepsilon M}{Y}
 \ge\exp\left(-O_C\left(\frac{\log Y\log\log Y}{\log P}\right)\right).
\end{equation}
The implied constant and the threshold for $Y$ may also
depend on the bound for $L/\log Y$.

For $(u,p,q)$, we have $|v-pu/q|\le P\varepsilon/q\le1$,
so there are at most $3L$ choices for $v$. Remove all edges
with $p=q$. As long as a vertex has outdegree less than
$d^2/(48(\log Y)^C)$, remove it and all incident edges.
Since indegree equals outdegree at each step, we remove at most
\[
 3MLd+2M\frac{d^2}{48(\log Y)^C}<|\mathcal E|
\]
edges in all. Choose any remaining vertex $u$ and let
\[
 k=\left\lceil\frac{\log(Y/\varepsilon)}
                 {2\log d-(C+6)\log\log Y}\right\rceil
 \ll\frac{\log Y}{\log P}.
\]
By \eqref{tow:range}, $2\log d-(C+6)\log\log Y\sim2\log P$.

For a walk $u=x_0,\ldots,x_k$ with labels $(p_i,q_i)$, let
\[
 R_i=\prod_{a=1}^ip_a,\qquad S_i=\prod_{a=1}^iq_a,\qquad R_0=S_0=1.
\]
We count only walks with $(R_k,S_k)=1$. Since $p_i\ne q_i$,
at step $i$ it suffices to exclude the primes dividing
$S_{i-1}$ from the choices for $p_i$ and those dividing
$R_{i-1}$ from the choices for $q_i$. This leaves at least
\[
 \frac{d^2}{48(\log Y)^C}-2(i-1)d\cdot3L
 \ge\frac{d^2}{96(\log Y)^C}
\]
choices for the next edge. Let $\mathcal R(u)$ denote the set
of resulting ratios $R_k/S_k$. Each reduced fraction determines
the two lists of primes up to order. A given ratio therefore
accounts for at most $(k!)^2(3L)^k$ walks. Since
$k!\le(\log Y)^k$, the choice of $k$ implies
\[
 |\mathcal R(u)|\ge
 \frac1{(k!)^2}\left(\frac{d^2}{288L(\log Y)^C}\right)^k
 \ge\frac Y\varepsilon\left(\frac{(\log Y)^4}{288L}\right)^k
 >2Y.
\]

Let $\mathcal B(u)$ denote the set of endpoints. If $x_k=v$,
then $|p_ix_{i-1}-q_ix_i|\le P\varepsilon$ implies
\[
 \frac{R_k}{S_k}
 =\prod_{i=1}^k\left(\frac{x_i}{x_{i-1}}\big(1+O(\varepsilon/Y)\big)\right)
 =\frac vu+O(k\varepsilon/Y).
\]
The denominators are at most $(2P)^k$, so distinct ratios are
at least $(2P)^{-2k}$ apart. For $v\in\mathcal B(u)$, let
$\mathcal R(u,v)$ consist of the ratios in $\mathcal R(u)$ arising
from walks ending at $v$. Then
\[
 |\mathcal R(u,v)|\ll 1+\frac{k\varepsilon}{Y}(2P)^{2k}
 \ll \frac{k\varepsilon}{Y}(2P)^{2k},
\]
since $(2P)^{2k}\ge Y/\varepsilon$. Consequently,
\begin{align*}
 \frac{\varepsilon|\mathcal B(u)|}{Y}
 &\gg \frac{|\mathcal R(u)|}{k(2P)^{2k}}
 \ge\frac1{k(k!)^2}
      \left(\frac{d^2}{1152LP^2(\log Y)^C}\right)^k\\
 &\ge\exp\big(-O_C(k\log\log Y)\big),
\end{align*}
since $P/d\ll\log P$, $L\ll\log Y$ and $k\le\log Y$.
This proves \eqref{highexp} with $|\mathcal B(u)|$ in place of $M$.

\subsection{Closed walks and the real parameter}

Following \cite[Section~4]{P}, we use the frequency relations
along closed walks to isolate the rational parts of the $\alpha_x$.

\begin{lemma}\label{high}
Proposition~\ref{base} holds if $\mathcal H\ge Y^2$.
\end{lemma}

\begin{proof}
Apply the preceding argument with $W=A$, $\mathcal E=Q(\mathcal A)$,
$\varepsilon=1$ and $L=2$. For any walk of length $j\le2k$
in the remaining graph and $0\le i\le j$, we have
\begin{equation}\label{tow:walk}
 \frac{R_i}{S_i}=\frac{x_i}{x_0}(1+O(i/Y))\asymp1,\qquad
 \|S_j\alpha_{x_0}-R_j\alpha_{x_j}\|\ll\frac{jS_j}{P\mathcal H}.
\end{equation}
The first estimate follows as before, without assuming
$(R_j,S_j)=1$. For the second, we telescope in $\RR/\mathbb Z$ to obtain
\[
 S_j\alpha_{x_0}-R_j\alpha_{x_j}
 =\sum_{i=1}^j\frac{R_{i-1}S_j}{S_i}
             (q_i\alpha_{x_{i-1}}-p_i\alpha_{x_i}).
\]
The multipliers are integers and
$R_{i-1}S_j/S_i=(R_{i-1}/S_{i-1})S_j/q_i\ll S_j/P$.

For any remaining vertex $x$, we have
$|\mathcal R(x)|>2Y>|A|$, so two walks of length $k$ from $x$
have the same endpoint and distinct ratios. Following the first
walk and returning along the second, we obtain a closed walk
of length $j=2k$ with
\[
 R_j-S_j=R_k^{(1)}S_k^{(2)}-S_k^{(1)}R_k^{(2)}\ne0,
\]
so \eqref{tow:walk} implies
\[
 1\le D_x:=|R_j-S_j|\ll\frac{j(2P)^j}{Y},\qquad
 \|D_x\alpha_x\|\ll\frac{j(2P)^j}{P\mathcal H}.
\]
Since $j=2k$ and $\log d=\log P+O(\log\log Y)$, we have
\begin{align*}
 j\log(2P)
 &\le \frac{2\log(2P)\log Y}{2\log d-(C+6)\log\log Y}
      +2\log(2P)\\
 &\le \log Y+O_C\left(\frac{\log Y\log\log Y}{\log P}+\log P\right).
\end{align*}
Choose $E_0$ of the form \eqref{tow:cost} so that
$D_x\le E_0$ and $j(2P)^j\le YE_0$. For a real representative
of $\alpha_x$, let $m_x$ be the nearest integer to $D_x\alpha_x$
and $a_x/b_x=m_x/D_x$ in lowest terms. Then
\[
 \alpha_x=\frac{a_x}{b_x}+\eta_x,\quad
 1\le b_x\le D_x,\qquad
 |\eta_x|=\frac{\|D_x\alpha_x\|}{D_x}
 \ll\frac{YE_0}{P\mathcal H}.
\]
For each remaining edge, we have
\[
 \left\|q\frac{a_x}{b_x}-p\frac{a_y}{b_y}\right\|
 \le\frac1{10\mathcal H}+|q\eta_x-p\eta_y|
 \ll\frac{YE_0}{\mathcal H}
 \le\frac{E_0}{Y}=o(E_0^{-2}),
\]
since $E_0=Y^{o(1)}$. A nonzero value on the left would be at
least $1/(b_xb_y)\ge E_0^{-2}$. Thus the rational parts cancel
modulo one. Since $|q\eta_x-p\eta_y|\ll E_0/Y=o(1)$, we have
\begin{equation}\label{tow:real}
 |q\eta_x-p\eta_y|=\|q\alpha_x-p\alpha_y\|\le \frac1{10\mathcal H}.
\end{equation}

Choose a remaining vertex $x_*$ and let $t=x_*\eta_{x_*}$,
so $|t|\ll Y^2E_0/(P\mathcal H)$. The proof of \eqref{highexp} shows that
\[
 |\mathcal B(x_*)|\ge Y\exp\left(-O_C\left(
   \frac{\log Y\log\log Y}{\log P}\right)\right).
\]
For each $x\in\mathcal B(x_*)$, choose a walk
$x_*=x_0,\ldots,x_k=x$ counted there.
\begin{samepage}
From \eqref{tow:walk} and \eqref{tow:real} we~obtain
\[
 \frac{S_k}{R_k}=\frac{x_*}{x}+O(k/Y),\qquad
 \left|\eta_x-\frac{S_k}{R_k}\eta_{x_*}\right|
 \le\frac1{10\mathcal H}\sum_{i=1}^k\frac{R_{i-1}S_k}{S_iR_k}
 \ll\frac{k}{P\mathcal H}.
\]
\end{samepage}
Since $|\eta_{x_*}|\ll YE_0/(P\mathcal H)$, it follows that
\[
 \left|\eta_x-\frac tx\right|
 \ll \frac{k}{P\mathcal H}+\frac{k}{Y}|\eta_{x_*}|
 \ll \frac{E_0\log Y}{P\mathcal H}.
\]
The fractions $a_x/b_x$ assume at most $\sum_{b\le E_0}b\le E_0^2$
values modulo one. Hence some $a/b$ occurs at least
$|\mathcal B(x_*)|/E_0^2$ times. Since
\[
 \frac{YE_0^2}{|\mathcal B(x_*)|}+E_0\log Y
 \le \exp\left(O_C\left(
 \frac{\log Y\log\log Y}{\log P}+\log P\right)\right),
\]
the lemma follows by choosing $C'$ sufficiently large
in \eqref{tow:cost}.
\end{proof}

After a sequence of lifts with product of primes $R$, the
new frequencies $\widetilde\alpha_x$ satisfy
$R\widetilde\alpha_x\equiv\alpha_x\pmod1$. Thus
\eqref{tow:conclusion} at precision $R\mathcal H$ implies
\[
 \left\|\alpha_x-\frac{Ra}{b}-\frac{Rt}{x}\right\|
 \le R\left\|\widetilde\alpha_x-\frac ab-\frac tx\right\|
 \le\frac{E}{P\mathcal H},\quad
 |Rt|\le\frac{EY^2}{P\mathcal H}.
\]
The reduced denominator of $Ra/b$ divides $b$.

\subsection{The Rayleigh quotient and the choice of weights}

On $\RR^A$ we use the Euclidean inner product and norm.
Let $K=(K_{xy})_{x,y\in A}$ be the normalized adjacency matrix with entries
\[
 K_{xy}=d^{-2}\#\{(p,q):(x,y,p,q)\in Q(\mathcal A)\}.
\]
The matrix $K$ is symmetric by reversal of edges. Its row sums
are at most one since $x,p,q$ determine $y$. Let $N=|A|$ and
let $\lambda$ be the largest eigenvalue of $K$. Under the
hypotheses of Proposition~\ref{base}, the Rayleigh quotient of the
constant vector satisfies
\[
 (\log Y)^{-C}\le\frac{|Q(\mathcal A)|}{Nd^2}
 =\frac1N\sum_{x,y\in A}K_{xy}\le\lambda\le1.
\]
In the iteration, we shall need only
\begin{equation}\label{tow:lambda}
 \lambda\ge\tfrac12(\log Y)^{-C}.
\end{equation}
Taking coordinatewise absolute values cannot decrease the Rayleigh
quotient, so we may choose a nonnegative unit eigenvector $v$ for
$\lambda$. Let $\mu_v(S)=\sum_{x\in S}v_x^2$ for $S\subset A$. If we assign
weight $v_xv_y/d^2$ to the edge $(x,y,p,q)$, the total weight
of the edges with initial vertex in $S$ is
\[
 \sum_{x\in S}\sum_{y\in A}K_{xy}v_xv_y
 =\sum_{x\in S}v_x(Kv)_x=\lambda\mu_v(S).
\]
By symmetry the edges incident with $S$ have weight at most
$2\lambda\mu_v(S)$.

For $\varsigma\colon A\to\RR$, let $(v\varsigma)_x=v_x\varsigma_x$ and $U=\|v\varsigma\|_2^2$.
Using $Kv=\lambda v$ and the symmetry of $K$, we~obtain
\begin{equation}\label{rayleigh}
 \lambda U-\langle K(v\varsigma),v\varsigma\rangle
 =\frac12\sum_{x,y}K_{xy}v_xv_y(\varsigma_x-\varsigma_y)^2.
\end{equation}
For $U>0$, the largest eigenvalue of $K$ restricted to
$\supp\varsigma$ is at least $\langle K(v\varsigma),v\varsigma\rangle/U$.

\begin{lemma}\label{tow:step}
Assume \eqref{tow:range} and \eqref{tow:lambda}. Then at least
one of the following assertions holds.
\begin{enumerate}
 \item Some lift on a nonempty subset has largest eigenvalue at least
 $\lambda(1-O_C((\log Y)^{-8}))$.
 \item The restriction to some nonempty subset of size at most $N/2$
 has largest eigenvalue at least
 $\lambda(1-O_C((\log\log Y)^4/(\log P)^2))$.
\end{enumerate}
\end{lemma}

We adapt the argument of \cite[Sections~6--8]{P}. Let
\[
 B=100(C+2),\quad \delta_0=(\log Y)^{-B/10},\quad
 \epsilon=(\log Y)^{-4B},\quad J=\left\lfloor\frac{\log P}{4000B\log\log Y}\right\rfloor.
\]
By \eqref{tow:range}, $J\asymp_C\log P/\log\log Y$ tends to infinity.
Suppose first that $\mu_v\{x:\sqrt N v_x>P^{0.01}\}\ge(\log Y)^{-B}$.
Let
\[
 \tau=1000B\,\frac{\log\log Y}{\log P},\qquad
 \varsigma_x=\ind_{\sqrt Nv_x\ge2}
         \min\{1,(\sqrt Nv_x/P^{0.01})^\tau\}.
\]
Since $\varsigma_x=1$ when $\sqrt Nv_x>P^{0.01}$, we have
\[
 U\ge(\log Y)^{-B},\qquad
 \frac4N|\supp\varsigma|\le\sum_{x\in\supp\varsigma}v_x^2\le1.
\]
If $v_x>(\log Y)^Bv_y$, then $0\le\varsigma_y\le\varsigma_x$, whence
\[
 v_xv_y(\varsigma_x-\varsigma_y)^2\le(\log Y)^{-B}v_x^2\varsigma_x^2 .
\]
By the row sum bound, these edges and their reverses
contribute $O((\log Y)^{-B}U)$ to \eqref{rayleigh}.
For the other edges of positive weight, we may assume by
symmetry that $1\le v_x/v_y\le(\log Y)^B$. Then
\[
 0\le\varsigma_x-\varsigma_y\le
 \begin{cases}
 \tau\log(v_x/v_y)\,\varsigma_x\le\tau B(\log\log Y)\varsigma_x,
       & \sqrt Nv_y\ge2,\\
 (2(\log Y)^B/P^{0.01})^\tau\le(\log Y)^{-8B},
       & \sqrt Nv_y<2.
 \end{cases}
\]
Since $\sum_{x,y}K_{xy}v_xv_y\varsigma_x^2=\lambda U$, it follows
from \eqref{rayleigh} and \eqref{tow:lambda} that
\begin{align*}
 1-\frac{\langle K(v\varsigma),v\varsigma\rangle}{\lambda U}
 &\ll\frac{(\log Y)^{-B}}{\lambda}
       +(\tau B\log\log Y)^2+\frac{(\log Y)^{-16B}}{U}\\
 &\ll_C\frac{(\log\log Y)^4}{(\log P)^2}.
\end{align*}
This proves (ii) in this case.

In the remaining case
$\mu_v\{x:\sqrt N v_x>P^{0.01}\}<(\log Y)^{-B}$. Let
\[
 A^\circ=\{x\in A:(\log Y)^{-B}\le\sqrt Nv_x\le P^{0.01}\}.
\]
Then
\[
 \mu_v(A\setminus A^\circ)\le(\log Y)^{-B}
     +\sum_{\sqrt Nv_x<(\log Y)^{-B}}v_x^2
 \le(\log Y)^{-B}+(\log Y)^{-2B}.
\]
Partition $A^\circ$ into classes $F_i$ according to the dyadic
ranges of $v_x$. There are at most
$2+(0.01\log P+B\log\log Y)/\log2\le10\log Y$ such classes.

\subsection{Intersections of neighborhoods}

At the $j$th step, we shall count neighbors within distance $r_j$
and compare their number with $M_j$, where for $0\le j\le J+1$
\[
 r_j=32^j,\qquad
 M_j=\tfrac12\delta_0d(\epsilon/2)^j.
\]
Then $r_{J+1}=d^{o(1)}$ and
\begin{equation}\label{tow:many}
 \log(d/M_{J+1})\le(0.001+o(1))\log P,\qquad M_{J+1}>d^{0.99},
\end{equation}
since $\log d\sim\log P$, $4BJ\log\log Y\le0.001\log P$ and
\[
 \log(d/M_{J+1})=\log(2/\delta_0)+(J+1)\log(2/\epsilon)
 =4BJ\log\log Y+O_B(J+\log\log Y).
\]
In particular $24P^2r_{J+1}/\mathcal H\ll P^{-1+o(1)}$.

For $a=(x,p)$ and $b=(y,q)$ in $A^\circ\times\mathcal P$, let
$\Delta(a,b)=d_{p,q}(x,y)$ and
\[
 B_D(a)=\{b\in A^\circ\times\mathcal P:\Delta(a,b)\le D\}.
\]
For $1\le D\le r_{J+1}$, we claim that
\begin{samepage}
\begin{subequations}\label{tow:weak}
\begin{equation}\label{tow:weak:a}
 \#\{b:B_D(a)\cap B_D(b)\ne\varnothing\}\ll Dd
\end{equation}
and, if $\Delta(a,b)>4D$,
\begin{equation}\label{tow:weak:b}
 |B_D(a)\cap B_D(b)|\le 2D+1.
\end{equation}
\end{subequations}
\end{samepage}
Indeed, if $B_D(a)\cap B_D(b)\ne\varnothing$, then
$|px-qy|\le2DP$, leaving $O(D)$ choices for $y$ for each $q$.

For the second bound, let $r,s$ be distinct primes and $u\in\RR$.
If $s\|ru\|+r\|su\|<1$, we have
\begin{equation}\label{tow:coprime}
 \|u\|=\frac{\|ru\|}{r}=\frac{\|su\|}{s}.
\end{equation}
To see this, let $m,n$ be nearest integers to $ru,su$,
respectively. Then $|sm-rn|\le s\|ru\|+r\|su\|<1$, so
$m/r=n/s$ is an integer within $1/(2r)$ of $u$.
Let $u=q\alpha_x-p\alpha_y$. For $(z,r)\in B_D(a)\cap B_D(b)$, we find
\[
 \|ru\|\le q\|r\alpha_x-p\alpha_z\|
          +p\|r\alpha_y-q\alpha_z\|\le 4PD/\mathcal H.
\]
If two distinct labels $r,s$ occur, it follows that
\[
 s\|ru\|+r\|su\|\le16P^2D/\mathcal H<1.
\]
Thus $\|u\|\le4D/\mathcal H$ by \eqref{tow:coprime}, whence
$\Delta(a,b)\le4D$. For $\Delta(a,b)>4D$, there is therefore
at most one label $r$, and $|px-rz|\le DP$ leaves at most
$2D+1$ choices for $z$.

We next find a class of comparable weights containing many edges.
By the row sum bound, we~have
\[
 \sum_{v_y<(\log Y)^{-C-5}v_x}K_{xy}v_xv_y
 \le(\log Y)^{-C-5}\sum_xv_x^2=(\log Y)^{-C-5}.
\]
The edges incident with $A\setminus A^\circ$ have total weight
at most $4\lambda(\log Y)^{-B}$. By symmetry and \eqref{tow:lambda},
the edges within $A^\circ$ for which
$(\log Y)^{-C-5}\le v_x/v_y\le(\log Y)^{C+5}$ have total weight
at least $\lambda/2$. Since there are at most $10\log Y$ classes,
some ordered pair of classes accounts for a total weight of at
least $\lambda/(200(\log Y)^2)$. Replace these classes by their union $F$,
retaining the notation $(F_i)$ for the new partition. In $F$
the weights differ by a factor of at most $4(\log Y)^{C+5}$.
\begin{samepage}
We claim that
\begin{subequations}\label{tow:seed}
\begin{equation}\label{tow:seed:a}
 \sum_i|F_i|\max_{x\in F_i}v_x^2\le16(\log Y)^{2C+10}
\end{equation}
and
\begin{equation}\label{tow:seed:b}
 |F|\min_{x\in F}v_x^2\ge\delta_0,\qquad
 |Q(\mathcal A|_F)|\ge\delta_0|F|d^2.
\end{equation}
\end{subequations}
\end{samepage}
The first estimate follows by summing the bounds
$|F_i|\max_{x\in F_i}v_x^2\le16(\log Y)^{2C+10}\mu_v(F_i)$.
For the other two, we have
\begin{align*}
 (\log Y)^{-C-2}
 &\ll\sum_{x,y\in F}K_{xy}v_xv_y
 \le\min\left\{\lambda\mu_v(F),
             \frac{|Q(\mathcal A|_F)|}{d^2}\max_{x\in F}v_x^2\right\}\\
 &\le16(\log Y)^{2C+10}
 \min\left\{|F|\min_{x\in F}v_x^2,\frac{|Q(\mathcal A|_F)|}{|F|d^2}\right\}.
\end{align*}
This proves \eqref{tow:seed} since $B/10>3C+12$.

Let $B_D^i(a)=B_D(a)\cap(F_i\times\mathcal P)$, with superscript
$F$ for the class just chosen. For $r\in\mathcal P$, we call
$x\in F$ \emph{initial} for $r$ if $|B_1^F(x,r)|\ge M_0$.
Writing $n_r$ for the number of such vertices, we have
\[
 \delta_0|F|d^2\le |Q(\mathcal A|_F)|\le d\sum_{r\in\mathcal P}n_r+M_0|F|d.
\]
For each $(x,r)$, there are at most $d$ edges
$(x,y,r,s)\in Q(\mathcal A|_F)$, all with $(y,s)\in B_1^F(x,r)$.
Substituting $M_0=\delta_0d/2$ and using $n_r\le |F|$, we obtain
\[
 \frac1d\sum_r n_r\ge\frac{\delta_0|F|}2,\qquad
 \#\{r:n_r\ge\delta_0|F|/4\}\ge\delta_0d/4.
\]
For each such $r$, the initial vertices have mass at least
$(\delta_0|F|/4)\min_{x\in F}v_x^2\ge\delta_0^2/4
\ge2(\log Y)^{-B/4}$ by \eqref{tow:seed:b}.
We write $\mathbb E_{p_*}$ for the uniform average over
$p_*\in\mathcal P$ with $n_{p_*}\ge\delta_0|F|/4$.

\subsection{Selection of the lifting prime}

For each $p_*$, we delete three sets of edges from $Q(\mathcal A|_{A^\circ})$,
together with their reverses, and estimate the average weight lost.

First, call $a\in A^\circ\times\mathcal P$
\emph{irregular} if
\[
 \#\{(b,c)\in B_{r_{J+1}}(a)^2:\Delta(b,c)>4r_{J+1}\}>d^{1.95}.
\]
Let $\mathcal I_*=\{x\in A^\circ:(x,p_*)\text{ is irregular}\}$.
We delete the edges incident with $\mathcal I_*$. By symmetry
and \eqref{tow:weak}, for each $b$ there are $O(r_{J+1}d)$
possible $c$ and at most $2r_{J+1}+1$ common centers for each
pair $(b,c)$. Hence
\[
 d^{1.95}\#\{a:a\text{ is irregular}\}
 \ll |A^\circ|d\cdot r_{J+1}d\cdot(2r_{J+1}+1).
\]
As $v_x^2\le P^{0.02}/N$ on $A^\circ$, we obtain
\[
 \mathbb E_{p_*}[\mu_v(\mathcal I_*)]\ll
 \frac{P^{0.02}}{N}\frac{Nd^{0.05}r_{J+1}^2}{\delta_0d}
 \ll d^{-0.8}.
\]
The expected weight removed is at most
$2\lambda\mathbb E_{p_*}[\mu_v(\mathcal I_*)]\ll d^{-0.8}$.

For the second deletion, let $D=r_j$ for $0\le j\le J$.
For classes $F_i,F_l$ and labels $p,q$, define
\[
 E_{i,l}(p,q)=\{x\in F_i:(x,y,p,q)\in Q(\mathcal A|_{A^\circ})\text{ for some }y\in F_l\}.
\]
Let $\mathcal B_{i,l,j}(p,q)$ consist of those $a\in E_{i,l}(p,q)\times\mathcal P$ for which
\[
 |B_D^i(a)|\ge M_j,\qquad
 |B_{4D}(a)\cap(E_{i,l}(p,q)\times\mathcal P)|<\epsilon M_j.
\]
Define $S_{i,l,j}(p,q)=\sum_{a\in\mathcal B_{i,l,j}(p,q)}|B_D^i(a)|$. Cauchy's
inequality on $F_i\times\mathcal P$ implies
\begin{align*}
 S_{i,l,j}(p,q)^2
 &\le |F_i|d\sum_{a,c\in\mathcal B_{i,l,j}(p,q)}|B_D^i(a)\cap B_D^i(c)|\\
 &\le |F_i|d\big(\epsilon M_j S_{i,l,j}(p,q)+O(D^2d|\mathcal B_{i,l,j}(p,q)|)\big).
\end{align*}
Indeed, for each $a\in\mathcal B_{i,l,j}(p,q)$ there are fewer than
$\epsilon M_j$ points $c\in\mathcal B_{i,l,j}(p,q)$ with $\Delta(a,c)\le4D$.
Each contributes at most $|B_D^i(a)|$. By \eqref{tow:weak} the
remaining intersections have size at most $2D+1$ and only
$O(Dd)$ are nonempty. Since $M_j|\mathcal B_{i,l,j}(p,q)|\le S_{i,l,j}(p,q)$, we obtain
\[
 |\mathcal B_{i,l,j}(p,q)|\ll |F_i|d
 \left(\epsilon+\frac{D^2d}{M_j^2}\right)\ll\epsilon |F_i|d
\]
by \eqref{tow:many}, since $D^2d/M_j^2\le d^{-0.98+o(1)}
=o(\epsilon)$.

The average over the eligible primes satisfies
\[
 \mathbb E_{p_*}\bigl[\#\{x\in F_i:(x,p_*)\in\mathcal B_{i,l,j}(p,q)\}\bigr]
 \le\frac{4|\mathcal B_{i,l,j}(p,q)|}{\delta_0d}
 \ll\frac{\epsilon}{\delta_0}|F_i|.
\]
Let $\mathcal D^{(2)}_{p_*}$ consist of the edges $(x,y,p,q)$, $x\in F_i$,
$y\in F_l$, for which $(x,p_*)$ belongs to the corresponding
$\mathcal B_{i,l,j}(p,q)$ for some $0\le j\le J$. We delete these edges
and their reverses. Since $x,p,q$ determine $y$, we
deduce from \eqref{tow:seed:a} that
\begin{align*}
 \mathbb E_{p_*}\left[\sum_{(x,y,p,q)\in\mathcal D^{(2)}_{p_*}}\frac{v_x^2}{d^2}\right]
 &\ll \frac1{d^2}\sum_{p,q\in\mathcal P}
       \sum_{j=0}^J\sum_{i,l}
       \frac{\epsilon}{\delta_0}|F_i|\max_{x\in F_i}v_x^2\\
 &\ll (J+1)\frac{\epsilon}{\delta_0}(\log Y)^{2C+11}
 \ll(\log Y)^{-3B}.
\end{align*}
By Cauchy's inequality and the column sum bound for $K$,
the expected weight of $\mathcal D^{(2)}_{p_*}$ and its reverses is at most
\[
 2\mathbb E_{p_*}\left[\sum_{(x,y,p,q)\in\mathcal D^{(2)}_{p_*}}\frac{v_xv_y}{d^2}\right]
 \le2\left(\mathbb E_{p_*}\left[\sum_{(x,y,p,q)\in\mathcal D^{(2)}_{p_*}}\frac{v_x^2}{d^2}\right]\right)^{1/2}
 \ll(\log Y)^{-3B/2}.
\]

For the third deletion, let $D=4r_j$, where
$0\le j\le J$. For each $p_*$ and each edge $(x,y,p,q)\in Q(\mathcal A|_{A^\circ})$, we count
triples $(x',y',s)$ with $s\in\mathcal P$, $(x',y',p,q)\in Q(\mathcal A|_{A^\circ})$ and
\begin{equation}\label{tow:rigid}
 d_{p_*,s}(x,x')\le D,\qquad d_{p_*,s}(y,y')>6D .
\end{equation}
The identities
\begin{align*}
 q(p_*y-sy')&=p_*(qy-px)+p(p_*x-sx')+s(px'-qy'),\\
 p(s\alpha_y-p_*\alpha_{y'})&=s(p\alpha_y-q\alpha_x)
 +q(s\alpha_x-p_*\alpha_{x'})+p_*(q\alpha_{x'}-p\alpha_{y'})
\end{align*}
imply
\[
 |p_*y-sy'|\le 6DP,\qquad
 \|p(s\alpha_y-p_*\alpha_{y'})\|\le 6PD/\mathcal H.
\]
For $(y,y',s)$, let $u=s\alpha_y-p_*\alpha_{y'}$.
By \eqref{tow:rigid}, $\|u\|>6D/\mathcal H$. Two
distinct choices $p_1,p_2$ for $p$ would imply
\[
 p_2\|p_1u\|+p_1\|p_2u\|\le24P^2D/\mathcal H<1,
\]
whence $\|u\|=\|p_1u\|/p_1\le6D/\mathcal H$ by
\eqref{tow:coprime}, a contradiction. Thus $y,y',s$ determine
$p$ whenever such a triple occurs. For each $y,s$, the condition
$|p_*y-sy'|\le6DP$ leaves at most $12DP/s+1$ choices for $y'$.
Once $q$ is chosen, $x$ and $x'$ are both determined.
Thus for each $p_*,j$ and terminal vertex $y$, the number of
edges ending at $y$, counted with their triples, is at most
$\sum_{s\in\mathcal P}(12DP/s+1)d\ll Dd^2$.
Summing over $y$, we obtain the upper bound
\[
 \sum_{y\in A^\circ}\sum_{s\in\mathcal P}
       (12DP/s+1)d\ll NDd^2.
\]

Let $\mathcal D^{(3)}_{p_*}$ consist of the edges admitting more than
$d^{0.95}$ triples for some $0\le j\le J$, together with their
reverses. We delete these edges. Before the reverses are added, there are
$O(Nd^{1.05}\sum_{j=0}^J r_j)$ such edges. Since
$v_xv_y\le P^{0.02}/N$ on $A^\circ$, uniformly in $p_*$ we have
\[
 \sum_{(x,y,p,q)\in\mathcal D^{(3)}_{p_*}}\frac{v_xv_y}{d^2}
 \ll \frac{Nd^2}{d^{0.95}}\left(\sum_{j=0}^J r_j\right)
       \frac{P^{0.02}}{Nd^2}
 \ll P^{0.02}d^{-0.95}r_{J+1}\ll d^{-0.8}.
\]
The surviving edges form the set
\[
 \begin{aligned}
 Q_*=\big\{(x,y,p,q)\in Q(\mathcal A|_{A^\circ}):\;&
 x,y\notin\mathcal I_*,\quad (x,y,p,q)\notin\mathcal D^{(3)}_{p_*},\\
 &(x,y,p,q),(y,x,q,p)\notin\mathcal D^{(2)}_{p_*}\big\}.
 \end{aligned}
\]
Averaging over
$p_*$, we obtain a prime with
\begin{equation}\label{tow:deleted}
 \mu_v(\mathcal I_*)+
 \sum_{(x,y,p,q)\in Q(\mathcal A|_{A^\circ})\setminus Q_*}\frac{v_xv_y}{d^2}
 \ll(\log Y)^{-B}.
\end{equation}

\subsection{Simultaneous lifting}

Let $A_0$ consist of the initial vertices for $p_*$ outside
$\mathcal I_*$. By \eqref{tow:deleted}, we have
\[
 \mu_v(A_0)\ge2(\log Y)^{-B/4}-\mu_v(\mathcal I_*)\ge(\log Y)^{-B/4}.
\]
For $1\le j\le J$, let $A_j$ consist of the vertices at distance
$j$ from $A_0$ in $Q_*$. Define
\[
 A_{\le J}=\bigcup_{j=0}^J A_j,\qquad A_{J+1}=A^\circ\setminus A_{\le J}.
\]
An edge of $Q_*$ joining $A_i$ to $A_j$ satisfies $|i-j|\le1$.

We claim that for $0\le j\le J$ and $x\in A_j\cap F_i$
\begin{equation}\label{tow:propagation}
 |B_{r_j}^i(x,p_*)|\ge M_j.
\end{equation}
For $j=0$, this follows from the definition of $A_0$.
Suppose that \eqref{tow:propagation} holds for $x\in A_j\cap F_i$
and that $(x,y,p,q)\in Q_*$ with $y\in F_l$. By the second
deletion, $x\in E_{i,l}(p,q)$ and
$(x,p_*)\notin\mathcal B_{i,l,j}(p,q)$. Thus at least
$\epsilon M_j=2M_{j+1}$ pairs $(x',s)\in B_{4r_j}(x,p_*)$
admit an edge $(x',y',p,q)\in Q(\mathcal A|_{A^\circ})$ with $y'\in F_l$.
The map $(x',s)\mapsto(y',s)$ is injective since $y',p,q$
determine $x'$. By the third deletion at most $d^{0.95}$
images lie outside $B_{24r_j}^l(y,p_*)$. Hence for $0\le j\le J$, we have
\begin{align*}
 |B_{24r_j}^l(y,p_*)|
 &\ge \#\{(x',y',s):(x',y',p,q)\in Q(\mathcal A|_{A^\circ}),\\
 &\hspace{19mm}(x',s)\in B_{4r_j}(x,p_*),\quad
                (y',s)\in B_{24r_j}^l(y,p_*)\}\\
 &\ge 2M_{j+1}-d^{0.95}\ge M_{j+1}
\end{align*}
by \eqref{tow:many}. For $j<J$, every vertex in $A_{j+1}$
has a neighbor in $A_j$. Since $24r_j<r_{j+1}$, this proves
\eqref{tow:propagation} by induction.

For each $x\in A_{\le J}$, we choose a root $\beta_x$ of
$p_*\beta_x=\alpha_x$ using $U_x(p_*)=B_{r_{J+1}}(x,p_*)$.
By \eqref{tow:propagation} and \eqref{tow:many},
$|U_x(p_*)|\ge M_J>d^{0.99}$. The pair $(x,p_*)$ is regular
since every vertex in $\mathcal I_*$ is isolated in $Q_*$
and lies outside $A_0$. At most $2r_{J+1}+1$ members of
$U_x(p_*)$ have label $p_*$. Averaging over the others, we find
$(z,r)\in U_x(p_*)$ with $r\ne p_*$ and
\[
 \#\{(x',s)\in U_x(p_*):d_{r,s}(z,x')>4r_{J+1}\}
 \le \frac{d^{1.95}}{|U_x(p_*)|-2r_{J+1}-1}\le2d^{0.96}.
\]
We call a pair $(x',s)$ counted on the left exceptional at $x$.

For real representatives of $\alpha_x$ and $\alpha_z$, let $b$
be the nearest integer to $r\alpha_x-p_*\alpha_z$. As $(r,p_*)=1$, we may define
\[
 \beta_x=\frac{\alpha_x+j_x}{p_*},
 \qquad rj_x\equiv-b\pmod {p_*}.
\]
Then
\[
 \|r\beta_x-\alpha_z\|
 =\frac{|r\alpha_x-p_*\alpha_z-b|}{p_*}
 \le\frac{r_{J+1}}{p_*\mathcal H}.
\]
For every nonexceptional $(x',s)\in U_x(p_*)$, let
$\xi=s\beta_x-\alpha_{x'}$. Then
\begin{samepage}
\[
 \|p_*\xi\|=\|s\alpha_x-p_*\alpha_{x'}\|\le r_{J+1}/\mathcal H
\]
and
\[
 \|r\xi\|\le s\|r\beta_x-\alpha_z\|+\|s\alpha_z-r\alpha_{x'}\|
 \le6r_{J+1}/\mathcal H .
\]
\end{samepage}
Since
\[
 r\|p_*\xi\|+p_*\|r\xi\|\le 14Pr_{J+1}/\mathcal H<1,
\]
it follows from \eqref{tow:coprime} with $r,p_*$ that
\begin{equation}\label{tow:root}
 \|s\beta_x-\alpha_{x'}\|\le r_{J+1}/(p_*\mathcal H).
\end{equation}

Let $(x,y,p,q)\in Q_*$ be an edge with $x,y\in A_{\le J}$
and $x\in A_j$. Since $24r_j<r_{J+1}$, the proof of
\eqref{tow:propagation} supplies at least $M_{j+1}$ pairs
in $U_x(p_*)$ with distinct images in $U_y(p_*)$. This holds also for $j=J$,
since the second and third deletions included $j=J$ and
$24r_J<r_{J+1}$. After excluding the exceptions at both ends
and all pairs with $s=p_*$, at least
\[
 M_{j+1}-4d^{0.96}-(2r_{J+1}+1)>0
\]
pairs remain by \eqref{tow:many}.
We can therefore choose $(x',y',p,q)\in Q(\mathcal A|_{A^\circ})$ and
$s\ne p_*$ for which \eqref{tow:root} holds at both endpoints.
\begin{samepage}
For $\zeta=q\beta_x-p\beta_y$, the two edge relations give
\[
 \|p_*\zeta\|=\|q\alpha_x-p\alpha_y\|\le\frac1{10\mathcal H}
\]
and
\begin{align*}
 \|s\zeta\|&\le\|q\alpha_{x'}-p\alpha_{y'}\|
   +q\|s\beta_x-\alpha_{x'}\|+p\|s\beta_y-\alpha_{y'}\|\\
 &\le\frac1{10\mathcal H}+\frac{(p+q)r_{J+1}}{p_*\mathcal H}.
\end{align*}
\end{samepage}
Since
\[
 s\|p_*\zeta\|+p_*\|s\zeta\|
 \le\frac{(s+p_*)/10+(p+q)r_{J+1}}{\mathcal H}<1,
\]
we deduce from \eqref{tow:coprime} that
\[
 \|q\beta_x-p\beta_y\|=\frac{\|q\alpha_x-p\alpha_y\|}{p_*}
 \le\frac1{10p_*\mathcal H}.
\]
The choice of $s$ may depend on the edge, but $\beta_x$ was chosen
once for each $x$ before considering any of its incident edges.
The same roots thus preserve all edges of $Q_*$ inside $A_{\le J}$.

\begin{proof}[Proof of Lemma~\ref{tow:step}]
Suppose first that $\mu_v(A_{J+1})<(\log Y)^{-B/4}$.
The omitted vertices have total mass
\[
 \mu_v(A\setminus A_{\le J})=\mu_v(A_{J+1})+\mu_v(A\setminus A^\circ)
 \le(\log Y)^{-B/4}+2(\log Y)^{-B}.
\]
Let $\widetilde K$ be the lifted matrix on $A_{\le J}$.
Since $0<\mu_v(A_{\le J})\le1$, we deduce from \eqref{tow:deleted}
and \eqref{tow:lambda}~that
\begin{align*}
 \frac{\langle\widetilde K(v|_{A_{\le J}}),v|_{A_{\le J}}\rangle}{\mu_v(A_{\le J})}
 &\ge\frac1{d^2}\sum_{\substack{(x,y,p,q)\in Q_*\\x,y\in A_{\le J}}}v_xv_y\\
 &\ge\lambda-2\lambda\mu_v(A\setminus A_{\le J})-O((\log Y)^{-B})\\
 &\ge\lambda\big(1-O_C((\log Y)^{-8})\big).
\end{align*}
This proves (i).

We may now assume that
$\min\{\mu_v(A_0),\mu_v(A_{J+1})\}\ge(\log Y)^{-B/4}$.
Divide the layers into two groups according as
$i\le(J+1)/2$ or $i>(J+1)/2$. Let $S$ be the union of the
layers in a group containing at most $N/2$ vertices. Define
\[
 \delta_J=\frac{B\log\log Y}{J},\qquad
 \varsigma_x=\begin{cases}
  e^{-\delta_J\min\{i,J+1-i\}},&x\in A_i\cap S,\\
  0,&x\notin S.
 \end{cases}
\]
The outermost layer of $S$ alone contributes at least
$(\log Y)^{-B/4}$ to $U$.

The layer indices of adjacent vertices in $Q_*$ differ by
at most one. Within $S$, we use $1-e^{-\delta_J}\le\delta_J$,
and each endpoint $x\in A_i\cap S$ of an edge crossing the
middle satisfies $\min\{i,J+1-i\}\ge J/2-1$. Hence on every
edge of $Q_*$, we obtain
\[
 (\varsigma_x-\varsigma_y)^2\le
 \delta_J^2(\varsigma_x^2+\varsigma_y^2)+e^{-2\delta_J(J/2-1)}.
\]
The edges outside $Q_*$ have total weight $O((\log Y)^{-B})$
by \eqref{tow:deleted} and the bound for $\mu_v(A\setminus A^\circ)$.
Since $Kv=\lambda v$, we deduce from \eqref{rayleigh} that
\begin{align*}
 1-\frac{\langle K(v\varsigma),v\varsigma\rangle}{\lambda U}
 &\ll \delta_J^2+\frac{e^{-2\delta_J(J/2-1)}}{U}
                +\frac{(\log Y)^{-B}}{\lambda U}\\
 &\ll \delta_J^2+(\log Y)^{-B/4}+(\log Y)^{C-3B/4}
 \ll_C\frac{(\log\log Y)^4}{(\log P)^2}.
\end{align*}
Since $|\supp\varsigma|\le N/2$, the restriction to $\supp\varsigma$
satisfies (ii).
\end{proof}

\subsection{Iteration}

The bound \eqref{highexp} limits the number of times we can
restrict the vertex set as in Lemma~\ref{tow:step}(ii).

\begin{proof}[Proof of Proposition~\ref{base}]
We start with $\lambda\ge(\log Y)^{-C}$ and apply Lemma~\ref{tow:step}
until $\mathcal H\ge Y^2$ or \eqref{tow:lambda} fails. Each lift
multiplies $\mathcal H$ by at least $P$, so at most
$\lceil 2\log Y/\log P\rceil$ lifts occur.

We claim that \eqref{tow:lambda} implies the existence of
a nonempty $F\subset A$ with
\begin{equation}\label{tow:dense}
 |Q(\mathcal A|_F)|\ge(\log Y)^{-2C-2}|F|d^2.
\end{equation}
Otherwise every nonempty principal submatrix of $K$ has
average row sum less than $(\log Y)^{-2C-2}$. At each step
remove a vertex whose row sum is minimal in the remaining
matrix. Let $\prec$ denote the order of removal and define
\[
 U_1(x,y)=
 \begin{cases}
 K_{xy}, & x\prec y,\\
 K_{xx}/2, & x=y,\\
 0, & y\prec x.
 \end{cases}
\]
Then $K=U_1+U_1^*$. By the choice of $\prec$ and the
inequality $0\le U_1(x,y)\le K_{xy}$, we have
\[
 \max_x\sum_y U_1(x,y)\le(\log Y)^{-2C-2},\qquad
 \max_y\sum_x U_1(x,y)\le\max_y\sum_x K_{xy}\le1.
\]
It follows from Schur's test that
\[
 \lambda\le2\|U_1\|_{2\to2}\le2(\log Y)^{-C-1}
 <\tfrac12(\log Y)^{-C},
\]
contrary to \eqref{tow:lambda}.

A step of type (ii) reduces $N$ by at least half, and lifts
never increase it. If \eqref{tow:lambda} holds after $\ell$ such
restrictions, we apply \eqref{highexp} with $W=F$, $\mathcal E=Q(\mathcal A|_F)$,
$\varepsilon=1$ and $2C+2$ in place of $C$ to~obtain
\[
 2^{-\ell}(Y+1)\ge N\ge |F|\ge
 Y\exp\left(-O_C\left(\frac{\log Y\log\log Y}{\log P}\right)\right).
\]
Thus there are $O_C(1+\log Y\log\log Y/\log P)$ steps of
type (ii), including a possible last step at which
\eqref{tow:lambda} fails.

Let $\lambda_i$ denote the largest eigenvalue after $i$ steps.
By Lemma~\ref{tow:step}, we have $\lambda_i\ge(1-\varepsilon_i)\lambda_{i-1}$,
where $\varepsilon_i\ge0$ and
\begin{align*}
 \sum_i\varepsilon_i
 &\ll_C \frac{\lceil2\log Y/\log P\rceil}{(\log Y)^8}
       +\left(1+\frac{\log Y\log\log Y}{\log P}\right)
        \frac{(\log\log Y)^4}{(\log P)^2}\\
 &\ll_C (\log Y)^{-7}+\frac{(\log Y)(\log\log Y)^5}{(\log P)^3}\\
 &\ll_C (\log Y)^{-7}+(\log Y)^{-0.05}(\log\log Y)^5=o(1).
\end{align*}
Here we used $(\log P)^3\ge (\log Y)^{1.05}$ from \eqref{tow:range}.
The estimate includes a possible first step at which
\eqref{tow:lambda} fails. At the end of
the iteration, we therefore have
\[
 \lambda\ge\lambda_0\prod_i(1-\varepsilon_i)
 \ge(\log Y)^{-C}\left(1-\sum_i\varepsilon_i\right)>\tfrac12(\log Y)^{-C}.
\]
Hence the iteration stops because $R\mathcal H\ge Y^2$, where
$R$ is the product of the lifting primes and $\mathcal H$ is
the initial precision.

For the final configuration, choose $F$ as in \eqref{tow:dense}
and apply Lemma~\ref{high} to $F$ with $2C+2$ in place of $C$.
At least $Y/E$ points of $F$ satisfy \eqref{tow:conclusion} at
precision $R\mathcal H$, with $C'$ in \eqref{tow:cost} depending
only on $C$. Multiplying by $R$ as in the calculation following
Lemma~\ref{high} proves the result for the original frequencies.
\end{proof}

\section{Hecke amplification for twisted sums}\label{sec:geom}

In view of Proposition~\ref{base}, we write
\begin{samepage}
\[
 e(\alpha n)=e_q(an)n^{it}e(\varphi(n)),
\]
where
\[
 \varphi(x)=\left(\alpha-\frac aq\right)x-\frac{t}{2\pi}\log x.
\]
\end{samepage}
In Lemma~\ref{lem:blocks}, we choose $\alpha$ in its residue
class modulo one so that
\[
 |\varphi'(x)|=\left|\alpha-\frac aq-\frac{t}{2\pi x}\right|
 \ll H^{-1/2}
\]
throughout the interval of summation. We may thus include
$e(\varphi(x))$ in the weight $\varpi(x)$ below.

\begin{proposition}\label{prop:geom}
Let $C>0$, $2\le H\le T$ and $V=H^{1/10^7}$.
Suppose that $\varpi$ is a smooth complex-valued function on $(0,\infty)$
supported in $(0,CT]$ and satisfying
\[
 |\varpi(x)|\ll1,\qquad
 |\varpi'(x)|\ll H^{-1/2}.
\]
\begin{samepage}
\noindent Then, uniformly for coprime integers $a,q$ with $1\le q\le V$
and real $t$ with $|t|\le TV$, we have
\begin{equation}\label{eq:geom}
 \left|\sum_{n\ge1}\widetilde{\lambda}_f(n)e_q(an)n^{it}\varpi(n)\right|
 \ll_C T V^{-1/2}.
\end{equation}
The implied constant depends only on $C$ and the bounds for
$\varpi$ and $\varpi'$.
\end{samepage}
\end{proposition}

Away from $t=\pm T$, we use Hecke amplification. For each
nonexceptional triple $(\gamma,k,k')$, a small phase gradient
forces $n$ to lie in one of at most two short intervals
by \eqref{geo:quadratic}. Near $t=\pm T$ the factor $(t/T)^2-1$
in the leading coefficient is small. We then send the cusp
$k-a/q$ to infinity and use \eqref{geo:small-momentum} to
separate the Fourier modes in \eqref{geo:pair}.

\subsection{The test function}

We choose $\Phi$ so that one Bessel phase cancels in the
pairing with $\overline f$. First, by Cauchy's inequality and
\eqref{second}, for $0<X\le CT$, we have
\[
 \sum_{n\le X}|\widetilde{\lambda}_f(n)|
 \le\sqrt X\left(\sum_{n\le CT}|\widetilde{\lambda}_f(n)|^2\right)^{1/2}
 \ll_C\sqrt{XT}.
\]
For bounded $V$, \eqref{eq:geom} follows on setting $X=CT$.
We may therefore assume that $V$ is sufficiently large in terms
of $C$, so that $2/V<C$. Reduce $a$ modulo $q$ to $0\le a<q$ and let
\begin{equation}\label{geo:scales}
 s=t/T,\qquad P=V^{100},\qquad \eta=V^{-10000},\qquad
 \tau=V^{-1000}.
\end{equation}
Here $T\ge H=V^{10^7}$. The cutoffs $\vartheta_0,g_1,\vartheta_{\mathrm h}$ below
depend only on $C$.

Choose $\vartheta_0\in C^\infty((0,\infty))$ such that
\[
 \vartheta_0(u)=0\quad(0<u\le1),\qquad \vartheta_0(u)=1\quad(u\ge2).
\]
For $\varpi_0(x)=\varpi(x)\vartheta_0(Vx/T)$, we have
\begin{samepage}
\[
 |\varpi_0'(x)|\ll H^{-1/2}+V/T\ll H^{-1/2}
\]
and
\[
 \sum_{n\ge1}|\widetilde{\lambda}_f(n)|\,|\varpi(n)-\varpi_0(n)|
 \ll\sum_{n\le2T/V}|\widetilde{\lambda}_f(n)|\ll TV^{-1/2}.
\]
\end{samepage}

Choose a compact interval $J\subset(0,1/(4\pi(C+1)))$ of
positive length. For $p=n/T\in(0,C+1]$ and $y\in J$,
$2\pi py<1/2$. It follows from \eqref{wkb} that
\begin{equation}\label{geo:coeff}
 \widehat f_y(n)=\frac{\widetilde{\lambda}_f(n)}{\sqrt T}
 \left(\sum_{\pm} g_\pm(p,y)\exp\big(\pm iT\Psi(2\pi py)\big)
       +O(T^{-1})\right),
\end{equation}
where
\[
 g_\pm(p,y)=c_f\sqrt{2\pi}\,
      \frac{\pm e(\pm1/8)}{2i}\,
      \frac{\sqrt y}{(1-(2\pi py)^2)^{1/4}}.
\]
Since $|c_f|\asymp1$, all derivatives of $g_\pm$ and $1/g_\pm$
are uniformly bounded on $[0,C+1]\times J$.

Choose $g_1\in C_c^\infty(J^\circ)$ and
$\vartheta_{\mathrm h}\in C_c^\infty(\RR)$ such that
\[
 \int_0^\infty g_1(y)\frac{3\dd y}{\pi y^2}=1,\qquad
 \sum_{j\in\mathbb Z}\vartheta_{\mathrm h}(x+j)=1.
\]
For $y\in J$ and $0<n\le (C+1)T$, define
\[
 \Theta_p(z)=2\pi p x+\Psi(2\pi py),\qquad
 \phi_n(z)=\frac{an}{q}+\frac{t}{2\pi}\log n
                  +\frac{T}{2\pi}\Theta_p(z)
\]
and let
\[
 \Phi(z)=\frac{\vartheta_{\mathrm h}(x)g_1(y)}{\sqrt T}
       \sum_{T/V\le n\le CT}
       \frac{e\big(\phi_n(z)\big)}{\overline{g_+(p,y)}}\varpi_0(n).
\]
Choose $A$ with $\supp\vartheta_{\mathrm h}\subset[-A,A]$ and extend $\Phi$
by zero outside $\mathcal K=[-A,A]\times J$. For $n,m\in\mathbb Z$, we have
\[
 \int_{\RR}\vartheta_{\mathrm h}(x)e((n-m)x)\dd x
 =\int_0^1 e((n-m)x)\dd x=\ind_{n=m}.
\]
Thus only $\overline{\widehat f_y(n)}$ pairs with the $n$th summand. From
\eqref{geo:coeff} we find
\[
 \frac{\exp(iT\Psi(2\pi py))}{\overline{g_+(p,y)}}\,
 \overline{\widehat f_y(n)}
 =\frac{\widetilde{\lambda}_f(n)}{\sqrt T}
 \left(1+\frac{\overline{g_-(p,y)}}{\overline{g_+(p,y)}}
 \exp(2iT\Psi(2\pi py))+O(T^{-1})\right).
\]
The ratio $\overline{g_-(p,y)}/\overline{g_+(p,y)}$ is constant. Since
$-y\frac{\partial}{\partial y}\Psi(2\pi py)=G(2\pi py)\asymp1$, integration by parts gives
\[
 \int_J \exp(2iT\Psi(2\pi py))g_1(y)\frac{\dd y}{y^2}
 =\frac1{2iT}\int_J \exp(2iT\Psi(2\pi py))
      \frac{\mathrm d}{\mathrm d y}\left(\frac{g_1(y)}{yG(2\pi py)}\right)\dd y
 \ll T^{-1}.
\]
The oscillatory integral and the error in \eqref{geo:coeff} together
contribute $O(T^{-2}\sum_{n\le CT}|\widetilde{\lambda}_f(n)|)=O(T^{-1})$.
Using the normalization of $g_1$, we obtain
\begin{equation}\label{geo:pair}
 \int_{\HH}\Phi(z)\overline{f(z)}\dnu(z)
 =\frac1T\sum_{n\ge1} \widetilde{\lambda}_f(n)e_q(an)n^{it}\varpi_0(n)+O(T^{-1}).
\end{equation}
Applying Parseval's identity on the unit intervals covering $\supp\vartheta_{\mathrm h}$, we find
\[
 \|\Phi\|_{L^2(\HH)}^2
 \ll\frac1T\int_{\supp g_1}\sum_{n\le CT}
       \frac{|\varpi_0(n)|^2}{|g_+(n/T,y)|^2}\frac{\dd y}{y^2}
 \ll1.
\]

\subsection{Localization by a first difference}

We restrict $\frac{\partial \phi_n}{\partial n}$ to a neighborhood of the integers.
For real $n\in[T/V-1,CT+1]$, let
\[
 R=\frac{T}{2\pi n},\qquad g=\sqrt{1-y^2/R^2},\qquad
 c=x-gR,\qquad C_k=k-a/q\quad(k\in\mathbb Z).
\]
Since $u\Psi'(u)=-G(u)$ and
\[
 \frac{\partial R}{\partial n}=-\frac Rn,\qquad
 \frac{\partial}{\partial n}(gR)=\frac{\partial}{\partial n}\sqrt{R^2-y^2}=-\frac R{ng},
\]
we have on $\mathcal K$
\begin{equation}\label{geo:phase-n}
 \frac{\partial \phi_n}{\partial n}=c+a/q+sR,\qquad
 \frac{\partial^2 \phi_n}{\partial n^2}=(g^{-1}-s)\frac{R}{n}\ll\frac{V^3}{T}.
\end{equation}
Here $g\gg1$, $R\ll V$, $|s|\le V$ and $n\gg T/V$.

Choose $g_0\in C_c^\infty(\RR)$ supported on $[-2,2]$ and
equal to one on $[-1,1]$. Let $\Phi_k$ denote the sum $\Phi$
with the additional factor
\[
 g_0\left(\frac{\frac{\partial \phi_n}{\partial n}-k}{\eta}\right)
 =g_0\left(\frac{c+sR-C_k}{\eta}\right)
\]
in the $n$th summand. Since $|c|+|sR|\ll V^2$, only
$|k|\ll V^2$ occur. We claim that in $L^2(\HH,\nu)$,
\begin{equation}\label{geo:loc}
 \|\Phi_k\|_2\ll1,\qquad
 \left\|\Phi-\sum_k\Phi_k\right\|_2\ll V^{-10000}.
\end{equation}
We prove the first estimate in a slightly more general form.
Let $\mathcal N\subset[T/V,CT]\cap\mathbb Z$, $g_*\in C_c^\infty(\RR)$
and $a_n\in L^\infty(J)$ with $\|a_n\|_\infty\le1$. Then
\begin{equation}\label{geo:restricted}
 \left\|\frac1{\sqrt T}\sum_{n\in \mathcal N} a_n(y)e\big(\phi_n(z)\big)
 g_*\left(\frac{c+sR-C_k}{\eta}\right)
 \right\|_{L^2(\mathcal K)}
 \ll_{g_*}\left(\frac{|\mathcal N|}T\right)^{1/2}.
\end{equation}
By Fourier inversion, we have
\[
 g_*\left(\frac{c+sR-C_k}{\eta}\right)
 =\int_{\RR}\widehat g_*(\xi)e(\xi x/\eta)
              e\left(\frac{\xi((s-g)R-C_k)}{\eta}\right)\dd\xi .
\]
By Minkowski's inequality we may omit the common factor
$e(\xi x/\eta)$ inside the norm for each $\xi$. Only $e(nx)$ then
depends on $x$. By Parseval's identity on unit intervals covering
$[-A,A]$, the left-hand side of \eqref{geo:restricted} is at most
\[
 C_{\mathcal K}\int_{\RR}|\widehat g_*(\xi)|
 \left(\frac1T\sum_{n\in \mathcal N}\|a_n\|_\infty^2\right)^{1/2}\dd\xi
 \le C_{\mathcal K}\|\widehat g_*\|_1\left(\frac{|\mathcal N|}{T}\right)^{1/2}.
\]
With $g_*=g_0$, this proves the first bound in \eqref{geo:loc},
since $\vartheta_{\mathrm h}$ and $g_1(y)\varpi_0(n)/\overline{g_+(p,y)}$ are bounded.

For the second bound, write $\phi_n(z)=nx+\beta_n(y)$ and let
$\xi_n(y)=\frac{\partial \beta_n}{\partial n}(y)$. Define
\[
 D(v)=\frac{1-\sum_{k\in\mathbb Z}g_0((v-k)/\eta)}{e(v)-1},
\]
where $D(v)=0$ for $v\in\mathbb Z$. The numerator vanishes
for $\|v\|\le\eta$, so $D$ is smooth and periodic.
For $\|v\|\ge\eta$ we have $|e(v)-1|\gg\eta$, while the
$j$th derivative of the numerator is $O_j(\eta^{-j})$. Hence
$\|D^{(j)}\|_\infty\ll_j\eta^{-1-j}$. Integrating by parts three times for $l\ne0$, we find
\[
 |\widehat D(l)|\ll\eta^{-4}(1+|l|)^{-3},\qquad
 \sum_l(1+|l|)|\widehat D(l)|\ll\eta^{-4}.
\]
Since $\frac{\partial \phi_n}{\partial n}(z)=x+\xi_n(y)$, the multiplier in
$\Phi-\sum_k\Phi_k$ is $D(x+\xi_n(y))(e(x+\xi_n(y))-1)$. Expand
$D$ in its Fourier series. For each $l\in\mathbb Z$ and
$y\in J$, let
\[
 c_{n,l}=\frac{\varpi_0(n)e(l\xi_n(y))}{\overline{g_+(n/T,y)}},
 \qquad d_{n,l}=c_{n,l}\big(e(\xi_n(y))-e(\beta_{n+1}(y)-\beta_n(y))\big)
\]
for $T/V\le n\le CT$, and extend both coefficients by zero.
Shifting the index in the term containing
$e(\phi_{n+1}(z))$, we obtain
\begin{align*}
 &e(lx)\sum_n c_{n,l}\big(e(x+\xi_n(y))-1\big)e(\phi_n(z))\\
 &\quad=e(lx)\sum_n c_{n,l}\big(e(\phi_{n+1}(z))-e(\phi_n(z))\big)
       +e((l+1)x)\sum_n d_{n,l}e(\phi_n(z))\\
 &\quad=\sum_n\big((c_{n-1,l}-c_{n,l})e(\beta_n(y))
              +d_{n-1,l}e(\beta_{n-1}(y))\big)e((n+l)x).
\end{align*}
For $T/V\le n\le CT+1$, we use \eqref{geo:phase-n}, Taylor's formula
and the vanishing of $\varpi_0$ at the endpoints to obtain
\begin{samepage}
\[
 |c_{n-1,l}-c_{n,l}|\ll \|\varpi_0'\|_\infty+T^{-1}+|l|V^3/T
              \ll H^{-1/2}+(1+|l|)V^3/T
\]
and
\[
 |d_{n-1,l}|\ll|\xi_{n-1}(y)-(\beta_n(y)-\beta_{n-1}(y))|
          \le\sup_{n-1\le u\le n}\left|\frac{\partial^2 \phi_u}{\partial u^2}(z)\right|\ll V^3/T.
\]
\end{samepage}
Applying Parseval's identity for each $l$ and summing by the
triangle inequality, we obtain
\begin{align*}
 \left\|\Phi-\sum_k\Phi_k\right\|_2
 &\ll\sum_l|\widehat D(l)|\sup_{y\in J}
 \left(\frac1T\sum_n\big(|c_{n-1,l}-c_{n,l}|^2+|d_{n-1,l}|^2\big)\right)^{1/2}\\
 &\ll\sum_l|\widehat D(l)|\big(H^{-1/2}+(1+|l|)V^3/T\big)\\
 &\ll\eta^{-4}(H^{-1/2}+V^3/T)\ll V^{-10000}.
\end{align*}
This proves \eqref{geo:loc}, since $\eta=V^{-10000}$ and
$T\ge H=V^{10^7}$.

\subsection{Hecke matrix coefficients}

We first consider $\big||s|-1\big|\ge\tau$. Let
$\overline\Gamma=\Gamma/\{\pm I_2\}$ and
$\mathcal M_m=\{\gamma\in M_2(\mathbb Z):\det\gamma=m\}/\{\pm I_2\}$
for $m\ge1$, with no primitivity condition. Define the
periodization of $\Phi$ and the normalized Hecke operator $T_m$ by
\[
 \Phi^*(z)=\sum_{\gamma\in\overline\Gamma}\Phi(\gamma z),\qquad
 T_m F(z)=\frac1{\sqrt m}\sum_{\delta\in\overline\Gamma\backslash\mathcal M_m}F(\delta z).
\]
The projection of $\mathcal K$ to $\XX$ has bounded multiplicity,
so $\|\Phi^*\|_{L^2(\XX)}\ll\|\Phi\|_{L^2(\HH)}\ll1$. Also
\[
 \sqrt m\,T_m\Phi^*(z)
 =\sum_{\delta\in\overline\Gamma\backslash\mathcal M_m}
    \sum_{\gamma\in\overline\Gamma}\Phi(\gamma\delta z)
 =\sum_{\gamma\in\mathcal M_m}\Phi(\gamma z).
\]
Right multiplication by $\overline\Gamma$ permutes
$\mathcal M_m$. Unfolding $\Phi^*$ in the first and second
arguments, respectively, we obtain
\begin{samepage}
\begin{subequations}\label{geo:unfold}
\begin{equation}\label{geo:unfold:a}
 \langle\Phi^*,f\rangle
 =\int_{\HH}\Phi(z)\overline{f(z)}\dnu(z)
\end{equation}
and
\begin{equation}\label{geo:unfold:b}
 \langle T_m\Phi^*,\Phi^*\rangle
 =\frac1{\sqrt m}\sum_{\gamma\in\mathcal M_m}
   \int_{\HH}\Phi(\gamma z)\overline{\Phi(z)}\dnu(z).
\end{equation}
\end{subequations}
\end{samepage}

Let $1\le m\le16P^4$. If
$\gamma=\left(\begin{smallmatrix}a'&b'\\c'&d'\end{smallmatrix}\right)\in\mathcal M_m$
and $z,\gamma z\in\mathcal K$, we have
\[
 |c'z+d'|^2=\frac{m\Im z}{\Im(\gamma z)}\asymp m,\qquad
 |a'z+b'|=|\gamma z|\,|c'z+d'|\ll\sqrt m.
\]
Since $\Im z\gg1$ and $|z|\ll1$, all four entries are
$O(\sqrt m)=O(P^2)$. Thus $O(P^8)$ matrices occur as $m$
varies.
By \eqref{geo:loc}, $\|\sum_k\Phi_k\|_2\ll1$. Applying Cauchy's
inequality and using the invariance of $\dnu$, we obtain
\[
 \int_\HH\Phi(\gamma z)\overline{\Phi(z)}\dnu(z)
 =\sum_{k,k'}\int_\HH\Phi_{k'}(\gamma z)
          \overline{\Phi_k(z)}\dnu(z)+O(V^{-10000}).
\]
There are $O(P^8V^4)=O(V^{804})$ triples $(\gamma,k,k')$.

For each triple, we translate $z$ and $\gamma z$ by $-C_k$ and
$-C_{k'}$, respectively. Let
\[
 \begin{pmatrix}\alpha&\beta\\ \gamma_0&\delta\end{pmatrix}
 =\begin{pmatrix}1&-C_{k'}\\0&1\end{pmatrix}
 \gamma\begin{pmatrix}1&C_k\\0&1\end{pmatrix}.
\]
We call the triple exceptional if this matrix is diagonal
or antidiagonal. For $\gamma$ as above, we have
\[
 \gamma_0=c',\quad \alpha=a'-C_{k'}c',\quad
 \delta=c'C_k+d',\quad \beta=\alpha C_k+b'-C_{k'}d'.
\]
Since $qC_k,qC_{k'}\in\mathbb Z$ and $|C_k|+|C_{k'}|\ll V^2$, it follows that
\[
 q\alpha,q\delta,q^2\beta,\gamma_0\in\mathbb Z,\qquad
 |\alpha|+|\delta|\ll\sqrt m\,V^2,\quad |\gamma_0|\ll\sqrt m.
\]
Let $z'=x'+iy'=\gamma z$. For the $n'$th term of $\Phi_{k'}(z')$,
write $p'=n'/T$ and $R'=T/(2\pi n')$. Define
\[
 \zeta=z-C_k,\qquad \zeta'=z'-C_{k'}=\frac{\alpha \zeta+\beta}{D_0},
 \qquad D_0=\gamma_0 \zeta+\delta .
\]
For $z,z'\in\mathcal K$, $|D_0|^2=my/y'\asymp m$.
On the support of the $n$th summand of $\Phi_k$,
$\zeta+sR=gR+iy+O(\eta)$.
\begin{samepage}
Since $g^2R^2+y^2=R^2$ and $1\ll R\ll V$, we have
\begin{subequations}\label{geo:gradient}
\begin{equation}\label{geo:gradient:a}
 |\zeta+sR|^2=R^2+O(R\eta)
\end{equation}
and
\begin{equation}\label{geo:gradient:b}
 y\left(\frac{\partial}{\partial x}+i\frac{\partial}{\partial y}\right)\Theta_p
    =y/R-ig=-i(\zeta+sR)/R+O(\eta/R).
\end{equation}
\end{subequations}
\end{samepage}
Suppose that some point $z$ in the common support satisfies
\begin{equation}\label{geo:critical}
 |\nabla F(z)|\le\eta,\qquad F(z)=\Theta_{p'}(\gamma z)-\Theta_p(z),
\end{equation}
where $\nabla$ is the Euclidean gradient. Since $\gamma'(z)=m/D_0^2$,
the chain rule gives
\[
 y\left(\frac{\partial}{\partial x}+i\frac{\partial}{\partial y}\right)\bigl[\Theta_{p'}(\gamma z)\bigr]
 =\frac{D_0}{\overline{D_0}}\,
   y'\left(\frac{\partial}{\partial x'}+i\frac{\partial}{\partial y'}\right)\Theta_{p'}(z').
\]
By \eqref{geo:gradient:b} and \eqref{geo:critical}, we obtain
\[
 \frac{\zeta+sR}{R}
 =\frac{D_0}{\overline{D_0}}\frac{\zeta'+sR'}{R'}+O(\eta),
\]
and, on clearing denominators, we find
\[
 R'(\zeta+sR)\overline{D_0}
 =R(\alpha\zeta+\beta+sR'D_0)+O(\sqrt m\,V^2\eta).
\]
To eliminate $\overline\zeta$ use \eqref{geo:gradient:a} in the form
\[
 (\zeta+sR)\overline{\zeta}
 =|\zeta+sR|^2-sR(\zeta+sR)
 =(1-s^2)R^2-sR\zeta+O(R\eta).
\]
The additional error is $O(RR'|\gamma_0|\eta)$, so
$|U_1\zeta+RU_2|\ll\sqrt m\,V^2\eta$, where
\[
 U_1=R'(\delta-2s\gamma_0 R)-R\alpha,\qquad
 U_2=R'\gamma_0(1-s^2)R-\beta.
\]
Taking imaginary parts first and then real parts, and using
$|\zeta|\ll V^2$, we find
\[
 |U_1|\ll\frac{\sqrt m\,V^2\eta}{y}\ll\sqrt m\,V^2\eta,\quad
 |U_2|\ll\frac{\sqrt m\,V^2\eta+|U_1\zeta|}{R}\ll\sqrt m\,V^4\eta.
\]
Eliminating $R'$, we obtain the following bound for a polynomial
of degree at most two in $R$.
\begin{equation}\label{geo:quadratic}
 \begin{aligned}
 P_2(R)&\coloneqq\alpha\gamma_0(s^2-1)R^2-2s\beta\gamma_0R+\beta\delta\\
     &=\gamma_0(1-s^2)R U_1-(\delta-2s\gamma_0 R)U_2
       \ll m V^6\eta .
 \end{aligned}
\end{equation}
For a nonexceptional triple $(\gamma,k,k')$, the translated matrix has
a column with two nonzero entries, since $m\ne0$. Thus
$(q\alpha\gamma_0,q^3\beta\delta)\in\mathbb Z^2\setminus\{(0,0)\}$.
Since $|s^2-1|=(|s|+1)\big||s|-1\big|\ge\tau$, we~have
\[
 \max\{|\alpha\gamma_0(s^2-1)|,|\beta\delta|\}
 \ge\min\{\tau/q,q^{-3}\}\ge V^{-3}\tau .
\]
Choose $L_0$ larger than the implied constant in
\eqref{geo:quadratic} and define
\[
 \mathcal N=\{n\in\mathbb Z:T/V\le n\le CT,\ |P_2(R)|\le L_0mV^6\eta\}.
\]
In $[1/(2\pi C),V/(2\pi)]$ the inequality $|P_2(R)|\le L_0mV^6\eta$
defines at most two closed intervals. If one has length $b_1>0$,
let $u_0,u_2$ be its endpoints and $u_1$ its midpoint.
By interpolation, we have
\[
 P_2(R)=\sum_{i=0}^2 P_2(u_i)\prod_{j\ne i}\frac{R-u_j}{u_i-u_j}.
\]
As $|u_i|\ll V$ and $|u_i-u_j|\ge b_1/2$ for $i\ne j$, each coefficient is $O(mV^8\eta/b_1^2)$. Thus
\[
 V^{-3}\tau\ll mV^8\eta/b_1^2,
\]
whence
\[
 b_1^2\ll mV^{11}\eta/\tau\ll V^{400+11-10000+1000}=V^{-8589}.
\]
Since $\left|\frac{\mathrm d n}{\mathrm d R}\right|=T/(2\pi R^2)\ll_C T$ and $T\ge V^{10^7}$, we have
\[
 |\mathcal N|\ll_C 1+TV^{-8589/2}\ll_C TV^{-4000}.
\]
For each nonexceptional triple, $\mathcal N$ is independent of $n'$ and
$z$. Denote the subsum of $\Phi_k$ over $\mathcal N$ by $\Phi_{k,\mathcal N}$.
By \eqref{geo:restricted},
$\|\Phi_{k,\mathcal N}\|_2\ll(|\mathcal N|/T)^{1/2}\ll V^{-2000}$. Thus from
\eqref{geo:loc} and Cauchy's inequality we deduce
\begin{align*}
 \sum_{\substack{(\gamma,k,k')\\\text{nonexceptional}}}
 \left|\int_\HH \Phi_{k'}(\gamma z)
             \overline{\Phi_{k,\mathcal N}(z)}\dnu(z)\right|
 &\le\sum_{\substack{(\gamma,k,k')\\\text{nonexceptional}}}
       \|\Phi_{k'}\|_2\|\Phi_{k,\mathcal N}\|_2\\
 &\ll V^{804}V^{-2000}=V^{-1196}.
\end{align*}

For $n\notin \mathcal N$ and any $n'$, the corresponding integral is
\[
 \frac1T\int_{\HH}a_0(z)\exp(iTF(z))\dd x\dd y,\qquad
 |\nabla F|>\eta\quad\text{on }\supp a_0,
\]
by \eqref{geo:critical} and \eqref{geo:quadratic}. Here we write
\[
 A_{k,n}(z)=\frac{\vartheta_{\mathrm h}(x)g_1(y)\varpi_0(n)}{\overline{g_+(p,y)}}
             g_0\left(\frac{c+sR-C_k}{\eta}\right)
\]
for $z\in\mathcal K$ and extend $A_{k,n}$ by zero outside $\mathcal K$. Then
\[
 a_0(z)=\frac{3}{\pi y^2}e_q\big(a(n'-n)\big)
        \left(\frac{n'}n\right)^{it}
        A_{k',n'}(\gamma z)\overline{A_{k,n}(z)}.
\]
As $\gamma/\sqrt m$ ranges over a
fixed compact subset of $\mathrm{SL}_2(\RR)$, the derivatives of
$z\mapsto\gamma z$ are uniformly bounded on $\mathcal K$.
The same is true of the gradients
\[
 \nabla\Theta_p=(1/R,-g/y),\qquad
 \nabla(x-gR)=(1,y/(gR)).
\]
Let $B_F=\nabla F/|\nabla F|^2$ near $\supp a_0$. For every
$j\ge0$, we have
\[
 |\nabla^j a_0|\ll_j\eta^{-j},\qquad
 |\nabla^j B_F|\ll_j\eta^{-1-j}.
\]
Each derivative of a cutoff costs a factor $\eta^{-1}$.
The bound for $B_F$ follows from $|\nabla F|>\eta$ and the
homogeneity of $v\mapsto v/|v|^2$. Using $B_F\cdot\nabla F=1$,
we integrate by parts twice to obtain
\begin{align*}
 &\frac1T\int_{\HH}a_0(z)\exp(iTF(z))\dd x\dd y\\
 &\qquad=-\frac1{T^3}\int_{\HH}
 \operatorname{div}\big(B_F\operatorname{div}(a_0B_F)\big)(z)
 \exp(iTF(z))\dd x\dd y
 \ll T^{-3}\eta^{-4}.
\end{align*}
In the last step, we used
\[
 \sum_{j_1+j_2+j_3=2}
 |\nabla^{j_1}a_0|\,|\nabla^{j_2}B_F|\,|\nabla^{j_3}B_F|
 \ll\eta^{-4}.
\]
Summing over the $O(T^2)$ pairs $(n,n')$ per triple and
including the localization error, we obtain a total contribution of
\[
 O\big(V^{-1196}+V^{804}(T^{-1}\eta^{-4}+V^{-10000})\big)
 =O(V^{-1000})
\]
from the nonexceptional triples.

For $(m,k,k')$, the exceptional matrices satisfy either
$\alpha\delta=a'd'=m$ or $-\gamma_0(q^2\beta)=mq^2$.
Thus, up to sign, we have
\[
 (\alpha,\delta)=(d,m/d)\quad(d\mid m)
 \quad\text{or}\quad
 (\gamma_0,q^2\beta)=(d,-mq^2/d)\quad(d\mid mq^2),
 \qquad d>0.
\]
For each choice, the inverse translations determine at most one
integral matrix. Thus
\[
 \#\{\gamma\in\mathcal M_m:(\gamma,k,k')\text{ is exceptional}\}
 \ll d(m)+d(mq^2)\ll V,
\]
since $mq^2\le16V^{402}$ and $d(n)\ll n^{1/1000}$. By
\eqref{geo:loc} and Cauchy's inequality each integral is $O(1)$.
Summing over the $O(V^4)$ pairs $(k,k')$ and restoring the
factor $m^{-1/2}$ in \eqref{geo:unfold:b}, we obtain for $1\le m\le16P^4$
\begin{equation}\label{geo:hecke}
 \big|\langle T_m\Phi^*,\Phi^*\rangle\big|
 \ll V^5m^{-1/2}+V^{-1000}.
\end{equation}

\subsection{Amplification}\label{sec:amplification}

In terms of the upper triangular representatives of
$\overline\Gamma\backslash\mathcal M_m$, the Hecke operator $T_m$ takes the form
\[
 T_mF(z)=\frac1{\sqrt m}\sum_{\substack{ad=m\\a,d>0}}
              \sum_{b\bmod d}F\left(\frac{az+b}{d}\right).
\]
In particular,
\[
 T_1=I,\qquad T_m1=\frac1{\sqrt m}\sum_{d\mid m}d.
\]
The sum over $b$ restricts the Fourier modes of $f$ to $n=dj$.
Since $d\sqrt{a/d}=\sqrt m$, we have
\[
 T_m f(z)=\sqrt y\sum_{ad=m}\sum_{j\ne0}
 \rho_f(dj)K_{iT}(2\pi |aj|y)e(ajx).
\]
Comparing the first Fourier coefficients of $T_m f$ and $f$ shows that
\[
 T_m f=\frac{\rho_f(m)}{\rho_f(1)}f=\lambda_f(m)f.
\]

For bounded, compactly supported $F,G$ on $\XX$, extend their
restrictions to a fundamental domain by zero to functions
$F_0,G_0$ on $\HH$. Unfolding as in \eqref{geo:unfold:b} and
substituting $w=\gamma z$, we~obtain
\begin{align*}
 \langle T_m F,G\rangle
 &=\frac1{\sqrt m}\sum_{\gamma\in\mathcal M_m}
       \int_{\HH} F_0(\gamma z)\overline{G_0(z)}\dnu(z)\\
 &=\frac1{\sqrt m}\sum_{\gamma\in\mathcal M_m}
       \int_{\HH} F_0(w)\overline{G_0(\gamma^{-1}w)}\dnu(w)
 =\langle F,T_m G\rangle,
\end{align*}
since $\gamma\mapsto m\gamma^{-1}$ permutes $\mathcal M_m$. By positivity the same unfolding applies
to $|F|^2$ and $1$. By Cauchy's inequality, we therefore have
\[
 \|T_m F\|_2^2\le (T_m1)\langle T_m(|F|^2),1\rangle
 =(T_m1)\langle |F|^2,T_m1\rangle
 =(T_m1)^2\|F\|_2^2.
\]
By density $T_m$ extends to a bounded self-adjoint operator on
$L^2(\XX)$.

In the expansion of $T_mT_n F$, let $ad=m$, $uv=n$ and
$r=(u,d)$. For each $k\bmod dv$, the congruence
\[
 ub+cd\equiv k\pmod{dv},\qquad 0\le b<d,\quad 0\le c<v,
\]
has no solution unless $r\mid k$, in which case there are $r$
choices for $b$ modulo $d$, each determining $c$ modulo $v$.
Hence, with $a'=au/r$ and $d'=dv/r$, we have
\[
 \sum_{0\le b<d}\sum_{0\le c<v}
 F\left(\frac{auz+ub+cd}{dv}\right)
 =r\sum_{k\bmod d'}F\left(\frac{a'z+k}{d'}\right).
\]
Conversely, for each $r\mid(m,n)$ and $a'd'=mn/r^2$, let
$a'/(m/r)=h/j$ in lowest terms. Then $j\mid m/r$ and $h\mid n/r$,
since $d'=(n/r)j/h$. Thus $u/d=h/j$ and $(u,d)=r$ determine
the unique choice
\[
 u=rh,\qquad d=rj,\qquad a=m/(rj),\qquad v=n/(rh).
\]
Consequently,
\[
 T_mT_nF(z)=\sum_{r\mid(m,n)}\frac r{\sqrt{mn}}
 \sum_{a'd'=mn/r^2}\sum_{k\bmod d'}F\left(\frac{a'z+k}{d'}\right)
 =\sum_{r\mid(m,n)} T_{mn/r^2}F(z).
\]

For each prime $\ell\in[P,2P]$, we have
$\lambda_f(\ell^2)=\lambda_f(\ell)^2-1$, so we may choose
$m_\ell\in\{\ell,\ell^2\}$ with $|\lambda_f(m_\ell)|\ge1/2$.
Define
\[
 \mathcal T=\sum_{\ell\in[P,2P]\ {\rm prime}}
       \operatorname{sgn}(\lambda_f(m_\ell))T_{m_\ell}.
\]
By the prime number theorem, self-adjointness of $\mathcal T$
and $\|f\|_2=1$, we obtain
\[
 \frac P{\log P}|\langle\Phi^*,f\rangle|
 \ll\left(\sum_\ell|\lambda_f(m_\ell)|\right)|\langle\Phi^*,f\rangle|
 =|\langle\mathcal T\Phi^*,f\rangle|\le\|\mathcal T\Phi^*\|_2.
\]
If $\ell\ne\ell'$, then
$T_{m_\ell}T_{m_{\ell'}}=T_{m_\ell m_{\ell'}}$ with
$P^2\le m_\ell m_{\ell'}\le16P^4$. For $\ell=\ell'$, we use
\[
 T_\ell^2=T_{\ell^2}+I,\qquad
 T_{\ell^2}^2=T_{\ell^4}+T_{\ell^2}+I.
\]
Expanding $\|\mathcal T\Phi^*\|_2^2$ and applying
\eqref{geo:hecke} to the nonidentity terms, we obtain
\[
 \|\mathcal T\Phi^*\|_2^2
 \ll\frac P{\log P}\|\Phi^*\|_2^2+
 \left(\frac P{\log P}\right)^2
 \left(\frac{V^5}P+V^{-1000}\right),
\]
whence
\[
 |\langle\Phi^*,f\rangle|^2
 \ll\frac{\log P}P+\frac{V^5}P+V^{-1000}\ll V^{-95}.
\]

\subsection{The range near the spectral parameter}

Suppose that $\big||s|-1\big|<\tau$. We move $C_k=k-a/q$
to infinity. For each $k$ with $\Phi_k\not\equiv0$, use
$(a-qk,q)=1$ to choose
\[
 \gamma_{q,k}=\begin{pmatrix}u_k&v_k\\q&a-qk\end{pmatrix}
       \in\mathrm{SL}_2(\mathbb Z),\qquad |u_k|\le q.
\]
For $w=x'+iy'=\gamma_{q,k} z$, we have
\begin{samepage}
\[
 w=\frac{u_kz+v_k}{q(z-C_k)}
   =\frac{u_k}{q}-\frac{1}{q^2(z-C_k)}
\]
and
\[
 y'=\frac{y}{q^2|z-C_k|^2},\qquad
 \frac{\partial z}{\partial x'}=q^2(z-C_k)^2.
\]
\end{samepage}
On $\mathcal K$, $1\ll y\le|z-C_k|\ll V^2$, so
$|x'|\ll1$ and $V^{-6}\ll y'\ll1$ uniformly in $k$. Let
\[
 \widetilde F_k(w)=\sum_{j\in\mathbb Z}\Phi_k\bigl(\gamma_{q,k}^{-1}(w+j)\bigr).
\]
Thus $\widetilde F_k$ is supported on the strip
\[
 \mathcal S=\{x'+iy':x'\in\RR/\mathbb Z,\ c_1V^{-6}\le y'\le c_2\}
\]
for fixed $c_1,c_2>0$. The translates have bounded overlap,
so by Cauchy's inequality and \eqref{geo:loc} we have
\[
 \|\widetilde F_k\|_{L^2(\mathcal S)}^2
 \ll \int_{\mathcal S}\sum_{j\in\mathbb Z}
       \bigl|\Phi_k\bigl(\gamma_{q,k}^{-1}(w+j)\bigr)\bigr|^2\dnu(w)
 =\|\Phi_k\|_{L^2(\HH)}^2\ll1.
\]
By automorphy and periodicity of $f$, we obtain
\begin{equation}\label{geo:strip}
 \int_{\HH}\Phi_k(z)\overline{f(z)}\dnu(z)
 =\int_{\mathcal S}\widetilde F_k(w)\overline{f(w)}\dnu(w).
\end{equation}
We write
\[
 \langle F,G\rangle_{\mathcal S}
 =\int_{\mathcal S}F(w)\overline{G(w)}\dnu(w).
\]
For $Z=T\tau^{1/2}=TV^{-500}$, let $F_{\le Z}$ and $F_{>Z}$
denote the projections onto the modes $|m|\le Z$ and $|m|>Z$
in $x'$. By orthogonality, we find
\[
 \langle\widetilde F_k,f\rangle_{\mathcal S}
 =\langle(\widetilde F_k)_{>Z},f\rangle_{\mathcal S}
  +\langle\widetilde F_k,f_{\le Z}\rangle_{\mathcal S}.
\]

In the original coordinates $\frac{\partial}{\partial x'}$ acts by
\[
 X=q^2\left(((x-C_k)^2-y^2)\frac{\partial}{\partial x}+2y(x-C_k)\frac{\partial}{\partial y}\right).
\]
Write $v=(c+sR-C_k)/\eta$. Since $\frac{\partial \Theta_p}{\partial x}=1/R$,
$\frac{\partial \Theta_p}{\partial y}=-g/y$ and $g^2R^2+y^2=R^2$, we have
\begin{equation}\label{geo:small-momentum}
 \begin{aligned}
 X\Theta_p&=\frac{q^2}R\big((c-C_k)^2-R^2\big)\\
          &=q^2\big((s^2-1)R-2s\eta v+\eta^2 v^2/R\big).
 \end{aligned}
\end{equation}
The bounds $|s^2-1|\le(2+\tau)\tau$ and $1\ll R\ll V$ imply
\[
 Tq^2(\tau V+|s|\eta+\eta^2)\ll TV^3\tau.
\]
Differentiating term by term on $\mathcal K$, we obtain
\[
 X\Phi_k(z)=\frac1{\sqrt T}\sum_{T/V\le n\le CT}
 \bigl((XA_{k,n})(z)+iT A_{k,n}(z)(X\Theta_p)(z)\bigr)e(\phi_n(z)),
 \qquad p=n/T.
\]
Applying \eqref{geo:restricted} with $g_*(v)=v^jg_0(v)$ for
$j=0,1,2$ to the three terms in \eqref{geo:small-momentum},
we see that differentiating the exponential contributes
$O(TV^3\tau)$ to $\|X\Phi_k\|_2$.
For $A_{k,n}$, we use
\[
 \frac{\partial v}{\partial x}=1/\eta,\qquad \frac{\partial v}{\partial y}=y/(gR\eta).
\]
The coefficients of $X$ are $O(V^6)$ on $\mathcal K$.
Factoring them and $\vartheta_{\mathrm h}$ or $\vartheta_{\mathrm h}'$ out of the sum, we
apply \eqref{geo:restricted} with $g_*=g_0$ or $g_0'$ to bound
the contribution from the amplitude by $O(V^6/\eta)$.
By Parseval's identity and bounded overlap, we obtain
\begin{align*}
 \|(\widetilde F_k)_{>Z}\|_{L^2(\mathcal S)}
 &\ll Z^{-1}\left\|\frac{\partial \widetilde F_k}{\partial x'}\right\|_{L^2(\mathcal S)}
 \ll Z^{-1}\|X\Phi_k\|_{L^2(\HH)}\\
 &\ll Z^{-1}(TV^3\tau+V^6/\eta)\ll V^{-497},
\end{align*}
since $T\ge V^{10^7}$.

For $z=x+iy$ in the standard fundamental domain, each lift
to $\mathcal S$ modulo translations corresponds to a primitive
bottom row $(c',d')$ up to sign, with
\[
 (c'y)^2+(c'x+d')^2\ll yV^6.
\]
The row with $c'=0$ is unique up to sign. Otherwise
$|c'|\ll V^3/\sqrt y$ and $|c'x+d'|\ll V^3\sqrt y$, so
\[
 \#\{(c',d')\}\ll1+\frac{V^3}{\sqrt y}(1+V^3\sqrt y)\ll V^6.
\]
Thus $\|f\|_{L^2(\mathcal S)}\ll V^3\|f\|_{L^2(\XX)}=V^3$,
whence
\begin{equation}\label{geo:high}
 \left|\int_{\mathcal S}(\widetilde F_k)_{>Z}(w)\overline{f(w)}\dnu(w)\right|
 \ll V^3 V^{-497}=V^{-494}.
\end{equation}

The constant term $\widehat f_{y'}(0)$ vanishes. For $1\le m\le Z$,
we have $2\pi my'/T\ll\tau^{1/2}$ on $\mathcal S$, so
Section~\ref{sec:fouriernorm} and \eqref{wkb} give
\[
 |\widehat f_{y'}(\pm m)|\ll\sqrt{y'/T}\,|\widetilde{\lambda}_f(m)|.
\]
Applying \eqref{eq:gsq} with $U=T/Z=V^{500}\le T$, we obtain
\[
 \frac1T\sum_{1\le m\le Z}|\widetilde{\lambda}_f(m)|^2
 \ll \frac{1+\log U}{\sqrt U}\ll V^{-250}(1+\log V).
\]
Parseval's identity now gives
\begin{align*}
 \|f_{\le Z}\|_{L^2(\mathcal S)}^2
 &\ll \frac1T\sum_{1\le m\le Z}|\widetilde{\lambda}_f(m)|^2
     \int_{c_1V^{-6}}^{c_2}\frac{\dd y'}{y'}\\
 &\ll V^{-250}(1+\log V)^2.
\end{align*}
Together with \eqref{geo:high} and
$\|\widetilde F_k\|_{L^2(\mathcal S)}\ll1$, this implies
\[
 |\langle\widetilde F_k,f\rangle_{\mathcal S}|
 \ll V^{-494}+V^{-125}(1+\log V).
\]

\begin{proof}[Proof of Proposition~\ref{prop:geom}]
Suppose first that $\big||s|-1\big|<\tau$. Summing \eqref{geo:strip}
over $k$ and using \eqref{geo:loc} with $\|f\|_{L^2(\mathcal K)}\ll1$,
we obtain
\begin{align*}
 \left|\int_{\HH}\Phi(z)\overline{f(z)}\dnu(z)\right|
 &\le\sum_{|k|\ll V^2}|\langle\widetilde F_k,f\rangle_{\mathcal S}|
      +O(V^{-10000})\\
 &\ll V^{-492}+V^{-123}(1+\log V)+V^{-10000}.
\end{align*}
For $\big||s|-1\big|\ge\tau$, the integral equals
$\langle\Phi^*,f\rangle$ by \eqref{geo:unfold:a} and is
$O(V^{-95/2})$ by Section~\ref{sec:amplification}.
In either range, we deduce from \eqref{geo:pair} and the bound for $n\le2T/V$ that
\[
 \frac1T\left|\sum_{n\ge1}\widetilde{\lambda}_f(n)e_q(an)n^{it}\varpi(n)\right|
 \ll_C V^{-95/2}+T^{-1}+V^{-1/2}\ll_C V^{-1/2},
\]
since $T\ge V^{10^7}$. This proves \eqref{eq:geom}.
\end{proof}

\subsection{Short sums with a common twist}

We fix $a,q,t$ and vary the weight with $U$.

\begin{lemma}\label{lem:geomshort}
Let $C,H,V,a,q,t$ be as in Proposition~\ref{prop:geom}.
Suppose that the intervals $U\subset[1,CT]$ are pairwise disjoint
and have length at least $H^{3/4}$. For each $U$, let
$\varpi_U\colon U\to\mathbb C$ be smooth with $|\varpi_U|\le1$ and
$|\varpi_U'|\ll H^{-1/2}$ uniformly in $U$. Then
\[
 \sum_U\left|\sum_{n\in U}\widetilde{\lambda}_f(n)e_q(an)n^{it}\varpi_U(n)\right|
 \ll_C TV^{-1/2},
\]
where the implied constant may also depend on the derivative bound.
\end{lemma}

\begin{proof}
After multiplying each $\varpi_U$ by a constant of modulus one, we
may assume that all the inner sums are nonnegative.
Choose a smooth function $0\le\vartheta_U\le1$
supported in the interior of $U$ with $|\vartheta_U'|\ll H^{-1/2}$
and $\vartheta_U(x)=1$ whenever $x\in U$ and
$\mathrm{dist}(x,\partial U)\ge H^{1/2}$.
By disjointness the function
\[
 \varpi(x)=\sum_U \varpi_U(x)\vartheta_U(x),
\]
with each summand extended by zero, satisfies the hypotheses of
Proposition~\ref{prop:geom}. The number of integers affected by the
cutoffs is at most
\[
 2\sum_U(H^{1/2}+1)\ll\frac{CT}{H^{3/4}}(H^{1/2}+1)
 \ll_C TH^{-1/4}.
\]
By Cauchy's inequality, \eqref{second} and \eqref{eq:geom}, we obtain
\begin{align*}
 &\sum_U\left|\sum_{n\in U}\widetilde{\lambda}_f(n)e_q(an)n^{it}\varpi_U(n)\right|\\
 &\quad\le \left|\sum_{n\ge1}\widetilde{\lambda}_f(n)e_q(an)n^{it}\varpi(n)\right|
 +O_C\left((TH^{-1/4})^{1/2}
       \left(\sum_{n\le CT}|\widetilde{\lambda}_f(n)|^2\right)^{1/2}\right)\\
 &\quad\ll_C TV^{-1/2}+TH^{-1/8}.
\end{align*}
This proves the lemma since $H^{-1/8}\le V^{-1/2}$.
\end{proof}

\section{Short sums with a common frequency}\label{sec:common}

For Theorem~\ref{thm:joint}, we need to bound sums of the form
\[
 \sum_{U\in\mathcal U_I}
 \left|\sum_{n\in U}\widetilde{\lambda}_f^+(n)e(\alpha_I n)\right|
\]
on average over $I$. The subintervals $U\subset I$ are disjoint
and share the same frequency $\alpha_I$.

\subsection{Frequencies close to a common twist}

Suppose $\alpha_I$ is close to $a/q+t/(2\pi x_I)$ for some
$x_I\in\overline I$, with $a,q,t$ independent of $I$.
Proposition~\ref{base} may select intervals of total length only
$TH^{-o(1)}$, so we estimate the cost of removing $\omega_H(n)>0$
separately on each $I$.

\begin{lemma}\label{lem:blocks}
Let $A_0,A_1,c>0$ be fixed. Suppose that $2\le H\le T$,
$1\le E\le H^{10^{-9}}$ and
\[
 T(\log H)^{-A_1}\le X\le cT,\qquad H^{0.9}\le D\le EX/H .
\]
Let $\II$ be a family of disjoint intervals $I\subset[X,2X]$
of length $D$ such that each $I\in\II$ satisfies
\[
 \sum_{n\in I}|\widetilde{\lambda}_f(n)|^2\le D(\log H)^{A_1}.
\]
Let $\alpha_I\in\RR/\mathbb Z$ for $I\in\II$. Suppose there are
coprime integers $a,q$ with $1\le q\le E$ and a real number $t$
with $|t|\le ET$ such that for each $I\in\II$ there is an
$x_I\in\overline I$ satisfying
\[
 \left\|\alpha_I-\frac aq-\frac{t}{2\pi x_I}\right\|\le E/H.
\]
Let $\mathcal U_I$ be a family of disjoint intervals $U\subset I$,
each of length at least $H^{3/4}$. Then
\begin{equation}\label{eq:geomblocks}
 \sum_{I\in\II}\sum_{U\in\mathcal U_I}
 \left|\sum_{n\in U}\widetilde{\lambda}_f(n)e(\alpha_I n)\right|
 \ll_{A_0,A_1,c} TH^{-1/(3\cdot10^7)}+(\log H)^{-A_0}D|\II|.
\end{equation}
The same bound holds with $\widetilde{\lambda}_f(n)$ replaced by
$\widetilde{\lambda}_f^-(n)$ or $\widetilde{\lambda}_f^+(n)$,
uniformly for any set $\PP_H$ of primes not exceeding
$\exp((\log H)^{0.99})$.
\end{lemma}

\begin{proof}
By Cauchy's inequality and \eqref{second}, we may assume $H$
large. Choose the representative of $\alpha_I$ nearest to
$a/q+t/(2\pi x_I)$. For $x\in U\subset I$, let
\[
 \varpi_U(x)=e\big((\alpha_I-a/q)x\big)x^{-it}.
\]
Since $|x-x_I|\le D\le EX/H$ and $x,x_I\ge X$, we have
\[
 \frac{|\varpi_U'(x)|}{2\pi}
 =\left|\alpha_I-\frac aq-\frac t{2\pi x}\right|
 \le\frac EH+\frac{|t|D}{2\pi X^2}
 \ll\frac{E^2(\log H)^{A_1}}H\ll H^{-1/2}.
\]
All the $U$ are disjoint and contained in $[1,2cT]$, as
$X\ge H(\log H)^{-A_1}>1$. Since $|\varpi_U|=1$, $q\le E\le V=H^{1/10^7}$
and $|t|\le ET\le VT$, we obtain by Lemma~\ref{lem:geomshort}
\begin{align*}
 \sum_{I\in\II}\sum_{U\in\mathcal U_I}
 \left|\sum_{n\in U}\widetilde{\lambda}_f(n)e(\alpha_I n)\right|
 &=\sum_{I\in\II}\sum_{U\in\mathcal U_I}
 \left|\sum_{n\in U}\widetilde{\lambda}_f(n)e_q(an)n^{it}\varpi_U(n)\right|\\
 &\ll_c TV^{-1/2}.
\end{align*}

For $\widetilde{\lambda}_f^-$, we retain the terms of order
less than $R=\lfloor(\log H)^{0.005}\rfloor$ in inclusion-exclusion.
The identity
$\sum_{j=0}^{R-1}(-1)^j\binom mj=(-1)^{R-1}\binom{m-1}{R-1}$
for $m\ge1$ implies
\[
 \left|\ind_{\omega_H(n)=0}
       -\sum_{j=0}^{R-1}(-1)^j\binom{\omega_H(n)}j\right|
 \le\binom{\omega_H(n)}R .
\]
In $\binom{\omega_H(n)}R^2$ each union of $j$ primes arises from
at most $3^j$ ordered pairs of sets. For $R\le j\le2R$ and
$p_1<\cdots<p_j$ in $\PP_H$, we have
\[
 d=p_1\cdots p_j\le\exp\big(2(\log H)^{0.995}\big)=o(D),\qquad
 \sum_{\substack{n\in I\\d\mid n}}1\le D/d+1\le 2D/d.
\]
Hence
\begin{align*}
 \sum_{n\in I}\binom{\omega_H(n)}R^2
 &\le 2D\sum_{j=R}^{2R}3^j
     \sum_{\substack{p_1<\cdots<p_j\\p_i\in\PP_H}}
     \frac1{p_1\cdots p_j}\\
 &\le 2D\sum_{j=R}^{2R}
     \left(\frac{3e}{j}\sum_{p\in\PP_H}\frac1p\right)^j
 \ll D2^{-R},
\end{align*}
by $j!\ge(j/e)^j$ and Mertens' estimate
$\sum_{p\in\PP_H}1/p\ll\log\log H=o(R)$.
Since the intervals $U$ are disjoint, Cauchy's inequality and
the second moment bound on $I$ show that the total error on $I$ is at most
\[
 \sum_{n\in I}|\widetilde{\lambda}_f(n)|\binom{\omega_H(n)}R
 \ll D(\log H)^{A_1/2}2^{-R/2}
 \ll_{A_0,A_1} D(\log H)^{-A_0}.
\]

By orthogonality of additive characters, we have
\[
 \sum_{j=0}^{R-1}(-1)^j\binom{\omega_H(n)}j
 =\sum_{\substack{d\mid\prod_{p\in\PP_H}p\\\omega_H(d)<R}}
   \frac{(-1)^{\omega_H(d)}}d\sum_{l\bmod d}e_d(ln).
\]
For sufficiently large $H$, every $d$ in this sum satisfies
\[
 d\le\exp\big(R(\log H)^{0.99}\big)\le H^{1/(6\cdot10^7)},
 \qquad qd\le H^{10^{-9}+1/(6\cdot10^7)}\le V.
\]
We reduce $a/q+l/d$ to lowest terms and apply Lemma~\ref{lem:geomshort}
with the same $\varpi_U$ and $t$. Summing over $d$ and $l$, we obtain
\begin{align*}
 &\sum_{I\in\II}\sum_{U\in\mathcal U_I}
 \left|\sum_{n\in U}\widetilde{\lambda}_f(n)e(\alpha_I n)
       \sum_{j=0}^{R-1}(-1)^j\binom{\omega_H(n)}j\right|\\
 &\qquad\ll_c TV^{-1/2}\sum_{d\le H^{1/(6\cdot10^7)}}\frac1d\sum_{l\bmod d}1
 \le TH^{-1/(3\cdot10^7)}.
\end{align*}
This proves \eqref{eq:geomblocks} for $\widetilde{\lambda}_f^-$.
For $\widetilde{\lambda}_f^+$, we conclude by the triangle inequality.
\end{proof}

\subsection{The common frequency estimate}

With $\PP_H$ as in Section~\ref{sec:outline}, we combine Proposition~\ref{base} and Lemma~\ref{lem:blocks}.

\begin{proposition}\label{common}
Let $H,D$ and $I$ be as in Theorem~\ref{thm:joint}, and let
$K_1>0$ and $H(\log H)^{-K_1}\le J\le H$. For each $I$,
choose a frequency $\alpha_I\in\RR/\mathbb Z$ and a family
$\mathcal U_I$ of disjoint intervals $U\subset I$ of length $J$.
Then for any fixed $A_0>0$, we have uniformly in the $\alpha_I$
\begin{equation}\label{commonest}
 \sum_I\sum_{U\in\mathcal U_I}
 \left|\sum_{n\in U}\widetilde{\lambda}_f^+(n)e(\alpha_I n)\right|
 \ll_{A_0,c,K_1}T(\log H)^{-A_0}.
\end{equation}
The estimate remains valid for intervals $I\subset[1,cT]$
of length at most $K_2D$, provided that every interval of
length $D$ meets at most $K_3$ of them. The implied constant
may then depend also on $K_2$ and $K_3$.
\end{proposition}

\begin{proof}
We prove the second assertion, of which the first is the
case $K_2=1$, $K_3=4$. For bounded $H$, the result follows
from Cauchy's inequality, bounded overlap and \eqref{second}.

Omit intervals with $\mathcal U_I=\varnothing$. Keeping
$\mathcal U_I$ and $\alpha_I$ fixed, extend $I$ to $[x_I,x_I+D']$,
where $x_I=\inf I$ and $D'=\max(1,K_2)D$. Each original interval
with $x-D'\le x_I\le x$ meets $[x-D',x+D]$, so
\[
 \#\{I:x-D'\le x_I\le x\}
 \le K_3\big(\lceil D'/D\rceil+2\big).
\]
Order the intervals by their left endpoints and let $k$ be
the least integer exceeding this bound. The extended intervals
whose indices lie in a given residue class modulo $k$ are
disjoint. They are contained in $[1,c'T]$, where
$c'=(1+\max(1,K_2))c$, and \eqref{range} holds with $D',c'$
in place of $D,c$ for large $H$. We treat each residue class
separately and drop the primes from $D'$ and $c'$.

For each $I$, denote its contribution to \eqref{commonest} by
\[
 M_I=\sum_{U\in\mathcal U_I}
       \left|\sum_{n\in U}\widetilde{\lambda}_f^+(n)e(\alpha_I n)\right|.
\]
Suppose that $\sum_I M_I\ge T(\log H)^{-A_0}$ for arbitrarily
large $H$. Choose $A_1>10(A_0+1)$.

Discard first the intervals meeting $[1,2T(\log H)^{-A_1}]$
and those for which
$\sum_{n\in I}|\widetilde{\lambda}_f(n)|^2>D(\log H)^{A_1}$.
Their total length is at most
\[
 2T(\log H)^{-A_1}+D+
 (\log H)^{-A_1}\sum_{n\le cT}|\widetilde{\lambda}_f(n)|^2
 \ll_c T(\log H)^{-A_1}+D
\]
by disjointness and \eqref{second}.
Of the remaining intervals, $O(1+\log\log H)$ meet a power of
two. Discard these also, together with the intervals for which
$M_I<D(\log H)^{-A_0-1}$. Each $I$ contains at most $D+1\le2D$
integers. By Cauchy's inequality and \eqref{second}, we find
\begin{align*}
 \sum_{I\ \mathrm{discarded}} M_I
 &\ll T^{1/2}\big(T(\log H)^{-A_1}+D(1+\log\log H)\big)^{1/2}
      +T(\log H)^{-A_0-1}\\
 &=o\big(T(\log H)^{-A_0}\big),
\end{align*}
since $D/T\le(\log H)^c/H$. The remaining $I$ lie in
$O(1+\log\log H)=o(\log H)$ dyadic intervals $[X,2X)$.
Within each dyadic interval order the intervals $I$ by their
left endpoints $x_I$ and group their indices modulo $100$.
\begin{samepage}
By the pigeonhole principle there is a family $\II$ for which
\begin{subequations}\label{com:orig}
\begin{equation}\label{com:orig:a}
 T(\log H)^{-A_1}\le X\le cT,\qquad |x_I-x_{I'}|\ge100D\quad(I\ne I')
\end{equation}
and
\begin{equation}\label{com:orig:b}
 M_I\ge D(\log H)^{-A_0-1}\quad(I\in\II),\qquad
 \sum_{I\in\II} M_I\ge T(\log H)^{-A_0-1}.
\end{equation}
\end{subequations}
\end{samepage}
Henceforth $\sum_U$ denotes $\sum_{I\in\II}\sum_{U\in\mathcal U_I}$,
so $\sum_U1\le X/J$.

We first reduce to a multiplicative function of modulus at most one.
Let $M=(\log H)^{A_0+3}$. For $a>0$, Fourier inversion gives
\[
 M\int_{\RR}(a/M)^{i\tau}\frac{\dd\tau}{\pi(1+\tau^2)}
 =M\exp(-|\log(a/M)|)=\min(a,M^2/a).
\]
For $\tau\in\RR$, define the multiplicative function
\[
 g(n;\tau)=
 \begin{cases}
 \operatorname{sgn}(\lambda_f(n))|\lambda_f(n)|^{i\tau}
     &\text{if }\lambda_f(n)\ne0,\\
 0   &\text{otherwise}.
 \end{cases}
\]
Since $0\le a-\min(a,M^2/a)\le a^2/M$ for $a>0$, we have
\[
 \widetilde{\lambda}_f(n)=
 M\int_{\RR}\frac{g(n;\tau)}{(M\sqrt{L(1,\Ad f)})^{i\tau}}
             \frac{\dd\tau}{\pi(1+\tau^2)}
 +O\left(\frac{|\widetilde{\lambda}_f(n)|^2}{M}\right).
\]
By \eqref{com:orig:b}, disjointness and \eqref{second}, we obtain
\begin{align*}
 \frac T{(\log H)^{A_0+1}}
 &\le\sum_{I\in\II} M_I\\
 &\le M\int_{\RR}\sum_U
 \left|\sum_{n\in U}g(n;\tau)\ind_{\omega_H(n)>0}e(\alpha_I n)\right|
 \frac{\dd\tau}{\pi(1+\tau^2)}+O(T/M).
\end{align*}
Thus there is some $\tau\in\RR$ for which
\[
 \sum_U\left|\sum_{n\in U}g(n;\tau)\ind_{\omega_H(n)>0}e(\alpha_I n)\right|
 \gg\frac{T}{M(\log H)^{A_0+1}}=T(\log H)^{-2A_0-4}.
\]

\begin{samepage}
Using the identity
\[
 \ind_{\omega_H(n)>0}=\sum_{\substack{p\in\PP_H\\p\mid n}}\frac1{\omega_H(n)},
\]
we introduce
\[
 \widetilde g(m)=\frac{g(m;\tau)}{1+\omega_H(m)},\qquad
 F_{U,p}=\frac pJ\sum_{pm\in U}\widetilde g(m)e(mp\alpha_I).
\]
\end{samepage}
For $p\in\PP_H$ and $p\nmid m$, multiplicativity implies
$g(pm;\tau)/\omega_H(pm)=g(p;\tau)\widetilde g(m)$. Since $|g(n;\tau)|\le1$, we obtain
\begin{align*}
 &\left|\sum_{n\in U}g(n;\tau)\ind_{\omega_H(n)>0}e(\alpha_I n)
       -J\sum_{p\in\PP_H}\frac{g(p;\tau)}p F_{U,p}\right|\\
 &\qquad\le 2\sum_{p\in\PP_H}\sum_{p^2m\in U}1
 \le 2\sum_{p\in\PP_H}\left(\frac{J}{p^2}+1\right)\\
 &\qquad\ll J\exp\big(-(\log H)^{0.36}\big)+\exp\big((\log H)^{0.99}\big)
 \ll_{A',K_1} J(\log H)^{-A'}
\end{align*}
since $J\ge H(\log H)^{-K_1}$. For $A'>2A_0+4$, the total
error over $U$ is $O_{A',K_1}(X(\log H)^{-A'})=o(T(\log H)^{-2A_0-4})$.
As $|g(p;\tau)|\le1$ and $X\le cT$, it follows that
\[
 \sum_U\sum_{p\in\PP_H}\frac{|F_{U,p}|}{p}
 \gg \frac{T}{J(\log H)^{2A_0+4}}
 \gg \frac{X(\log H)^2}{JM^2}.
\]
Cover $\PP_H$ by $O(\log H)$ dyadic intervals $[P,2P]$.
For some $P$, we then have
\[
 \frac1P\sum_U\sum_{p\in\PP_H\cap[P,2P]}|F_{U,p}|
 \ge\sum_U\sum_{p\in\PP_H\cap[P,2P]}\frac{|F_{U,p}|}p
 \gg\frac{X\log H}{JM^2}.
\]
As in Section~\ref{sec:tower}, let $d$ be the number of primes
in $[P,2P]$. Since $d\ll P$, we have
\begin{equation}\label{com:pairs}
 \sum_U\sum_{p\in\PP_H\cap[P,2P]} |F_{U,p}|\gg \frac{Xd\log H}{JM^2} .
\end{equation}

To compare $p\alpha_I$ and $q\alpha_{I'}$ on the intersection of
$U/p$ and $U'/q$, let $W=J/(PM^2)$ and partition $(0,\infty)$
into $Z=(kW,(k+1)W]$, $k\ge0$. Define
\[
 B_Z(\alpha)=\frac1W\sum_{m\in Z} \widetilde g(m)e(m\alpha).
\]
For $p\in\PP_H\cap[P,2P]$, at most two intervals $Z$ meet $U/p$
without being contained in it. Since $|\widetilde g(m)|\le1$ and $W\to\infty$, we have
\[
 F_{U,p}=\frac{pW}{J}\sum_{Z\subset U/p} B_Z(p\alpha_I)
 +O\left(\frac{p(W+1)}{J}\right).
\]
From \eqref{com:pairs} and $pW/J\le 2/M^2$ we deduce
\[
 \frac{Xd\log H}{JM^2}
 \ll \frac1{M^2}\sum_U\sum_{p\in\PP_H\cap[P,2P]}
      \sum_{Z\subset U/p}|B_Z(p\alpha_I)|+\frac{Xd}{JM^2},
\]
whence
\begin{equation}\label{com:cells}
 \sum_U\sum_{p\in\PP_H\cap[P,2P]}\sum_{Z\subset U/p}
       |B_Z(p\alpha_I)|\gg \frac{Xd\log H}{J}.
\end{equation}

Partition $\RR/\mathbb Z$ into $\lceil10W\rceil$ equal
half-open arcs $K$ and let
\[
 m_{Z,K}=\#\{(U,p):p\in\PP_H\cap[P,2P],\ pZ\subset U,\ p\alpha_I\in K\}.
\]
For each $Z$, choose in the closure of each $K$ a point at which
$|B_Z(\alpha)|$ attains its supremum over $K$. Number the arcs in cyclic
order. If their number is odd, omit the last arc. The points
chosen from the remaining arcs of even index are at distance at
least $1/\lceil10W\rceil$ from one another modulo one, and the
same holds for the odd indices. Since $Z$ contains at most
$\lceil W\rceil$ consecutive integers, we apply the large sieve of
Montgomery and Vaughan \cite[Theorem~1]{MV} to each of the two sets to obtain
\[
 \sum_K\sup_{\alpha\in K}|B_Z(\alpha)|^2
 \ll\frac{\lceil10W\rceil+\lceil W\rceil}{W^2}
      \sum_{m\in Z}|\widetilde g(m)|^2\ll1.
\]
The contribution of the omitted arc, if any, is at most
$\lceil W\rceil W^{-2}\sum_{m\in Z}|\widetilde g(m)|^2$ by Cauchy's inequality.
All the $Z$ in \eqref{com:cells} lie in $[X/(2P),2X/P]$,
so there are $O(X/(PW))=O(XM^2/J)$ of them.
By \eqref{com:cells} and Cauchy's inequality, we obtain
\[
 \left(\frac{X}{J}d\right)^2
 \ll \left(\sum_{Z,K}m_{Z,K}\sup_{\alpha\in K}|B_Z(\alpha)|\right)^2
 \ll \frac{XM^2}{J}\sum_{Z,K}m_{Z,K}^2 .
\]

Each ordered pair $(U,p),(U',q)$ counted by $m_{Z,K}^2$ satisfies
$pZ\subset U\subset I$ and $qZ\subset U'\subset I'$. Thus for
$t\in Z$, we find
\[
 |qx_I-px_{I'}|\le q|x_I-pt|+p|x_{I'}-qt|\le 4PD,\qquad
 \|p\alpha_I-q\alpha_{I'}\|\le 1/(10W).
\]
For each $(I,I',p,q)$, the intervals $Z\subset I/p$ are disjoint
and have length $W$. Since $I/p$ has length $D/p$, there are at
most $D/(pW)\le DM^2/J$ choices for $Z$. Each determines $U,U'$
by disjointness, and $p\alpha_I$ determines $K$. Thus each
quadruple occurs at most $DM^2/J$ times in $\sum_{Z,K}m_{Z,K}^2$.
The number of distinct quadruples $(I,I',p,q)$ is therefore at least
\[
 \frac{J}{DM^2}\sum_{Z,K}m_{Z,K}^2\gg\frac{Xd^2}{DM^4}.
\]

These quadruples give rise to the configuration $\mathcal A$ defined by
\[
 Y=\frac X{100D},\qquad \mathcal H=W,\qquad
 A=\left\{\frac{x_I}{100D}:I\in\II\right\},\qquad
 \alpha_{x_I/(100D)}=\alpha_I .
\]
By \eqref{com:orig:a}, $A$ is $1$-separated in $[Y,2Y)$. Each
quadruple determines an edge with labels $(q,p)$, since
\[
 \frac{|qx_I-px_{I'}|}{100D}\le\frac{P}{25},\qquad
 W\|p\alpha_I-q\alpha_{I'}\|\le\frac1{10}.
\]
The map is injective since $x_I$ determines $I$ in $\II$ by
\eqref{com:orig:a}. As $|A|\le X/D$, this proves
\[
 \frac{|Q(\mathcal A)|}{|A|d^2}\gg M^{-4}=(\log H)^{-4A_0-12}.
\]
By \eqref{range}, \eqref{com:orig:a} and the choice of $P$, we have
\[
 \frac{H}{100(\log H)^{A_1+c}}\le Y\le\frac{cH(\log H)^c}{100},\qquad
 (\log H)^{0.36}-\log2\le\log P\le(\log H)^{0.99}.
\]
Consequently $\log Y=\log H+O_{A_1,c}(\log\log H)$ and
\begin{align*}
 \log(W/P^3)&=\log J-4\log P-2\log M\\
 &\ge\log H-4(\log H)^{0.99}-O_{A_0,K_1}(\log\log H).
\end{align*}
In particular $W\ge P^3$ and \eqref{tow:range} holds. Moreover,
\[
 \frac{|Q(\mathcal A)|}{|A|d^2}(\log Y)^{4A_0+14}
 \gg\frac{(\log Y)^{4A_0+14}}{(\log H)^{4A_0+12}}
 \asymp(\log H)^2.
\]
We apply Proposition~\ref{base} with $C=4A_0+14$. Denote by $E_0$
the quantity in \eqref{tow:cost}. Uniformly in $P$, we have
\[
 \log E_0\ll_{A_0,A_1,c}(\log H)^{0.64}\log\log H+(\log H)^{0.99}=o(\log H).
\]
Let $a/q_0$, $s_0$ and $\II'$ denote the fraction, the real
parameter and the subfamily of intervals furnished by the proposition.
Since $PW=J/M^2$, we have $|s_0|\le E_0Y^2M^2/J$.
\begin{samepage}
Let $t_0=200\pi D s_0$, so that
$s_0/(x_I/(100D))=t_0/(2\pi x_I)$. The total length of the
intervals in $\II'$ satisfies
\[
 D|\II'|\ge X/(100E_0)\ge T(\log H)^{-A_1}/(100E_0).
\]
Since $DJ\ge T(\log H)^{-c-K_1}$ and $X\le cT$, we have
\[
 q_0\le E_0,\qquad
 |t_0|\ll E_0X^2M^2/(DJ)\ll TE_0M^2(\log H)^{c+K_1}
\]
and, for every $I\in\II'$,
\[
 \left\|\alpha_I-\frac a{q_0}-\frac{t_0}{2\pi x_I}\right\|
 \le E_0M^2/J\le E_0M^2(\log H)^{K_1}/H.
\]
\end{samepage}
For large $H$, we have $H\le T$ by $H^2\le T(\log H)^c$.
Also $D\ge H$, $J\ge H(\log H)^{-K_1}\ge H^{3/4}$ and
\[
 E_0M^2(\log H)^{c+K_1}=H^{o(1)},\qquad
 \frac{DH}X\le(\log H)^{A_1+c}.
\]
The second moment condition holds by our choice of intervals.
Thus Lemma~\ref{lem:blocks} applies to $\II'$ with $E=H^{10^{-9}}$.
Applying \eqref{eq:geomblocks} with $A_0+2$ in place of
$A_0$ and using \eqref{com:orig:b} for each $I\in\II'$, we~obtain
\begin{align*}
 (\log H)^{-A_0-1}
 &\le \frac1{D|\II'|}\sum_{I\in\II'}M_I
 \ll \frac{T}{D|\II'|}H^{-1/(3\cdot10^7)}+(\log H)^{-A_0-2}\\
 &\ll E_0(\log H)^{A_1}H^{-1/(3\cdot10^7)}+(\log H)^{-A_0-2}
 =o\big((\log H)^{-A_0-1}\big),
\end{align*}
since $E_0=H^{o(1)}$. This contradiction proves \eqref{commonest}.
\end{proof}

\section{Sieve estimates and the proof of Theorem~\ref*{thm:joint}}\label{sec:sieve}

We adapt Holowinsky's sieve \cite{Ho} to short sums of
$|\widetilde{\lambda}_f(n)\widetilde{\lambda}_f(n+h)|^\alpha$.
From $n$ and $n+h$ we extract the full powers of all primes
$p\le z$, including those dividing $h$. For each $z$, the remaining
factor of $n$ is independent of $h$. This allows us to sieve in
$h$ for each $n$ when $\omega_H(n)=\omega_H(n+h)=0$.

\subsection{Bounds for shifted products}

Throughout this section $T\ge2$ and, unless otherwise stated,
$h$ is a positive integer. We consider intervals $I$ of length
$D$ with $\sum_I\ind_I\le C_*$. The first and last intervals may
be shorter, but we retain the normalization $1/D$ for both.
The implied constants may depend on $C_*$ and the fixed parameters
below.

\begin{lemma}\label{sie:fixed}
Let $T^{0.23}\le D\le X\ll T^2$ and suppose that the intervals
$I$ lie in $[1,C'X]$ for some fixed $C'>0$. For $h\ge1$, let
\[
 \mathcal W(h)=\prod_{p\mid h}(1+p^{-1/8}).
\]
There is an absolute constant $C_0$ such that, for $1\le h\ll X$
and $\alpha\in\{1,101/100\}$, we have
\begin{samepage}
\begin{subequations}\label{abb}
\begin{equation}\label{abb:a}
 \sum_I\left(\frac1D\sum_{n\in I}|\widetilde{\lambda}_f(n)\widetilde{\lambda}_f(n+h)|^\alpha\right)^2
 \ll \frac XD \mathcal W(h)^{C_0}.
\end{equation}
Moreover, for every fixed $b>0$ and all $K\ge1$, we have
\begin{equation}\label{abb:b}
 \sum_{h\le K} \mathcal W(h)^b\ll_b K.
\end{equation}
\end{subequations}
\end{samepage}
The first estimate also holds with $n-h$ in place of $n+h$.
\end{lemma}

For the average over $h$, assume $c\ge1$ and
\begin{equation}\label{sie:range}
 1\le H\le D\le cT,\qquad D\ge T^{0.23},\qquad I\subset[1,cT].
\end{equation}
The family of intervals is independent of $h$,
with $\sum_I1\ll_c T/D$.

\begin{corollary}\label{sie:deletion}
Assume \eqref{sie:range}. If $E_{I,h}\subset I\cap\mathbb Z$ and
$\sum_{I,h\sim H}|E_{I,h}|\le HT\delta$, then we have
\begin{equation}\label{sparse}
 \frac1{HDT}\sum_{I,h\sim H}
 \left(\sum_{n\in E_{I,h}} |\widetilde{\lambda}_f(n)\widetilde{\lambda}_f(n+h)|\right)^2
 \ll_c \delta^{1/101}.
\end{equation}
\end{corollary}

We next consider the case in which neither index has a prime
divisor in $\PP_H$.

\begin{proposition}\label{sie:no-primes}
Assume \eqref{sie:range} and $\log H\ge1$. Let
$0\le b_n\le |\widetilde{\lambda}_f^-(n)|$ for $n\ge1$ and $b_n=0$ otherwise. Then
\begin{equation}\label{excluded}
 \frac1{HDT}\sum_I\sum_{1\le h\le2H}
   \left(\sum_{n\in I} b_n b_{n+h}\right)^2
 \ll_c (\log H)^{-119763/114550}.
\end{equation}
We may replace $n+h$ by $n-h$ and, for either sign, restrict $n$
to an arbitrary subset of $I$ depending on $I$ and $h$.
If $b_n\le(\log H)^{C_1}$
for some fixed $C_1$, including $h=0$ adds at most
$O_c((\log H)^{4C_1}/H)$ to the left-hand side.
\end{proposition}

We deduce these bounds from Lemma~\ref{sie:moment} below and
the following estimate, valid for any fixed $b>0$.
\begin{equation}\label{sie:Q}
 \begin{aligned}
 \sum_{1\le h\le K}\mathcal W(h)^b
 &=\sum_{\substack{d\le K\\ d\ \text{squarefree}}}
 \left\lfloor\frac Kd\right\rfloor
 \prod_{p\mid d}\big((1+p^{-1/8})^b-1\big)\\
 &\le K\prod_p\left(1+\frac{(1+p^{-1/8})^b-1}{p}\right)
 \ll_b K.
 \end{aligned}
\end{equation}
The Euler product converges since the factor at $p$ is
$1+O_b(p^{-9/8})$.

\subsection{An interval sieve}

We deduce the following bound from the large sieve.
Let $\mathcal S$ be a set of primes up to $Z$ and
exclude $\nu_p\le2$ residue classes modulo each $p\in\mathcal S$.
If $\mathcal Z$ is the set of integers remaining in an arbitrary
interval of length at most $N_0$, then we have for $N_0\gg1+Z^{20}$
\begin{equation}\label{sie:sieve}
 |\mathcal Z|\ll N_0\prod_{p\in\mathcal S}(1-\nu_p/p).
\end{equation}

After omitting primes with $\nu_p=0$, we may assume
$\mathcal S\ne\varnothing$ and $0<\nu_p<p$, since
$\mathcal Z$ is empty if $\nu_p=p$.
Let $R=Z^{10}$ and $F(t)=\sum_{n\in\mathcal Z}e(nt)$. The reduced
fractions $a/d$ with $d\le R$ are $R^{-2}$-separated modulo one.
Indeed, the distance between distinct such fractions with
denominators $d,d'$ is at least $1/(dd')$ modulo one.
The interval contains at most $\lfloor N_0\rfloor+1$ consecutive
integers. Applying the large sieve of Montgomery and Vaughan
\cite[Theorem~1]{MV} with coefficients $\ind_{\mathcal Z}(n)$, we obtain
\[
 \sum_{d\le R}\;\sideset{}{^*}\sum_{a\bmod d}|F(a/d)|^2
 \le (\lfloor N_0\rfloor+1+R^2)|\mathcal Z|\ll N_0|\mathcal Z|,
\]
where the star denotes the restriction $(a,d)=1$. In the last
inequality we used $R^2=Z^{20}\ll N_0$.

For $p\in\mathcal S$, define $g(p)=\nu_p/(p-\nu_p)$ and let
$\eta_p(n)$ be $-1$ on the excluded classes modulo $p$ and
$g(p)$ elsewhere. Then
\[
 \sum_{n\bmod p}\eta_p(n)=0,\qquad
 \sum_{n\bmod p}|\eta_p(n)|^2=\nu_p+(p-\nu_p)g(p)^2=p\,g(p).
\]
Let $d$ run over the squarefree integers supported on $\mathcal S$
and define
\[
 \eta_d(n)=\prod_{p\mid d}\eta_p(n),\quad g(d)=\prod_{p\mid d}g(p),\quad
 \widehat{\eta}_d(a)=\frac1d\sum_{n\bmod d}\eta_d(n)e_d(-an).
\]
By the Chinese remainder theorem, $\widehat{\eta}_d(a)=0$ for
$(a,d)>1$, since each $\eta_p$ has mean zero. Thus
\begin{samepage}
\[
 \eta_d(n)=\sideset{}{^*}\sum_{a\bmod d}\widehat{\eta}_d(a)e_d(an)
\]
and
\[
 \sideset{}{^*}\sum_{a\bmod d}|\widehat{\eta}_d(a)|^2
 =\frac1d\sum_{n\bmod d}|\eta_d(n)|^2=g(d).
\]
\end{samepage}
On $\mathcal Z$, $\eta_d(n)=g(d)$. Cauchy's inequality therefore implies
\[
 g(d)|\mathcal Z|^2
 =\frac1{g(d)}\left|\;\sideset{}{^*}\sum_{a\bmod d}
              \widehat{\eta}_d(a) F(a/d)\right|^2
 \le \;\sideset{}{^*}\sum_{a\bmod d}|F(a/d)|^2 .
\]
Summing over these $d\le R$ and applying the preceding large
sieve inequality, we find that
\[
 |\mathcal Z|^2\sum_{d\le R}g(d)
 \ll N_0|\mathcal Z|.
\]
By Mertens' formula, we have
\[
 \frac{\sum_{d>R}g(d)}{\sum_d g(d)}
 \le\frac{\sum_d g(d)\log d}{(\log R)\sum_d g(d)}
 =\frac1{\log R}\sum_{p\in\mathcal S}\frac{\nu_p\log p}{p}
 \le \tfrac15+o(1).
\]
Thus $\sum_{d\le R}g(d)\gg\sum_d g(d)$. For bounded $Z$, this
follows from $g(1)=1$. Since
\[
 \sum_d g(d)=\prod_{p\in\mathcal S}(1+g(p))
            =\prod_{p\in\mathcal S}(1-\nu_p/p)^{-1},
\]
the large sieve bound above implies \eqref{sie:sieve}.

\subsection{A moment estimate for both ranges}

For a finite set $\mathcal E$ of primes, define
\[
 \chi_{\mathcal E}(n)=\ind_{p\nmid n\ \text{for all }p\in\mathcal E}
 \quad(n\ge1),\qquad
 \rho_{\mathcal E}=\exp\left(-\sum_{p\in\mathcal E}\frac1p\right),
\]
and let $\chi_{\mathcal E}(n)=0$ for $n\le0$. Let
$\epsilon_0\in\{1,-1\}$. For $m=n+\epsilon_0 h$, define
\[
 M_{\alpha,\mathcal E}(I,h)=\frac1D
 \sum_{\substack{n\in I\\m\ge1}}
 |\widetilde{\lambda}_f(n)\widetilde{\lambda}_f(m)|^\alpha\chi_{\mathcal E}(n)\chi_{\mathcal E}(m).
\]
We shall use the exponents
\begin{equation}\label{sie:exponents}
 v=\frac{79}{10},\qquad q=\frac{79}{59},\qquad p_0=\frac{39}{10},
\end{equation}
so that
\[
 \frac1q+\frac2v=1,\qquad \frac{2p_0}{v}+\frac1{79}=1 .
\]
For a function $V$ of $(I,h)$, define
\[
 \int V(I,h)\dd\mu_{\mathrm d}(I,h)=
 \begin{cases}
 \displaystyle\frac D X\sum_I V(I,h)
   & \text{for fixed $h$ as in Lemma~\ref{sie:fixed}},\\[6pt]
 \displaystyle\frac D{HT}\sum_I\sum_{1\le h\le 2H}V(I,h)
   & \text{under \eqref{sie:range}}.
 \end{cases}
\]
In the first case let $(X_0,\mathcal W_*)=(X,\mathcal W(h))$ and
$\mathcal E=\varnothing$. In the second let
$(X_0,\mathcal W_*)=(T,1)$ and $\mathcal E\in\{\varnothing,\PP_H\}$.
Choose $C_4\ge1$ so that the intervals $I$ and their
translates $I+\epsilon_0h$ lie below $C_4X_0$ in either case.
The two measures have bounded mass, since
\[
 \sum_I1\le 2+\frac1D\sum_I|I|
 \le 2+\frac{C_* C_4 X_0}{D}\ll\frac{X_0}{D}.
\]

When $\mathcal E=\PP_H$, we assume for now that
$\log H\ge\max\{200^{100},\,2\log(2+2c)\}$. Since $H\le cT$,
every $p\in\PP_H$ satisfies
\[
 p\le\exp((\log H)^{0.99})\le H^{0.005}\le T.
\]

For either measure and any nonnegative function $F$ on the
positive integers, we claim that
\begin{equation}\label{sie:av}
 \int\frac1D\sum_{\substack{n\in I\\m\ge1}}
 \chi_{\mathcal E}(n)\chi_{\mathcal E}(m)
 \big(F(n)+F(m)\big)\dd\mu_{\mathrm d}(I,h)
 \ll\frac{\rho_{\mathcal E}}{X_0}\sum_{l\le C_4X_0} F(l).
\end{equation}
For fixed $h$, we have $\rho_{\mathcal E}=1$, and both $I$ and
$I+\epsilon_0h$ run over families of bounded overlap. For the
average over $h$, group the summands by $l=n$ in the first term and $l=m$ in the
second. Since $\sum_{I\ni n}1\le C_*$, the left-hand side of
\eqref{sie:av} is at most
\[
 \frac{C_*}{HT}\sum_{l\le C_4T}F(l)
 \sum_{1\le h\le2H}\big(\chi_{\mathcal E}(l+\epsilon_0h)
                          +\chi_{\mathcal E}(l-\epsilon_0h)\big).
\]
For either sign, we need only omit one residue class
$h\equiv\mp\epsilon_0l\pmod p$ for each $p\in\mathcal E$.
Since $1+Z^{20}=1+H^{0.1}\le2H$ for $Z=H^{0.005}$, we obtain
from \eqref{sie:sieve} with $N_0=2H$
\[
 \sum_{1\le h\le2H}\chi_{\mathcal E}(l\pm\epsilon_0h)
 \ll H\prod_{p\in\mathcal E}\left(1-\frac1p\right)
 \le H\rho_{\mathcal E},
\]
which proves \eqref{sie:av}.

\begin{lemma}\label{sie:moment}
Let $\alpha\in\{1,101/100\}$ and $\mathcal E=\varnothing$.
For either choice of $\mu_{\mathrm d}$, we have
\begin{equation}\label{sie:high}
 \|M_{\alpha,\mathcal E}\|_{L^{p_0}(\mu_{\mathrm d})}
 \ll \mathcal W_*^{C_2}\rho_{\mathcal E}^{\,2/q-\alpha+2/v}
\end{equation}
for some absolute constant $C_2$. In the average over $h$
under \eqref{sie:range}, the estimate also holds for
$\mathcal E=\PP_H$ provided that
$\log H\ge\max\{200^{100},2\log(2+2c)\}$.
\end{lemma}

\begin{proof}
For $T<2^{200}$, both indices are bounded and
$\rho_{\mathcal E}\gg1$ since $\mathcal E\subset[2,T]$.
Thus \eqref{sie:high} follows from Lemma~\ref{lem:primebounds}
and the bounded mass of $\mu_{\mathrm d}$.

For $T\ge2^{200}$, let $z_j=T^{0.005\,2^{-j}}$ for $j\ge-1$
and let $j_*$ be the least index with $z_{j_*}<2$. Define
\[
 r_z(n)=\prod_{p\le z}p^{\operatorname{ord}_p(n)},\qquad
 \beta_0=0,\qquad \beta_j=\frac{10^{-3}}{\log z_{j-1}}\quad(1\le j\le j_*).
\]
For $n,m\ge1$, choose the least $0\le j\le j_*$ such that
\[
 r_{z_j}(n)r_{z_j}(m)\le T^{0.01}.
\]
Both factors equal one at $j=j_*$, and
$z_{j_*}^2=z_{j_*-1}\ge2$. For $0\le j\le j_*$, let
\begin{samepage}
\[
 B_j=T^{-0.01\beta_j},\qquad
 s_j(n)=|\lambda_f(r_{z_j}(n))|^\alpha r_{z_j}(n)^{\beta_j}
\]
and
\[
 g_j(n)=|\lambda_f(n/r_{z_j}(n))|^\alpha
        \left(\frac{r_{z_{j-1}}(n)}{r_{z_j}(n)}\right)^{\beta_j}.
\]
\end{samepage}
For $1\le j\le j_*$, we have
\[
 0<\beta_j=\frac{2^{j-1}}{5\log T}
 \le\frac{10^{-3}}{\log 2},\qquad B_j=\exp(-0.001\cdot 2^j).
\]

Since $(r_{z_j}(n),n/r_{z_j}(n))=1$, multiplicativity and
the minimality of $j$ give
\begin{samepage}
\[
 s_j(n)g_j(n)=|\lambda_f(n)|^\alpha r_{z_{j-1}}(n)^{\beta_j}
\]
and
\[
 B_j\big(r_{z_{j-1}}(n)r_{z_{j-1}}(m)\big)^{\beta_j}
 =\left(\frac{r_{z_{j-1}}(n)r_{z_{j-1}}(m)}{T^{0.01}}\right)^{\beta_j}
 \ge1 .
\]
\end{samepage}
Hence
\begin{equation}\label{sie:rankin}
 |\widetilde{\lambda}_f(n)\widetilde{\lambda}_f(m)|^\alpha
 \le L(1,\Ad f)^{-\alpha}B_j s_j(n)s_j(m)g_j(n)g_j(m),
\end{equation}
with equality for $j=0$.

\begin{samepage}
Let $\mathcal N_j(I,h)$ be the set of $n\in I$
with $m\ge1$ and $\chi_{\mathcal E}(n)\chi_{\mathcal E}(m)=1$
for which the least index above is $j$. We then have
\[
 M_{\alpha,\mathcal E}(I,h)=\sum_{j=0}^{j_*}M_j(I,h),\qquad
 M_j(I,h)=\frac1D\sum_{n\in\mathcal N_j(I,h)}
     |\widetilde{\lambda}_f(n)\widetilde{\lambda}_f(m)|^\alpha.
\]
Let
\[
 S_j(I,h)=\frac1D\sum_{n\in\mathcal N_j(I,h)}(s_j(n)s_j(m))^q
\]
and
\[
 W_j(I,h)=\frac1{2D}\sum_{n\in\mathcal N_j(I,h)}
          \big(g_j(n)^v+g_j(m)^v\big).
\]
\end{samepage}
By \eqref{sie:rankin} and H\"older's inequality with exponents
$q$ and $v/2$, we have
\begin{equation}\label{sie:three}
 \begin{aligned}
 M_j(I,h)&\le \frac{B_j S_j(I,h)^{1/q}}{L(1,\Ad f)^\alpha}
   \left(\frac1D\sum_{n\in\mathcal N_j(I,h)}
          \big(g_j(n)g_j(m)\big)^{v/2}\right)^{2/v}\\
 &\le L(1,\Ad f)^{-\alpha}B_j S_j(I,h)^{1/q}W_j(I,h)^{2/v},
 \end{aligned}
\end{equation}
since $2(g_j(n)g_j(m))^{v/2}\le g_j(n)^v+g_j(m)^v$.

We bound $S_j(I,h)$ pointwise and $W_j(I,h)$ on average.
In $S_j(I,h)$, group the terms by $a=r_{z_j}(n)$ and $a'=r_{z_j}(m)$, so that
$aa'\le T^{0.01}$ and $\chi_{\mathcal E}(aa')=1$. The congruences
\[
 n\equiv0\pmod a,\qquad n\equiv-\epsilon_0h\pmod {a'}
\]
are compatible if and only if $(a,a')\mid h$, in which case
$n=n_0+[a,a']t$ with $[a,a']$ the least common multiple.

At $p\le z_j$ with $p\nmid h$, we require $p\nmid(n/a)(m/a')$.
If $p\nmid aa'$, the two roots of $nm\equiv0\pmod p$ in $t$
are distinct. If $p\mid a$, then $p\nmid m$ and $p\nmid[a,a']/a$,
so the condition $p\nmid n/a$ excludes just one class of $t$.
The case $p\mid a'$ is symmetric.
At primes dividing $h$, we impose no further condition on $t$. Since
\[
 D/[a,a']\ge T^{0.22},\qquad z_j^{20}\le T^{0.10},
\]
we may apply \eqref{sie:sieve} with $N_0=D/[a,a']$ to obtain
\[
 \#\{n\in\mathcal N_j(I,h):r_{z_j}(n)=a,\ r_{z_j}(m)=a'\}
 \ll\frac D{[a,a']}
 \prod_{\substack{p\le z_j\\p\nmid h}}
      \left(1-\frac{2-\ind_{p\mid aa'}}p\right).
\]

Dropping $aa'\le T^{0.01}$ but retaining $(a,a')\mid h$
and $\chi_{\mathcal E}(aa')=1$, we obtain
\[
 S_j(I,h)\ll
 \sum_{\substack{r_{z_j}(a)=a,\ r_{z_j}(a')=a'\\(a,a')\mid h}}
 \frac{\chi_{\mathcal E}(aa')|\lambda_f(a)\lambda_f(a')|^{\alpha q}
       (aa')^{q\beta_j}}{[a,a']}
 \prod_{\substack{p\le z_j\\p\nmid h}}
      \left(1-\frac{2-\ind_{p\mid aa'}}p\right).
\]
For $p\le z_j$, let $i,l$ be the exponents of $p$ in $a,a'$,
respectively. The condition $(a,a')\mid h$ becomes
$\min(i,l)\le\operatorname{ord}_p(h)$, and the contribution of
$p$ to $[a,a']$ is $p^{\max(i,l)}$. The sum thus factors over
$p\le z_j$. We use
\[
 2q(\alpha\theta+\beta_j)
 \le\frac{158}{59}\left(\frac{101}{100}\cdot\frac7{64}
                  +\frac{10^{-3}}{\log 2}\right)<0.30.
\]
If $p\nmid h$, at most one of $a,a'$ is divisible by $p$.
The term $i=l=0$ contributes $1-2/p$. The terms with $i>0$
and those with $l>0$ give equal contributions, both zero if
$p\in\mathcal E$. The factor at $p$ is therefore
\begin{align*}
 &1-\frac2p+2\ind_{p\notin\mathcal E}\left(1-\frac1p\right)
        \sum_{i\ge1}\frac{|\lambda_f(p^i)|^{\alpha q}}{p^{i(1-q\beta_j)}}\\
 &\qquad=1+\frac2p\big(\ind_{p\notin\mathcal E}
       |\lambda_f(p)|^{\alpha q}p^{q\beta_j}-1\big)+O(p^{-1.70}),
\end{align*}
since the Kim--Sarnak bound implies
\[
 \sum_{i\ge2}\frac{|\lambda_f(p^i)|^{\alpha q}}{p^{i(1-q\beta_j)}}
 \le\sum_{i\ge2}(i+1)^{\alpha q}p^{-0.85i}\ll p^{-1.70}.
\]
If $p\mid h$, we may drop both $\min(i,l)\le\operatorname{ord}_p(h)$
and the restriction $i=l=0$ when $p\in\mathcal E$.
Grouping the $2a_0+1$ pairs with $\max(i,l)=a_0$, we bound
the factor at $p$ by
\begin{align*}
 \sum_{i,l\ge0}\frac{|\lambda_f(p^i)\lambda_f(p^l)|^{\alpha q}
                        p^{(i+l)q\beta_j}}{p^{\max(i,l)}}
 &\le 1+\sum_{a_0\ge1}
       \frac{(2a_0+1)(a_0+1)^{2\alpha q}}{p^{0.70a_0}}\\
 &=1+O(p^{-0.70}).
\end{align*}
For $p\nmid h$, we apply $1+t\le e^t$ and sum the errors
$O(p^{-1.70})$. To extend the exponent to all $p\le z_j$,
we use
\[
 \frac2p\big(\ind_{p\notin\mathcal E}
       |\lambda_f(p)|^{\alpha q}p^{q\beta_j}-1\big)\ge-\frac2p.
\]
Thus, for an absolute constant $C_3$, we have
\[
 \prod_{\substack{p\le z_j\\p\mid h}}
    e^{2/p}\big(1+O(p^{-0.70})\big)\ll \mathcal W(h)^{C_3}.
\]
\begin{samepage}
It follows that
\begin{equation}\label{sie:euler}
 S_j(I,h)\ll \mathcal W(h)^{C_3}E_j,
\end{equation}
where
\[
 E_j=\exp\left(2\sum_{p\le z_j}
       \frac{\ind_{p\notin\mathcal E}|\lambda_f(p)|^{\alpha q}p^{q\beta_j}-1}{p}
          \right).
\]
\end{samepage}

To cancel the factor $L(1,\Ad f)^{-\alpha}$ in
\eqref{sie:three}, let $\delta=2/q-\alpha>0$. By the
arithmetic-geometric mean inequality with weights $\alpha q/2$
and $\delta q/2$, for $p\le z_j$, we have
\begin{align*}
 \frac2q\big(\ind_{p\notin\mathcal E}|\lambda_f(p)|^{\alpha q}p^{q\beta_j}-1\big)
 &\le\alpha|\lambda_f(p)|^2+\delta\ind_{p\notin\mathcal E}p^{2\beta_j/\delta}-\frac2q\\
 &\le\alpha(|\lambda_f(p)|^2-1)-\delta\ind_{p\in\mathcal E}
     +O(\beta_j\log p),
\end{align*}
since $\beta_j\log z_j\le10^{-3}$. For every prime $p$,
$\alpha(|\lambda_f(p)|^2-1)-\delta\ind_{p\in\mathcal E}\ge-2/q$.
By Mertens' formula and $\log T/\log z_j=200\cdot 2^j$, we find
\[
 \beta_j\sum_{p\le z_j}\frac{\log p}p\ll1,\qquad
 \sum_{z_j<p\le T}\frac1p\ll 1+\log\frac{\log T}{\log z_j}\ll 1+j.
\]
As $\mathcal E\subset[2,T]$, we may therefore extend the sum to
$T$ and apply \eqref{prime:a} to obtain
\begin{align*}
 \frac{\log E_j}q
 &\le\alpha\sum_{p\le T}\frac{|\lambda_f(p)|^2-1}{p}
      -\delta\sum_{p\in\mathcal E}\frac1p+O(1+j)\\
 &\le\alpha\log L(1,\Ad f)+\delta\log\rho_{\mathcal E}+O(1+j).
\end{align*}
It follows that
\begin{equation}\label{sie:small}
 L(1,\Ad f)^{-\alpha}E_j^{1/q}
 \ll \exp(O(1+j))\,\rho_{\mathcal E}^{\,2/q-\alpha}.
\end{equation}

For the average of $W_j(I,h)$, factor $n=ad$ with $a=r_{z_j}(n)$.
Then $P^-(d)>z_j$, where $P^-(d)$ is the least prime factor
of $d$ and $P^-(1)=+\infty$. Since
\[
 r_{z_{j-1}}(n)=a\,r_{z_{j-1}}(d),\qquad
 g_j(n)=g_j(d)=|\lambda_f(d)|^\alpha r_{z_{j-1}}(d)^{\beta_j},
\]
we have
\begin{equation}\label{sie:gfull}
 \sum_{n\le C_4X_0} g_j(n)^v
 =\sum_{\substack{d\le C_4X_0\\P^-(d)>z_j}}
     g_j(d)^v\sum_{\substack{a\le C_4X_0/d\\r_{z_j}(a)=a}}1
 \le C_4X_0 G_j,
\end{equation}
where
\[
 G_j=\sum_{\substack{d\le C_4X_0\\P^-(d)>z_j}}
       \frac{|\lambda_f(d)|^{\alpha v}r_{z_{j-1}}(d)^{v\beta_j}}{d}.
\]
We claim that
\begin{equation}\label{sie:G}
 \log G_j\ll 1+2^{j\alpha v/8}(1+j)^{1-\alpha v/8}.
\end{equation}
For $p>z_j$, we have $r_{z_{j-1}}(p)^{\beta_j}\le e^{0.001}$.
For $k\ge2$, the Hecke recurrence and the Kim--Sarnak bound imply
\[
 |\lambda_f(p^k)|\le k|\lambda_f(p)|p^{(k-1)\theta}
       +(k-1)p^{(k-2)\theta}
 \le k(1+|\lambda_f(p)|)p^{(k-1)\theta},
\]
and the last bound holds also for $k=1$.
Thus
\[
 \sum_{k\ge1}\frac{g_j(p^k)^v}{p^k}
 \le \frac{(1+|\lambda_f(p)|)^{\alpha v}}p
       \sum_{k\ge1}k^{\alpha v}e^{0.001kv}
              2^{-(k-1)(1-\alpha v\theta)}
 \ll\frac{1+|\lambda_f(p)|^{\alpha v}}p,
\]
since $1-\alpha v\theta\ge8147/64000>1/8$ and $e^{0.001v}2^{-1/8}<1$.
By \eqref{prime:b} and Mertens' formula,
using $C_4X_0\ll T^2$ and $\log z_j\ge\log\sqrt2$, we have
\begin{samepage}
\[
 \sum_{z_j<p\le C_4X_0}\frac{|\lambda_f(p)|^8}{p}
 \le\frac1{\log z_j}\sum_{p\le C_4X_0}
       \frac{|\lambda_f(p)|^8\log p}{p}
 \ll\frac{\log T}{\log z_j}\ll2^j
\]
and
\[
 \sum_{z_j<p\le C_4X_0}\frac1p
 \ll1+\log\frac{\log T}{\log z_j}\ll1+j.
\]
\end{samepage}
Bounding $G_j$ by the Euler product over these primes and applying
H\"older's inequality with exponent $8/(\alpha v)$, we obtain
\[
 \log G_j
 \ll \sum_{z_j<p\le C_4X_0}\frac{1+|\lambda_f(p)|^{\alpha v}}p
 \ll 1+j+2^{j\alpha v/8}(1+j)^{1-\alpha v/8}.
\]
This proves \eqref{sie:G}, since $1+j\le 2^j$.

\begin{samepage}
For each $j$, the weight $g_j(n)$ is independent of $h$.
Enlarging $\mathcal N_j(I,h)$ to all $n\in I$ with
$\chi_{\mathcal E}(n)\chi_{\mathcal E}(m)=1$, we obtain from
\eqref{sie:av} and \eqref{sie:gfull}
\begin{equation}\label{sie:other}
 \int W_j(I,h)\dd\mu_{\mathrm d}(I,h)
 \ll \frac{\rho_{\mathcal E}}{X_0}
     \sum_{l\le C_4X_0} g_j(l)^v
 \ll \rho_{\mathcal E}G_j.
\end{equation}
By the definition of the two measures and \eqref{sie:Q},
for any fixed $b>0$, we have
\[
 \int \mathcal W(h)^b\dd\mu_{\mathrm d}(I,h)
 =
 \begin{cases}
 (D/X)\sum_I \mathcal W(h)^b,& h\text{ fixed},\\
 (D/(HT))\sum_I\sum_{1\le h\le2H}\mathcal W(h)^b,& h\text{ averaged}
 \end{cases}
 \ \ll_b\mathcal W_*^b .
\]
H\"older's inequality with exponents $79$ and $v/(2p_0)=79/78$ implies
\begin{align*}
 &\left(\int \mathcal W(h)^{p_0 C_3/q} W_j(I,h)^{2p_0/v}\dd\mu_{\mathrm d}(I,h)\right)^{1/p_0}\\
 &\quad\le \left(\int \mathcal W(h)^{79p_0 C_3/q}\dd\mu_{\mathrm d}(I,h)\right)^{1/(79p_0)}
      \left(\int W_j(I,h)\dd\mu_{\mathrm d}(I,h)\right)^{2/v}\\
 &\quad\ll \mathcal W_*^{C_3/q}(\rho_{\mathcal E}G_j)^{2/v}.
\end{align*}
\end{samepage}
The last step uses \eqref{sie:other} and the preceding estimate
for the moments of $\mathcal W(h)$ with $b=79p_0C_3/q$.
Substituting \eqref{sie:euler} into \eqref{sie:three} and using
this bound together with \eqref{sie:small}, we obtain
\begin{align*}
 \|M_j\|_{L^{p_0}(\mu_{\mathrm d})}
 &\ll \mathcal W_*^{C_3/q} L(1,\Ad f)^{-\alpha} B_j E_j^{1/q}
                      (\rho_{\mathcal E}G_j)^{2/v}\\
 &\ll \mathcal W_*^{C_3/q}\rho_{\mathcal E}^{\,2/q-\alpha+2/v}
       B_j G_j^{2/v}\exp(O(1+j)).
\end{align*}
Since $1-\alpha v/8\ge21/8000$, \eqref{sie:G} implies
\[
 2^{-j}\log G_j
 \ll 2^{-j}+\left(\frac{1+j}{2^j}\right)^{21/8000}=o(1),
 \qquad\text{as } j\to\infty,
\]
uniformly in $T$ for all indices $j$ occurring in the sum.
Since $B_0=1$ and
$B_j=\exp(-0.001\cdot2^j)$ for $j\ge1$, we have
\[
 B_jG_j^{2/v}\exp(O(1+j))\ll\exp(-0.0005\cdot2^j).
\]
\begin{samepage}
It follows by the triangle inequality that
\[
 \|M_{\alpha,\mathcal E}\|_{L^{p_0}(\mu_{\mathrm d})}
 \le\sum_{j=0}^{j_*}\|M_j\|_{L^{p_0}(\mu_{\mathrm d})}
 \ll\mathcal W_*^{C_3/q}\rho_{\mathcal E}^{\,2/q-\alpha+2/v}.
\]
This is \eqref{sie:high} with $C_2=C_3/q$.
\end{samepage}
\end{proof}

\subsection{Consequences of the moment estimate}

For the first two estimates, it suffices that $p_0>2$.
For \eqref{excluded}, we interpolate between the moments of
orders $1$ and $p_0$.

\begin{proof}[Proof of Lemma~\ref{sie:fixed}]
With $h$ fixed and $\mathcal E=\varnothing$, we have
$\mathcal W_*=\mathcal W(h)$ and $\rho_{\mathcal E}=1$. Each interval $I$
has mass $D/X$ under $\mu_{\mathrm d}$. By H\"older's inequality
and \eqref{sie:high}, we obtain
\[
 \frac D X\sum_I M_{\alpha,\varnothing}(I,h)^2
 \le \left(\frac D X\sum_I 1\right)^{1-2/p_0}
     \|M_{\alpha,\varnothing}\|_{L^{p_0}(\mu_{\mathrm d})}^2
 \ll \mathcal W(h)^{2C_2},
\]
since $\sum_I1\ll X/D$. This proves \eqref{abb:a} for both signs
with $C_0=2C_2$. The second assertion \eqref{abb:b} follows from
\eqref{sie:Q}.
\end{proof}

\begin{proof}[Proof of Corollary~\ref{sie:deletion}]
Restrict the second measure $\mu_{\mathrm d}$ to $h\sim H$.
We apply \eqref{sie:high} with $\alpha=101/100$,
$\mathcal E=\varnothing$ and $\epsilon_0=1$.
Since $\mathcal W_*=1$ and $|E_{I,h}|\le D+1\le2D$, we have
\begin{samepage}
\[
 \int M_{\alpha,\varnothing}(I,h)^2\dd\mu_{\mathrm d}(I,h)
 \ll_c\|M_{\alpha,\varnothing}\|_{L^{p_0}(\mu_{\mathrm d})}^2
 \ll_c 1
\]
and
\[
 \int (|E_{I,h}|/D)^2\dd\mu_{\mathrm d}(I,h)
 =\frac1{HDT}\sum_I\sum_{h\sim H}|E_{I,h}|^2
 \le\frac2{HT}\sum_I\sum_{h\sim H}|E_{I,h}|\le2\delta.
\]
\end{samepage}
Applying H\"older's inequality successively in $n$ and in $(I,h)$,
we obtain
\begin{align*}
 &\int \left(\frac1D\sum_{n\in E_{I,h}}|\widetilde{\lambda}_f(n)\widetilde{\lambda}_f(n+h)|\right)^2\dd\mu_{\mathrm d}(I,h)\\
 &\qquad\le \int M_{\alpha,\varnothing}(I,h)^{2/\alpha}
                     (|E_{I,h}|/D)^{2(1-1/\alpha)}\dd\mu_{\mathrm d}(I,h)\\
 &\qquad\le \left(\int M_{\alpha,\varnothing}(I,h)^2\dd\mu_{\mathrm d}(I,h)\right)^{1/\alpha}
      \left(\int (|E_{I,h}|/D)^2\dd\mu_{\mathrm d}(I,h)\right)^{1-1/\alpha}
 \ll_c \delta^{1-1/\alpha}.
\end{align*}
This proves \eqref{sparse} since $1-1/\alpha=1/101$.
\end{proof}

\begin{proof}[Proof of Proposition~\ref{sie:no-primes}]
If $\log H<\max\{200^{100},2\log(2+2c)\}$, we deduce from
\eqref{abb} with $X=cT$ that, for either sign,
\[
 \frac1{HDT}\sum_I\sum_{1\le h\le2H}
     \left(\sum_{n\in I} b_n b_{n\pm h}\right)^2
 \ll_c \frac1H\sum_{h\le2H}\mathcal W(h)^{C_0}\ll_c1,
\]
which suffices since $1\le\log H\ll_c1$ in this range.

For larger $H$, we apply $2|ab|\le |a|^2+|b|^2$ and
\eqref{sie:av} with $F(l)=|\widetilde{\lambda}_f(l)|^2$.
By \eqref{second}, we have
\begin{equation}\label{sie:first}
 \|M_{1,\PP_H}\|_{L^1(\mu_{\mathrm d})}
 \ll \frac{\rho_{\PP_H}}{T}\sum_{l\le C_4T}|\widetilde{\lambda}_f(l)|^2\ll_c\rho_{\PP_H},
\end{equation}
while \eqref{sie:high} implies
\begin{equation}\label{sie:upper}
 \|M_{1,\PP_H}\|_{L^{39/10}(\mu_{\mathrm d})}\ll_c\rho_{\PP_H}^{\,2/q-1+2/v}=\rho_{\PP_H}^{59/79}.
\end{equation}
By Mertens' formula, we find
\[
 -\log\rho_{\PP_H}=\sum_{p\in\PP_H}\frac1p
 =(0.99-0.36)\log\log H+O(1).
\]
Interpolating between \eqref{sie:first} and \eqref{sie:upper}, we obtain
\[
 \begin{aligned}
 \int M_{1,\PP_H}(I,h)^2\dd\mu_{\mathrm d}(I,h)
 &\le\|M_{1,\PP_H}\|_1^{19/29}\|M_{1,\PP_H}\|_{39/10}^{39/29}
 \ll_c \rho_{\PP_H}^{19/29+(39/29)(59/79)}\\
 &=\rho_{\PP_H}^{3802/2291}\ll_c (\log H)^{-119763/114550}.
 \end{aligned}
\]
Since $D^{-1}\sum_{n\in I} b_n b_{n+\epsilon_0h}
\le M_{1,\PP_H}(I,h)$, this proves \eqref{excluded} for either
sign.
\begin{samepage}
If $b_n\le(\log H)^{C_1}$, we~have
\[
 \frac1{HDT}\sum_I\left(\sum_{n\in I}b_n^2\right)^2
 \le\frac{(D+1)^2(\log H)^{4C_1}}{HDT}\sum_I1
 \ll_c\frac{(\log H)^{4C_1}}H .
\]
This settles the case $h=0$.
\end{samepage}
\end{proof}

\subsection{A refinement for fixed shifts}

For the height average in Section~\ref{sec:cusp}, we sharpen
\eqref{sie:small} by retaining the error in the linear approximation
to $u^{q/2}$ at $u=1$. With $q,v$ as in \eqref{sie:exponents},
define for $u\ge0$
\[
 F(u)=u-1-\frac2q\bigl(u^{q/2}-1\bigr).
\]
The concavity of $u\mapsto u^{q/2}$ implies $F(u)\ge0$. Let
\begin{equation}\label{sie:defect}
 \mathfrak D=\sum_{p\le T}\frac{F(|\lambda_f(p)|^2)}p.
\end{equation}

\begin{lemma}\label{sie:gain}
For $T/2\le X\ll T^2$ and $1\le h\le X$, we have
\[
 \sum_{1\le n\le X}
 |\widetilde{\lambda}_f(n)\widetilde{\lambda}_f(n+h)|
 \ll X \mathcal W(h)^{C_2}e^{-\mathfrak D},
\]
where $C_2$ is as in Lemma~\ref{sie:moment}.
\end{lemma}

\begin{proof}
For $2\le T<2^{200}$, the assertion follows from Lemma~\ref{lem:primebounds},
since $\mathfrak D\ll 1$ in this range. We may therefore assume that
$T\ge2^{200}$, so that $X\ge T/2\ge T^{0.23}$.
In the proof of Lemma~\ref{sie:moment}, let $D=X$, $I=[1,X]$,
$\alpha=1$, $\epsilon_0=1$ and $\mathcal E=\varnothing$.
The first measure $\mu_{\mathrm d}$ has mass one at $I$.
From \eqref{sie:three}, \eqref{sie:euler} and \eqref{sie:other} we deduce
\[
 M_j(I,h)\ll \mathcal W(h)^{C_2}B_jG_j^{2/v}
            \frac{E_j^{1/q}}{L(1,\Ad f)},\qquad
 \frac{\log E_j}q
 =\frac2q\sum_{p\le z_j}\frac{|\lambda_f(p)|^q p^{q\beta_j}-1}p .
\]
For $0<\ell\le2$ and $p\le z_j$, we have
$p^{\ell\beta_j}-1\ll\beta_j\log p$. H\"older's inequality
and \eqref{prime:b} imply
\begin{equation}\label{sie:primeweight}
 \begin{aligned}
 \sum_{p\le z_j}\frac{|\lambda_f(p)|^\ell(p^{\ell\beta_j}-1)}p
 &\ll\beta_j
 \left(\sum_{p\le z_j}\frac{|\lambda_f(p)|^8\log p}p\right)^{\ell/8}
 \left(\sum_{p\le z_j}\frac{\log p}p\right)^{1-\ell/8}\\
 &\ll\beta_j(\log T)^{\ell/8}(\log z_j)^{1-\ell/8}
 \ll 2^{j\ell/8}.
 \end{aligned}
\end{equation}
We apply \eqref{sie:primeweight} with $\ell=q$. Since
$|\lambda_f(p)|^q-1\ge-1$, extending the remaining sum to $T$ costs
$O(1+j)$ by Mertens' formula. It follows from \eqref{prime:a} that
\begin{align*}
 \frac{\log E_j}q
 &\le\sum_{p\le T}\frac{|\lambda_f(p)|^2-1}{p}
       -\mathfrak D+O(1+j+2^{jq/8})\\
 &\le\log L(1,\Ad f)-\mathfrak D+O(1+j+2^{jq/8}).
\end{align*}
By \eqref{sie:G}, $\log G_j=o(2^j)$ uniformly in $T$, as
$j\to\infty$. Since $q<8$ and $B_j=\exp(-0.001\cdot2^j)$
for $j\ge1$, we obtain $\sum_{j=0}^{j_*}M_j(I,h)\ll \mathcal W(h)^{C_2}e^{-\mathfrak D}$.
Multiplication by $X$ proves the lemma.
\end{proof}

\subsection{The mean square estimate}\label{sec:joint}

We use Parseval's identity to keep the supremum over the
frequency outside the sum over $U$, as in Proposition~\ref{common}.

Let $v,w$ be finitely supported sequences on $\mathbb Z$.
Suppose that $\supp v$ is covered by a finite nonempty family
of disjoint intervals $U$ of length $J$, where $1\le J\le H$.
For $\xi\in\RR/\mathbb Z$, define
\[
 A_U(\xi)=\sum_{m\in U}v(m)e(\xi m),\qquad
 B_U(\xi)=\sum_{l\in U+[-2H,2H]}w(l)e(-\xi l).
\]
We claim that
\begin{equation}\label{joint:parseval}
 \sum_{|h|\le2H}\left|\sum_m v(m)w(m+h)\right|^2
 \ll \frac HJ\|w\|_2^2
      \left(\max_U\sum_{m\in U}|v(m)|\right)
      \sup_{\xi}\sum_U |A_U(\xi)|.
\end{equation}
For $|h|\le2H$, we have
\[
 \sum_m v(m)w(m+h)
 =\sum_U\sum_{m\in U}v(m)w(m+h)
 =\int_0^1\sum_U A_U(\xi)B_U(\xi)e(h\xi)\dd\xi .
\]
Applying Parseval's identity and Cauchy's inequality, we find
\begin{align*}
 \sum_{|h|\le2H}\left|\sum_m v(m)w(m+h)\right|^2
 &\le\int_0^1\left|\sum_U A_U(\xi)B_U(\xi)\right|^2\dd\xi\\
 &\le\left(\sup_{\xi}\sum_U |A_U(\xi)|^2\right)
       \sum_U\int_0^1|B_U(\xi)|^2\dd\xi .
\end{align*}
\begin{samepage}
By Parseval's identity for $B_U$ and the triangle inequality for $A_U$, we have
\[
 \sum_U\int_0^1|B_U(\xi)|^2\dd\xi
 =\sum_l|w(l)|^2\sum_{U:\,U\cap[l-2H,l+2H]\ne\varnothing}1
 \ll\frac HJ\|w\|_2^2
\]
and
\[
 \sup_\xi\sum_U|A_U(\xi)|^2
 \le\left(\max_U\sum_{m\in U}|v(m)|\right)
          \sup_\xi\sum_U|A_U(\xi)|.
\]
\end{samepage}
The first bound follows since at most $2+4H/J$ intervals $U$
meet $[l-2H,l+2H]$. This proves \eqref{joint:parseval}.

\begin{proof}[Proof of Theorem~\ref{thm:joint}]
The hypotheses \eqref{range} imply \eqref{sie:range}, with
$\sum_I1\le cT/D+2\ll_c T/D$. In \eqref{eq:joint}, we use
\begin{align*}
 \widetilde{\lambda}_f(n)\widetilde{\lambda}_f(n+h)
 &=\widetilde{\lambda}_f^-(n)\widetilde{\lambda}_f^-(n+h)
   +\widetilde{\lambda}_f^+(n)\widetilde{\lambda}_f(n+h)\\
 &\quad+\widetilde{\lambda}_f^-(n)\widetilde{\lambda}_f^+(n+h).
\end{align*}
By \eqref{excluded} with $b_n=|\widetilde{\lambda}_f^-(n)|$,
the first term contributes $O_c((\log H)^{-119763/114550})$
to the normalized mean square.

To separate the two indices in the remaining sums, we use
\[
 e\big((a_I h+b_I)n\big)=P_I(n)Q_I(n+h)e\left(-\frac{a_I h^2}{2}\right),
\]
where
\[
 P_I(n)=e\left(b_I n-\frac{a_I n^2}{2}\right),\qquad
 Q_I(m)=e\left(\frac{a_I m^2}{2}\right).
\]
Let $I^+=I+[0,2H]$. Omitting the factor $e(-a_I h^2/2)$
inside the absolute value, we obtain sums of the form
\[
 \sum_m v_I(m)w_I(m\pm h).
\]
With $m=n$ for the upper sign and $m=n+h$ for the lower sign,
the two pairs of sequences are
\[
 \begin{alignedat}{3}
 v_I(m)&=\ind_I(m)\widetilde{\lambda}_f^+(m)P_I(m),&\qquad w_I(l)&=\ind_{I^+}(l)\widetilde{\lambda}_f(l)Q_I(l),&\qquad l&=m+h,\\
 v_I(m)&=\ind_{I^+}(m)\widetilde{\lambda}_f^+(m)Q_I(m),&\qquad w_I(l)&=\ind_I(l)\widetilde{\lambda}_f^-(l)P_I(l),&\qquad l&=m-h .
 \end{alignedat}
\]
Both sequences are independent of $h$.

Let $J_I=I$ for the upper sign and $J_I=I^+$ for the lower sign.
For $J=H(\log H)^{-c-404}$, we have $1\le J\le H$ for large
$H$. Partition $J_I$ into disjoint half-open intervals $U$ of
length $J$ and a possible remainder of length less than $J$.
\begin{samepage}
Define
\[
 \mathcal B
 =\left\{I:\sum_{n\in I^+}|\widetilde{\lambda}_f(n)|^2>D(\log H)^{202}\right\}.
\]
For $I\notin\mathcal B$, let
\[
 \mathcal B_I
 =\left\{U:|U|=J,\ \sum_{m\in U}|\widetilde{\lambda}_f(m)|^2>J(\log H)^{202}\right\}.
\]
\end{samepage}
If $I^+$ meets $[x,x+D]$, then $I$ meets $[x-2H,x+D]$.
All but the two outermost such $I$ have length $D$ and lie in
this last interval. Its length is at most $3D$, so at most
five $I^+$ meet $[x,x+D]$. By \eqref{second}, we have
\[
 D|\mathcal B|+J\sum_{I\notin\mathcal B}|\mathcal B_I|
 \le\frac1{(\log H)^{202}}\sum_I\sum_{n\in I^+}
       |\widetilde{\lambda}_f(n)|^2
 \ll_c\frac T{(\log H)^{202}}.
\]
Discard the intervals $I\in\mathcal B$. For each remaining $I$,
discard the intervals in $\mathcal B_I$ and the remainder. Let
$E_{I,h}$ be the set of omitted indices $n\in I$. A discarded
$U$ excludes the integers in $I\cap U$ for the upper sign and
in $I\cap(U-h)$ for the lower sign. In either case at most
$J+1$ integers are lost per interval, including the remainder.
Since $J/D\le(\log H)^{-c-404}$, we obtain
\[
 \sum_I\sum_{h\sim H}|E_{I,h}|
 \ll_c H\left(D|\mathcal B|+J\sum_{I\notin\mathcal B}|\mathcal B_I|
            +\frac{TJ}D\right)
 \ll_c HT(\log H)^{-202}.
\]
For either sign, \eqref{sparse} bounds the contribution of
these terms to the normalized mean square by
$O_c((\log H)^{-202/101})=O_c((\log H)^{-2})$.

For each remaining $I$, let $\mathcal U_I$ denote
the family of retained intervals in $J_I$. We omit empty
families and restrict $v_I$ to the union of the retained intervals. Set $A_{I,U}(\xi)=\sum_{m\in U}v_I(m)e(\xi m)$.
\begin{samepage}
By construction and Cauchy's inequality, we have
\[
 \|w_I\|_2^2
 \le\sum_{n\in I^+}|\widetilde{\lambda}_f(n)|^2
 \le D(\log H)^{202}
\]
and
\[
 \max_{U\in\mathcal U_I}\sum_{m\in U}|v_I(m)|
 \le (J+1)^{1/2}\big(J(\log H)^{202}\big)^{1/2}
 \ll J(\log H)^{101}.
\]
\end{samepage}
Extending the outer sum to $|h|\le2H$ and applying
\eqref{joint:parseval}, we obtain for either sign
\begin{equation}\label{joint:short}
 \sum_{h\sim H}\left|\sum_m v_I(m)w_I(m\pm h)\right|^2
 \ll HD(\log H)^{303}\sup_{\xi}\sum_{U\in\mathcal U_I}|A_{I,U}(\xi)|.
\end{equation}

For each $I$, choose $\xi_I$ attaining the supremum in
\eqref{joint:short}. With $x_I=\inf I$, let
\[
 \alpha_I=
 \begin{cases}
  \xi_I+b_I-a_Ix_I & \text{for the upper sign},\\
  \xi_I+a_Ix_I     & \text{for the lower sign}.
 \end{cases}
\]
The identity $m^2=2x_I m-x_I^2+(m-x_I)^2$ implies
\[
 |A_{I,U}(\xi_I)|=\left|\sum_{m\in U}\widetilde{\lambda}_f^+(m)
 e\left(\alpha_I m\mp\frac{a_I}{2}(m-x_I)^2\right)\right|.
\]
For $u=\inf U$ and $m\in U$, we have
\[
 |a_I|\big|(m-x_I)^2-(u-x_I)^2\big|
 \le 2|a_I|J|J_I|\le 6|a_I|HD\,\frac JH\le 6(\log H)^{-404}.
\]
Replacing $(m-x_I)^2$ by $(u-x_I)^2$ leaves a constant factor
of modulus one outside the sum. Thus
\[
 \biggl|\,|A_{I,U}(\xi_I)|
 -\biggl|\sum_{m\in U}\widetilde{\lambda}_f^+(m)e(\alpha_I m)\biggr|\,\biggr|
 \ll(\log H)^{-404}\sum_{m\in U}|\widetilde{\lambda}_f(m)|.
\]
The same frequency $\alpha_I$ works for every
$U\in\mathcal U_I$. Each $J_I$ lies in $[1,3cT]$
and has length at most $3D$. Since every interval of length $D$
meets at most five of the $J_I$, we may apply the second part of
Proposition~\ref{common} with $3c$ in place of $c$ and
$A_0=404$, $K_1=c+404$, $K_2=3$, $K_3=5$. We obtain
\begin{align*}
 \sum_I\sup_\xi\sum_{U\in\mathcal U_I}|A_{I,U}(\xi)|
 &\ll_c(\log H)^{-404}
     \left(T+\sum_I\sum_{m\in J_I}|\widetilde{\lambda}_f(m)|\right)\\
 &\ll_c(\log H)^{-404}
     \left(T+T^{1/2}
          \left(\sum_{m\le3cT}|\widetilde{\lambda}_f(m)|^2\right)^{1/2}\right)\\
 &\ll_c T(\log H)^{-404}
\end{align*}
by bounded overlap, Cauchy's inequality and \eqref{second}.
Summing \eqref{joint:short} over $I$ and dividing by $HDT$, we find
\[
 \frac1{HDT}\sum_I\sum_{h\sim H}
 \left|\sum_m v_I(m)w_I(m\pm h)\right|^2
 \ll_c(\log H)^{303-404}=(\log H)^{-101}.
\]
Applying Cauchy's inequality to the original decomposition,
we deduce from this bound, \eqref{excluded} and the estimate
for the discarded terms that
\begin{equation}\label{joint:total}
 \begin{aligned}
 &\frac1{HDT}\sum_I\sum_{H\le h<2H}
 \left|\sum_{n\in I}\widetilde{\lambda}_f(n)\widetilde{\lambda}_f(n+h)e\big((a_I h+b_I)n\big)\right|^2\\
 &\hspace{15mm}\ll_c (\log H)^{-119763/114550}+(\log H)^{-2}+(\log H)^{-101}
 \ll_c (\log H)^{-1.04}.
 \end{aligned}
\end{equation}
This proves Theorem~\ref{thm:joint}.
\end{proof}

\section{Hecke eigenvalues at fixed shifts}\label{sec:micro}

For the small shifts in Section~\ref{sec:rect} and the main term in
Section~\ref{sec:pair}, we shall use the following limit formula.
For $h\in\mathbb Z$, consider the locally finite signed measure
\[
 \mu_{h,T}=\frac1T\sum_{n\ge1}
 \widetilde{\lambda}_f(n)\widetilde{\lambda}_f(n+h)\,\delta_{n/T}
\]
on $(0,\infty)$, where $\delta_x$ is the unit mass at $x$
and $\widetilde{\lambda}_f(n)=0$ for $n\le0$.

\begin{proposition}\label{prop:weak}
Let $h\in\mathbb Z$ be fixed. For every $w\in C_c((0,\infty))$, we have
\begin{equation}\label{weak}
 \lim_{T\to\infty}\int_0^\infty w(p)\dd\mu_{h,T}(p)
 =\ind_{h=0}\frac{6}{\pi^2}\int_0^\infty w(p)\dd p .
\end{equation}
Moreover, $|\mu_{h,T}|((0,R])\ll_{R,h}1$ for every $R>0$, and for
$0<\delta<1/2$, we have
\[
 \limsup_{T\to\infty}|\mu_{h,T}|((0,\delta])
 \ll \sqrt{\delta}\,(1+|\log\delta|).
\]
\end{proposition}

\subsection{Horizontal Fourier coefficients}

For fixed $h\in\mathbb Z$ and
$g\in C_c^\infty((0,\infty)\times\RR)$, we first prove
\begin{align}
 Q_{h,T}(g)
 &:=\int_0^\infty\sum_{n\in\mathbb Z}
 g\left(y,\frac{2\pi ny}T\right) \widehat f_y(n)\overline{\widehat f_y(n+h)}\dnu_y
 \notag\\
 &\longrightarrow \ind_{h=0}\int_0^\infty\int_{-1}^1
 g(y,u)\frac{\dd u}{\pi\sqrt{1-u^2}}\dnu_y .
 \label{micro:horizontal}
\end{align}

In a regular upper half-plane chart $U$ on $\XX$, write
\[
 \hbar=T^{-1},\qquad \rho(z,\xi)=y^2|\xi|^2,\qquad
 P_\hbar=\hbar^2\Delta-1,\qquad P_\hbar f=\tfrac14\hbar^2 f.
\]
Let $B$ be a classical pseudodifferential operator of order zero
with principal symbol $b_0$ and kernel compactly supported in $U\times U$.
Arithmetic quantum unique ergodicity (QUE) implies
\[
 \langle Bf,f\rangle\longrightarrow
 \int_U\int_0^{2\pi}
 b_0\left(z,\frac{\cos\theta}{y},\frac{\sin\theta}{y}\right)
 \frac{\dd\theta}{2\pi}\dnu(z).
\]
Indeed, the metric identifies the unit cosphere bundle with the
unit tangent bundle. By Lindenstrauss's theorem \cite[Theorem~1.4]{Li},
each microlocal limit is a multiple of normalized Liouville measure.
Since $\|(3/\pi)^{1/2}f\|_{L^2(\XX,\mu)}=1$, this multiple is one
by Soundararajan's theorem \cite[Theorem~1]{S} applied to any
function in $C_c^\infty(U)$ of nonzero integral.

For $b\in C_c^\infty(T^*U)$, choose $B$ as above with $b_0=b$
on $\rho=1$. We denote by $\operatorname{Op}_\hbar$ the properly
supported left quantization with phase
$(z-z')\cdot\xi/\hbar$. Conjugation by $(3/\pi)^{1/2}y^{-1}$ to
Euclidean $L^2$ and passage to Weyl quantization leave the principal
symbol unchanged, with an $O_b(\hbar)$ error in operator norm
\cite[Chapters~4, 5 and~14]{Z}.

Choose $\eta_B\in C_c^\infty(U)$ equal to one near both projections
of the support of the kernel of $B$, and $\vartheta_{\mathrm e}\in C_c^\infty((1/2,2))$
equal to one near $1$. With $c=\eta_B\vartheta_{\mathrm e}(\rho)$, both $\eta_B-c$
and $b_0c-b$ vanish on $\rho=1$. For either symbol $a$, we have
$a/(\rho-1)\in S^{-2}$ by smooth division. The composition formula implies
\[
 \operatorname{Op}_\hbar(a)f
 =\operatorname{Op}_\hbar\left(\frac{a}{\rho-1}\right)P_\hbar f
    +O_{L^2}(\hbar)=O_{L^2}(\hbar).
\]
On $\supp c$ the full symbol of $B$ at $(z,\xi/\hbar)$ is
$b_0(z,\xi)+O_{C^\infty}(\hbar)$. In the composition with
$\operatorname{Op}_\hbar(c)$, integration by parts in the intermediate
variable bounds the contribution from frequencies outside a slightly
larger annulus by $O_A(\hbar^A)$ for every $A>0$. Thus
\begin{align*}
 Bf=B(\eta_B f)
 &=B\operatorname{Op}_\hbar(c)f+O_{L^2}(\hbar)\\
 &=\operatorname{Op}_\hbar(b_0c)f+O_{L^2}(\hbar)\\
 &=\operatorname{Op}_\hbar(b)f+O_{L^2}(\hbar).
\end{align*}

On $\Gamma_\infty\backslash\HH$ define
\[
 A_T f(z)=\sum_{n\in\mathbb Z}g(y,2\pi ny/T)\widehat f_y(n)e(nx).
\]
For a compact interval $J\subset(0,\infty)$ with
$\supp g\subset J^\circ\times\RR$, write
$\mathcal S=(\RR/\mathbb Z)\times J$. By Parseval's identity and
the bounded multiplicity of the projection $\mathcal S\to\XX$, we have
\begin{align*}
 Q_{h,T}(g)&=\int_{\mathcal S}e(hx)(A_T f)(z)\overline{f(z)}\dnu(z),\\
 \|A_T f\|_{L^2(\mathcal S)}
 &\le\|g\|_\infty\|f\|_{L^2(\mathcal S)}\ll_{g,J}1.
\end{align*}
Cover the finitely many lifts of elliptic points in $\mathcal S$
by disks of total area at most $\delta$, and denote their union by $E$.
By QUE on $\XX$, bounded multiplicity and Cauchy's inequality, we obtain
\[
 \limsup_{T\to\infty}\int_{E\cap\mathcal S}|f|^2\dnu\ll_J\delta,
 \qquad
 \limsup_{T\to\infty}\int_{E\cap\mathcal S}|A_T f|\,|f|\dnu
 \ll_{g,J}\sqrt\delta .
\]
Let $J_g$ be the projection of $\supp g$ onto the $y$-axis.
Choose $0\le\eta\le1$ in $C_c^\infty(\mathcal S^\circ)$ vanishing near
these lifts and equal to one on $((\RR/\mathbb Z)\times J_g)\setminus E$.
By a finite partition of unity, write $\eta=\sum_U\eta_U$, each $\eta_U$
compactly supported in a patch $U$ projecting injectively to $\XX$.

For each $\eta_U$, choose $\widetilde{\eta}_U\in C_c^\infty(U)$ equal to one near $\supp\eta_U$.
By Fourier inversion and integration by parts, the horizontal
kernel of $A_T$ is the periodization of
\[
 K_y(v)=\frac1{2\pi\hbar}\int_\RR e^{iv\xi_x/\hbar}
                    g(y,y\xi_x)\dd\xi_x
 \ll_{A,g,J} T(1+T|v|)^{-A}.
\]
On a lift of width less than one, the nonzero translates contribute
$O_A(T^{-A})$ on $\supp\eta_U\times\supp\widetilde{\eta}_U$. Moreover, for
$(x,y)\in\supp\eta_U$ and $(x',y)\in\supp(1-\widetilde{\eta}_U)$ in the strip, we have
\[
 \sum_{m\in\mathbb Z}|K_y(x-x'+m)|\ll_A T^{-A},
\]
since $\|x-x'\|\gg_{\eta_U,\widetilde{\eta}_U}1$.
Hence on $\supp\eta_U$, we have
\[
 A_T f(z)=\int_\RR K_y(x-x')(\widetilde{\eta}_U f)(x',y)\dd x'
              +O_{L^2}(T^{-A})\qquad(A>0).
\]

Let $D_y=-i\partial_y$ and $\vartheta_{\mathrm v}\in C_c^\infty(\RR)$ with
$\vartheta_{\mathrm v}=1$ on $[-1,1]$. By Plancherel's theorem and
$\langle\Delta f,f\rangle=1/4+T^2$, we obtain
\[
 \|(1-\vartheta_{\mathrm v}(\hbar D_y/R))(\widetilde{\eta}_U f)\|_{L^2(\RR^2)}
 \ll\frac{\hbar}R\|\partial_y(\widetilde{\eta}_U f)\|_{L^2(\RR^2)}
 \ll_{\widetilde{\eta}_U} R^{-1}.
\]
\begin{samepage}
For fixed $R$, the local expression for $\eta_U e(hx)A_T$ with
the vertical cutoff applied first has left symbol
\[
 b_R(z,\xi)=\eta_U(z)e(hx)g(y,y\xi_x)\vartheta_{\mathrm v}(\xi_y/R),
\]
and
\[
 \|\eta_U e(hx)A_T f-\operatorname{Op}_\hbar(b_R)f\|_2
 \le C_{\eta_U,\widetilde{\eta}_U,g} R^{-1}+O_{\eta_U,\widetilde{\eta}_U,g,h,R}(\hbar),
\]
\end{samepage}
since the multiplier is bounded on $L^2$ and $\widetilde{\eta}_U=1$ near $\supp\eta_U$.
For large $R$, $\vartheta_{\mathrm v}(\xi_y/R)=1$ on $\rho=1$ over $\supp\eta_U$.
Applying QUE to each $b_R$ and summing over the patches, we find that
\begin{align*}
 Q_{h,T}(g)
 &=\int_J\int_0^1\int_0^{2\pi}e(hx)g(y,\cos\theta)
          \frac{\dd\theta}{2\pi}\dd x\dnu_y\\
 &\quad+O_{g,J}(\sqrt\delta)+O_{g,J,\delta}(R^{-1})+o(1)
\end{align*}
as $T\to\infty$. Here replacing $\eta$ by $1$ in the limiting
integral introduces an error of $O_g(\delta)$. Since
\[
 \int_0^1 e(hx)\dd x=\ind_{h=0},\qquad
 \int_0^{2\pi}g(y,\cos\theta)\frac{\dd\theta}{2\pi}
 =\int_{-1}^1 g(y,u)\frac{\dd u}{\pi\sqrt{1-u^2}},
\]
\eqref{micro:horizontal} follows on letting $R\to\infty$ and
then $\delta\to0^+$.

\subsection{Evaluation of the shifted sum}

For $0<2\pi py<1$, write
\[
 \Phi_y(p)=\Psi(2\pi py),\qquad G_y(p)=G(2\pi py).
\]
Since $z\Psi'(z)=-G(z)$, we have
\[
 y\frac{\partial \Phi_y}{\partial y}(p)=p\frac{\partial \Phi_y}{\partial p}(p)=-G_y(p).
\]
The phase difference contributes a factor $\cos(hG_y(p)/p)$.
We choose $g$ in \eqref{micro:horizontal} to cancel this factor
and recover $w(n/T)$ on integrating in $y$.

\begin{proof}[Proof of Proposition~\ref{prop:weak}]
Suppose first that $w\in C_c^\infty((0,\infty))$ is supported in
$[a,b]$, with $0<a<b$. Choose $0<u_0<u_1<1$ with $|h|G(u_0)<a/2$
and a nonnegative $\varphi_0\in C_c^\infty((u_0,u_1))$ of integral one.
For $p=u/(2\pi y)\in[a,b]$ and $u_0<u<u_1$, let
\[
 g(y,u)=\frac{\pi}{6}
 \frac{w(p)\varphi_0(u)uG(u)}{\cos(hG(u)/p)} .
\]
Since $G$ is decreasing, $|h|G(u)/p\le |h|G(u_0)/a<1/2$ and the
denominator is at least $\cos(1/2)$. Also $u_0/(2\pi b)\le y\le u_1/(2\pi a)$, so that
$g\in C_c^\infty((0,\infty)\times(0,1))$ after extension by zero.
For $h=0$, we change variables from $u$ to $p$ at fixed $y$ to obtain
\[
 \int_0^\infty\int_{-1}^1g(y,u)\frac{\dd u}{\pi\sqrt{1-u^2}}\dnu_y
 =\int_a^b w(p)\int_0^\infty 2\pi p\varphi_0(2\pi py)\dd y\dd p
 =\int_a^b w(p)\dd p .
\]
We conclude from \eqref{micro:horizontal} that
\begin{equation}\label{micro:target}
 Q_{h,T}(g)\longrightarrow\ind_{h=0}\int_0^\infty w(p)\dd p .
\end{equation}

For $p=n/T\in[a,b]$, write $p'=p+h/T$ and
$\theta_\pm=T(\Phi_y(p)\pm\Phi_y(p'))$. The function
$y\mapsto g(y,2\pi py)$ is supported in the interior of
$J_p=[u_0/(2\pi p),u_1/(2\pi p)]$. Since
\[
 |2\pi p'y-2\pi py|=\frac{2\pi |h|y}T\le\frac{|h|u_1}{aT},
\]
both arguments lie in $[u_0/2,(1+u_1)/2]$ for $y\in J_p$ and
all sufficiently large $T$ in terms of $a,h,u_0,u_1$. From \eqref{wkb} we obtain
\[
 W(2\pi py)W(2\pi p'y)
 =\frac{\pi\big(\cos\theta_- -\cos(\theta_++\pi/2)\big)}
        {\sqrt{G_y(p)G_y(p')}}+O(T^{-1}).
\]
On $J_p$ we have
\[
 -y\frac{\partial\theta_+}{\partial y}
 =T\big(G_y(p)+G_y(p')\big)\asymp T,\qquad
 \frac{\partial^2\theta_+}{\partial y^2}\ll T.
\]
The amplitude and its first $y$-derivative are uniformly bounded
in $p$. Since $g(y,2\pi py)$ vanishes near both endpoints of $J_p$,
one integration by parts shows that
\[
 \int_{J_p}\frac{yg(y,2\pi py)}{\sqrt{G_y(p)G_y(p')}}
        \cos(\theta_++\pi/2)\dnu_y\ll T^{-1}.
\]
\begin{samepage}
Expanding at $p$ to first order, we find
\[
 \theta_-=-h\frac{\partial \Phi_y}{\partial p}(p)+O(T^{-1})
 =hG_y(p)/p+O(T^{-1})
\]
and
\[
 G_y(p')=G_y(p)+O(T^{-1}).
\]
\end{samepage}
These estimates hold uniformly for $a\le p\le b$ and $y\in J_p$.
With $u=2\pi py$, we have
\[
 \int_{J_p} g(y,2\pi py)\frac{y\cos(hG_y(p)/p)}{G_y(p)}\dnu_y
 =\frac{w(p)}2\int_{u_0}^{u_1}\varphi_0(u)\dd u
 =\frac{w(p)}2.
\]
For large $T$, $n+h\ge aT-|h|>0$. Using the Fourier expansion of Section~\ref{sec:fouriernorm}, we obtain
\begin{align*}
 Q_{h,T}(g)
 &=|c_f|^2\int_{[a,b]}\int_{J_p} yg(y,2\pi py)
     W(2\pi py)W(2\pi p'y)\dnu_y\dd\mu_{h,T}(p)\\
 &=|c_f|^2\int_{[a,b]}\left(\frac{\pi}{2}w(p)+O_{w,h,\varphi_0}(T^{-1})\right)
                 \dd\mu_{h,T}(p)\\
 &=\frac{\pi^2}{6}(1+e^{-2\pi T})\int_0^\infty w(p)\dd\mu_{h,T}(p)
   +O_{w,h,\varphi_0}\big(T^{-1}|\mu_{h,T}|([a,b])\big).
\end{align*}

For every $R>0$, we have by Cauchy's inequality and \eqref{second}
\[
 |\mu_{h,T}|((0,R])
 \le\frac1T\sum_{1\le n\le RT+|h|}|\widetilde{\lambda}_f(n)|^2
 \ll_{R,h}1.
\]
It follows from \eqref{micro:target} that
\[
 \frac{\pi^2}{6}\int_0^\infty w(p)\dd\mu_{h,T}(p)
 =Q_{h,T}(g)+O_{w,h,\varphi_0}(T^{-1})
 \longrightarrow\ind_{h=0}\int_0^\infty w(p)\dd p.
\]
By the total variation bound and uniform approximation, \eqref{weak}
holds for all $w\in C_c((0,\infty))$. It also holds with $w_T$ on
the left if $w_T\to w$ uniformly with common compact support
$K\subset(0,\infty)$, since
\[
 \left|\int_0^\infty \big(w_T(p)-w(p)\big)\dd\mu_{h,T}(p)\right|
 \le\|w_T-w\|_\infty\,|\mu_{h,T}|(K)=o(1).
\]
Finally, if $0<\delta<1/2$ and $T\ge(1+|h|)/\delta$, then
$\delta T+|h|\le2\delta T$. By \eqref{eq:gsq} with
$U=(2\delta)^{-1}$, we~obtain
\[
 |\mu_{h,T}|((0,\delta])\le\frac1T\sum_{n\le2\delta T}|\widetilde{\lambda}_f(n)|^2
 \ll\sqrt\delta\,(1+|\log\delta|).
\]
\end{proof}

\section{The Bessel function and the off-diagonal terms}\label{sec:rect}

At $1-z\asymp T^{-2/3}$ the amplitude and the error bound in
\eqref{wkb} are both of order $T^{1/6}$. In estimating the fourth
moment on $0\le x\le1$, $y\ge3/8$, we use the length of the
transition interval for each $n\ge1$, namely
\[
 \int_{|1-2\pi ny/T|\le T^{-2/3}}\frac{\dd y}{y}
 =\log\frac{1+T^{-2/3}}{1-T^{-2/3}}\ll T^{-2/3}.
\]

\subsection{Estimates near and beyond the turning point}\label{sec:turn}

In the integral representation \cite[(10.32.9)]{DLMF}
\[
 W(z)=\frac{\sqrt T}{2}e^{\pi T/2}
       \int_\RR \exp(-Tz\cosh v+iTv)\dd v,
\]
we shift the contour to $v=u+i(\pi/2-\delta)$, $0<\delta<\pi/2$.
The vertical integrals tend to zero since
$\Re\cosh v\ge\sin\delta\cosh(\Re v)$ throughout the strip.
On the new line, $\Re\cosh v=\sin\delta\cosh u\ge\sin\delta(1+u^2/2)$.
Hence
\[
 |W(z)|\le\frac{\sqrt T}{2}e^{-T(z\sin\delta-\delta)}
       \int_\RR e^{-Tz\sin\delta\,u^2/2}\dd u,
\]
so that
\begin{equation}\label{decay}
 |W(z)|\ll (z\sin\delta)^{-1/2}
 \exp\{-T(z\sin\delta-\delta)\}.
\end{equation}
For $|z-1|\le CT^{-2/3}$ and $\delta=T^{-1/3}$, we have as $T\to\infty$
\[
 z\sin\delta\asymp T^{-1/3},\qquad
 T(z\sin\delta-\delta)=T(z-1)\delta+O_C(T\delta^3)=O_C(1),
\]
whence $W(z)\ll_C T^{1/6}$.
For $1<z\le2$ and $\delta=\sqrt{z-1}$,
$\delta-\delta^3/6\le\sin\delta\le\delta$ since $0<\delta\le1$. Hence
$z\sin\delta\asymp\sqrt{z-1}$ and
\[
 z\sin\delta-\delta
 \ge (z-1)\delta-\frac{z\delta^3}6
 \ge\frac23(z-1)^{3/2}.
\]
For $z\ge2$ and $\delta=1/2$,
$z\sin\delta-\delta\ge z(\sin(1/2)-1/4)\gg z$.
Hence there exists $c>0$ such that
\[
 |W(z)|\ll
 \begin{cases}
 r^{-1/4}\exp(-cTr^{3/2}) & (1<z\le2,\ z-1\asymp r),\\
 \exp(-cTz) & (z\ge2).
 \end{cases}
\]

Choose a smooth cutoff $0\le\vartheta_\infty\le1$ equal to one on
$[0,3/2]$ and zero on $[2,\infty)$. For $z_n=2\pi ny/T\ge3/2$,
we may decrease $c$ to obtain
\[
 W(z_n)\ll e^{-cTz_n}\le e^{-3cT/4}e^{-c\pi ny}.
\]
By Lemma~\ref{lem:primebounds}, we obtain uniformly for $y\ge3/8$
\begin{align*}
 \sqrt{\frac yT}\sum_{n\ge1}
 |\widetilde{\lambda}_f(n)(1-\vartheta_\infty(z_n))W(z_n)|
 &\ll e^{-3cT/4}\sqrt{\frac{y\log T}{T}}
       \sum_{n\ge1}n^\theta d(n)e^{-c\pi ny}\\
 &\ll e^{-3cT/4}.
\end{align*}
Replacing $W$ by $\vartheta_\infty W$ therefore costs $O(e^{-3cT/4})$
in $L^4(\nu)$ on the strip. The truncated expansion vanishes
for $y\ge T/\pi$.

For dyadic $1/2\le Y\le T$, write $y=Ye^s$ and $N=T/Y$, so that
\[
 z_n=\frac{2\pi ne^s}{N},\qquad
 \dnu(z)=\frac{3e^{-s}}{\pi Y}\dd x\dd s.
\]
Choose $0\le\omega\in C_c^\infty(\RR)$ with
\[
 \supp\omega\subset\{s:1/2<e^s<3\},\qquad
 \omega(s)\ge1\quad(3/4\le e^s\le2).
\]
For $Y=1/2$, this majorizes the indicator of $[3/8,1]$ in
the $y$-variable. On $\supp\omega$, we have $z_n>\pi n/N$, so the positive
frequencies contribute
\[
 \frac{c_f e^{s/2}}{\sqrt N}
 \sum_{1\le n\le2N/\pi}\widetilde{\lambda}_f(n)
             \vartheta_\infty(z_n)W(z_n)e(nx).
\]

We split the sum according to the distance $v=|1-z_n|$ from
the turning point. Let $\vartheta$ be smooth and nonincreasing on
$[0,\infty)$, equal to one on $[0,1/4]$ and zero on $[1/2,\infty)$.
Let $r_{\min}$ be the least power of two with $r_{\min}\ge T^{-2/3}$.
For dyadic $r$, define
\[
 \xi_r(v)=
 \begin{cases}
 \vartheta(v/(2r))-\vartheta(v/r),&r_{\min}\le r<1,\\
 1-\vartheta(v),&r=1 .
 \end{cases}
\]
Telescoping, we obtain
\[
 \vartheta(v/r_{\min})+\sum_{r_{\min}\le r\le1}\xi_r(v)=1 .
\]
The first term is supported in $v\le r_{\min}/2<T^{-2/3}$
and $\xi_r$ in $r/4\le v\le r$ for $r<1$. In both cases
$1/2\le z_n\le3/2$, whence $n\asymp N$ for $s\in\supp\omega$.

For $0<z<1$, let
\[
 \zeta_r(z)=\xi_r(1-z),\qquad
 W_0(z)=\frac{\sqrt{2\pi}}{\sqrt{G(z)}}\sin(T\Psi(z)+\pi/4).
\]
We extend both functions by zero for $z\ge1$.
The cutoffs $\zeta_r$ depend only on $r$ and satisfy
$\zeta_r^{(j)}(z)\ll_j r^{-j}$.

\subsection{The fourth moment of the remainder}\label{sec:remainder}

We group the transition term with the error at scale $r_{\min}$.
For $v=|1-z|$, let
\[
 R_r(z)=\vartheta_\infty(z)W(z)
     \big(\xi_r(v)+\ind_{r=r_{\min}}\vartheta(v/r_{\min})\big)
     -\zeta_r(z)W_0(z).
\]
Thus for every $z>0$, we have
\[
 \vartheta_\infty(z)W(z)
 =\sum_{r_{\min}\le r\le1}\big(\zeta_r(z)W_0(z)+R_r(z)\big).
\]
For the positive frequencies, let
\begin{samepage}
\[
 E_{Y,r}(x,s)=\frac1{\sqrt N}
 \sum_{1\le n\le2N/\pi}\widetilde{\lambda}_f(n)R_{r,n}(s)e(nx),
\]
where
\[
 R_{r,n}(s)=c_f e^{s/2}R_r(z_n)
 \quad(s\in\supp\omega),
\]
\end{samepage}
with $R_{r,n}(s)=0$ outside $\supp\omega$.

For $0<z<1$, we have $\zeta_r(z)(W(z)-W_0(z))\ll T^{-1}r^{-7/4}$ by
\eqref{wkb}, since $Tr^{3/2}\ge1$. On the decaying side and
in the transition range the bounds following \eqref{decay}
are of the same order or smaller, since
\[
 r^{-1/4}e^{-cTr^{3/2}}
 \ll r^{-1/4}(Tr^{3/2})^{-1}=T^{-1}r^{-7/4},\qquad
 T^{1/6}\asymp T^{-1}r_{\min}^{-7/4}.
\]
Thus $|R_{r,n}(s)|\ll T^{-1}r^{-7/4}$ uniformly in $n$ and $s$.
For $r<1$, $z_n=1+O(r)$ and
$\frac{\partial z_n}{\partial s}=z_n\ge1/2$ on $\supp R_{r,n}$. Thus $|\supp R_{r,n}|\ll r$.
If $s\in\supp R_{r,n}\cap\supp R_{r,m}$, we find
\[
 |n-m|=\frac{N|z_n-z_m|}{2\pi e^s}\ll rN.
\]
For $r=1$, the same estimates follow from $s\in\supp\omega$
and $n,m\le2N/\pi$.

For each $s$, only $O(1+rN)$ terms in $E_{Y,r}(x,s)$ are nonzero.
By Cauchy's inequality and Parseval's identity, we have
\[
 \sup_{0\le x\le1}|E_{Y,r}(x,s)|^2
 \ll\frac{1+rN}{N}\sum_{n\le2N/\pi}|\widetilde{\lambda}_f(n)R_{r,n}(s)|^2
 =(1+rN)\int_0^1|E_{Y,r}(x,s)|^2\dd x .
\]
Multiplying by the last integral and applying Cauchy's inequality
once more to the nonzero terms, we obtain
\begin{align*}
 \int_0^1 |E_{Y,r}(x,s)|^4\dd x
 &\ll\frac{1+rN}{N^2}
  \left(\sum_{n\le2N/\pi}|\widetilde{\lambda}_f(n)R_{r,n}(s)|^2\right)^2\\
 &\ll\frac{(1+rN)^2}{N^2}
  \sum_{n\le2N/\pi}|\widetilde{\lambda}_f(n)R_{r,n}(s)|^4.
\end{align*}
The support and size estimates for $R_{r,n}$ give
\[
 \int_\RR |R_{r,n}(s)|^4\dd s\ll r(T^{-1}r^{-7/4})^4=(Tr^{3/2})^{-4}.
\]
Since $1\le N=T/Y\le2T$, we may apply \eqref{arith} after
integrating in $s$. Using $(1+rN)^2\le2(1+r^2N^2)$, we obtain
\begin{align}
 \int_\RR\int_0^1 |E_{Y,r}(x,s)|^4\dd x\dd s
 &\ll_\eps\frac{(1+rN)^2}{N^2}
    \frac{NT^\eps}{(Tr^{3/2})^4}\notag\\
 &\ll_\eps T^\eps\left(\frac{1}{N(T^{2/3}r)^6}
      +\frac{1}{T^{1/3}Y(T^{2/3}r)^4}\right).\label{singleE}
\end{align}
The first term suffices when $rN<1$. Since $1\le T^{2/3}r_{\min}<2$,
the fourth roots of the two terms in \eqref{singleE} decrease
geometrically with respective ratios $2^{-3/2}$ and $2^{-1}$.
Summing over dyadic $r$, we find
\[
 \begin{aligned}
 \sum_r\|E_{Y,r}\|_{L^4(\dd x\,\dd s)}
 &=\sum_r\left(\int_\RR\int_0^1 |E_{Y,r}(x,s)|^4\dd x\dd s\right)^{1/4}\\
 &\ll_\eps T^{\eps/4}
   \big(N^{-1/4}+T^{-1/12}Y^{-1/4}\big).
 \end{aligned}
\]
As $YN=T$, we deduce for $0<\eps<1/3$ that
\begin{align}
 \sum_{Y\le T}\frac1Y
 \left(\sum_r\|E_{Y,r}\|_{L^4(\dd x\,\dd s)}\right)^4
 &\ll_\eps T^\eps \sum_{Y\le T}
    \left(\frac1T+\frac1{T^{1/3}Y^2}\right)\notag\\
 &\ll_\eps T^\eps\left(\frac{1+\log T}{T}+T^{-1/3}\right)=o(1).
 \label{Etail}
\end{align}
Since $f$ is real, \eqref{Etail} holds also for the full
remainder $E_{Y,r}+\overline{E_{Y,r}}$.

\subsection{The rectangle identity and the height integral}\label{sec:rectangle-identity}

We now consider the oscillatory terms $\zeta_r(z)W_0(z)$.
Integration in $y$ restricts the shifts $h,d$ in \eqref{rect}
essentially to $hd\ll N^2\sqrt r/T$. By symmetry and a smooth
partition of unity, we may restrict the sum to $H/2<h<2H$ and $d>H/2$.
We sum first over $d$ and apply \eqref{eq:joint} to the
$h$-sum using a common partition in $n$.

For $1/2\le Y\le T$, we retain the notation
\[
 y=Ye^s,\qquad N=T/Y,\qquad z_v=2\pi ve^s/N,\qquad
 \dnu(z)=\frac{3e^{-s}}{\pi Y}\dd x\dd s .
\]
We integrate against $\omega(s)\dd x\dd s$, where $\omega$ is
a fixed smooth real weight supported in $1/2<e^s<3$. For
the $L^4$ estimates, we use the majorant of Section~\ref{sec:turn}.

Let $r$ be a power of two with $r_{\min}\le r\le1$. For $\sigma=\pm1$ and
$0<z_v<1$, let
\[
 F_s(v)=\sigma T\Psi(z_v),\qquad
 \gamma_{\sigma,f}=\frac{c_f}{|c_f|}\frac{\sigma e(\sigma/8)}{i}.
\]
By Section~\ref{sec:fouriernorm}, we have
\[
 c_f\sqrt{2\pi}\,\sin(T\Psi(z)+\pi/4)
 =\frac{\pi}{\sqrt6}(1+e^{-2\pi T})^{1/2}
   \sum_{\sigma=\pm1}\gamma_{\sigma,f}\exp(i\sigma T\Psi(z)).
\]
For either sign $\sigma$ in this expansion, the positive
Fourier modes at scale $r$ contribute
\[
 S(x,s)=\frac1{\sqrt N}\sum_{n\ge1}c_n(s)e(nx),\qquad
 c_n(s)=\widetilde{\lambda}_f(n)a_n(s)\exp(iF_s(n)),
\]
where the amplitude for $0<z_v<1$ is
\[
 a_v(s)=\gamma_{\sigma,f}\frac{\pi}{\sqrt6}
 (1+e^{-2\pi T})^{1/2}e^{s/2}
 \frac{\zeta_r(z_v)}{\sqrt{G(z_v)}}.
\]
We extend $a_v(s)$ by zero for $z_v\ge1$ and omit these terms from
the sum. Since $f$ is real, the corresponding sum over negative
Fourier modes is $\overline S$.

On $\supp\zeta_r$, $1-z\asymp r$. Applying the product rule
with $G(z)^{-1/2}=(1-z^2)^{-1/4}$ and $\zeta_r^{(j)}(z)\ll_j r^{-j}$,
we obtain for every $j\ge0$
\[
 \frac{\mathrm d^j}{\mathrm d z^j}
 \left(\frac{\zeta_r(z)}{\sqrt{G(z)}}\right)
 \ll_j r^{-1/4-j}.
\]
Now $\frac{\partial z_v}{\partial s}=z_v$ and $\frac{\partial z_v}{\partial v}=2\pi e^s/N$.
Hence for $s\in\supp\omega$ and $j\ge0$, we have
\[
 \left|\frac{\partial^j a_v}{\partial s^j}(s)\right|\ll_j r^{-1/4-j},\qquad
 \left|\frac{\partial a_v}{\partial v}(s)\right|\ll N^{-1}r^{-5/4}.
\]
For $r=1$, these bounds are uniform down to $z_v=0$. On compact
height intervals, we may then replace $\zeta_1$ by any fixed smooth
cutoff supported in $[0,1-\delta]$, $\delta>0$. At every scale, we
may insert a fixed smooth multiplier $\vartheta_*(v/T,s)$, bounded
together with its derivatives, since $T^{-1}\le2N^{-1}$.

By orthogonality in $x$, we find
\begin{align}
 N^2\int_0^1 |S(x,s)|^4\dd x
 &=2\left(\sum_n |c_n(s)|^2\right)^2-\sum_n |c_n(s)|^4 \notag\\
 &\quad +4\Re\sum_{n,h,d\ge1}
        c_{n+h}(s)c_{n+d}(s)\overline{c_n(s) c_{n+h+d}(s)}.\label{rect}
\end{align}
The diagonal pairings in $n_1+n_2=n_3+n_4$ count $n_1=\cdots=n_4$
twice. Off the diagonal the smallest and largest indices lie
on the same side of the equality. If these are $n_3$ and $n_4$,
respectively, we may write
\[
 (n_1,n_2,n_3,n_4)=(n+h,n+d,n,n+h+d),\qquad h,d\ge1 .
\]
Here $(h,d)$ is ordered. Interchanging $n_3,n_4$ doubles the
sum, and exchanging the two sides adds its conjugate.

Let $M=N^2\sqrt r/T$ and define
\[
 R_4(n,h,d)=\widetilde{\lambda}_f(n)\widetilde{\lambda}_f(n+h)\widetilde{\lambda}_f(n+d)\widetilde{\lambda}_f(n+h+d)
\]
and
\[
 \phi_{s,h}(v)=F_s(v+h)-F_s(v).
\]
The height integral attached to $R_4(n,h,d)$ is
\begin{align*}
 K(n,h,d)
 &=\int_\RR  \omega(s)a_{n+h}(s)a_{n+d}(s)
      \overline{a_n(s)a_{n+h+d}(s)}\\
 &\hspace{32mm}\times
      \exp\big(i(\phi_{s,h}(n)-\phi_{s,h}(n+d))\big)\dd s .
\end{align*}
For any $B>0$, we have
\begin{equation}\label{K}
 |K(n,h,d)|\ll_B (1+hd/M)^{-B}.
\end{equation}
Indeed, on the common support, $1-z_v\asymp r$ for
$n\le v\le n+h+d$. Since $\frac{\partial F_s}{\partial s}(v)=-\sigma TG(z_v)$
and $G''(z)=-(1-z^2)^{-3/2}$, we obtain
\begin{align*}
 -\sigma\frac{\partial}{\partial s}\big(\phi_{s,h}(n)-\phi_{s,h}(n+d)\big)
 &=T\left(\frac{2\pi e^s}N\right)^2
       \int_0^h\int_0^d\frac{\dd b\dd a}{(1-z_{n+a+b}^2)^{3/2}}\\
 &\asymp\frac{Thd}{N^2r^{3/2}}=\frac{hd}{rM}.
\end{align*}
For $r<1$, we have $\frac{\partial z_n}{\partial s}=z_n\ge1/2$, so the range
of $s$ has length $O(r)$. For $r=1$, this follows from the
support of $\omega$. Write $s=s_0+rt$ on this interval and let
$\varphi(t)=\phi_{s,h}(n)-\phi_{s,h}(n+d)$. Differentiating the
double integral and using
$\left(rz\frac{\partial}{\partial z}\right)^jG''(z)\ll_j r^{-3/2}$ for $1-z\asymp r$, we find
\[
 |\varphi'(t)|\asymp hd/M,\qquad
 |\varphi^{(j)}(t)|\ll_j hd/M\quad(j\ge2).
\]
The rescaled amplitude satisfies
\[
 \frac{\partial^j}{\partial t^j}\big(r\omega(s)a_{n+h}(s)a_{n+d}(s)
          \overline{a_n(s)a_{n+h+d}(s)}\big)
 \ll_j r(r^{-1/4})^4=1.
\]
For $hd\le M$, this suffices. Otherwise
$\frac{\partial^j}{\partial t^j}(1/\varphi'(t))\ll_j M/(hd)$ on the support,
so repeated integration by parts proves \eqref{K}.

\subsection{A dyadic partition of the two shifts}

To avoid a sharp cutoff at $h=d$, let $\varrho$ be a smooth
even function, nondecreasing on $[0,\infty)$, with
$\varrho(t)=0$ for $|t|\le1/2$ and
$\varrho(t)=1$ for $|t|\ge1$. Define
\[
 w(t)=\varrho(t)-\varrho(t/2),\qquad
 w_1(t)=\tfrac12\big(\varrho(t)+\varrho(t/2)\big).
\]
For $h,d\ge1$, summing over dyadic $H$ gives
\begin{align*}
 &\sum_{H\ge1}\big\{w(h/H)w_1(d/H)+w_1(h/H)w(d/H)\big\}\\
 &\qquad=\sum_{H\ge1}\big\{\varrho(h/H)\varrho(d/H)
              -\varrho(h/(2H))\varrho(d/(2H))\big\}=1 .
\end{align*}
By symmetry the two terms on the left contribute equally
to \eqref{rect}. In the first term let
\[
 m=n+d,\qquad b_{n,h}(s)=c_{n+h}(s)\overline{c_n(s)}.
\]
As $w_1$ is even and $w_1(0)=0$, summing over $m<n$ adds the
conjugate of the sum over $m>n$. Thus the off-diagonal part of
$\int_\RR \omega(s)\int_0^1 |S(x,s)|^4\dd x\dd s$ is $\sum_H B_H$,
where
\begin{equation}\label{rect:block}
 B_H=\frac4{N^2}\sum_{h\ge1}w(h/H)
 \int_\RR \omega(s)\sum_{n,m\ge1}w_1\left(\frac{m-n}{H}\right)
        b_{n,h}(s)\overline{b_{m,h}(s)}\dd s .
\end{equation}
For this choice of $S$, let $\cR_{Y,r}=|\sum_H B_H|$.
By the supports of $w,w_1$,
$\zeta_r$ and $\omega$, the summation is restricted to
\[
 H/2<h<2H,\quad |m-n|>H/2,\quad \max(n,m)+h<N/\pi,\quad H\le2N.
\]

Suppose $Y\le T^{1/20}$. To estimate the tail in $|m-n|$ in
\eqref{rect:block}, let $T^{0.23}\le V\le X\ll T$ and $H\ll X$.
Divide $[1,X)$ into intervals $I$ of length $V$,
shortening the last if necessary. Summing \eqref{abb} with
$\alpha=1$ over $h$, we obtain
\begin{samepage}
\begin{equation}\label{rect:positive}
 \sum_{H/2<h<2H}\sum_I A_I(h)^2\ll HVX,
\end{equation}
where
\[
 A_I(h)=\sum_{n\in I}|\widetilde{\lambda}_f(n)\widetilde{\lambda}_f(n+h)|.
\]
\end{samepage}
For each $I$, there are $O(1)$ intervals $I'$ at distance at most
$2V$. By Cauchy's inequality, we therefore have
\begin{align*}
 &\sum_{H/2<h<2H}\sum_{\substack{1\le n,m<X\\|m-n|\le2V}}
 |\widetilde{\lambda}_f(n)\widetilde{\lambda}_f(n+h)
   \widetilde{\lambda}_f(m)\widetilde{\lambda}_f(m+h)|\\
 &\qquad\le\sum_{H/2<h<2H}\sum_{\operatorname{dist}(I,I')\le2V}
       A_I(h)A_{I'}(h)
 \ll\sum_{H/2<h<2H}\sum_I A_I(h)^2\ll HVX.
\end{align*}
Together with \eqref{K} this implies, for $U\ge0$ and $B>0$,
\begin{equation}\label{rect:tail}
 \frac{1}{N^2}
 \sum_{H/2<h<2H}\sum_{\substack{n,d\ge1\\d\ge\max(U,H/2)}}
 |R_4(n,h,d)K(n,h,d)|
 \ll_B \frac{\sqrt r}{Y}(1+HU/M)^{-B}.
\end{equation}
The sum is empty if $U>2N$ or $H>2N$. Otherwise let
\[
 X=2N,\qquad V=\max\{U,H/2,M/H\}.
\]
Since $r\ge T^{-2/3}$ and $Y\le T^{1/20}$, we have
\[
 M=\frac{T\sqrt r}{Y^2}\ge T^{17/30},\qquad
 T^{0.23}\le\sqrt{M/2}\le V\le2N
\]
for large $T$, the last inequality following from $M/H\le N/Y$.
On the support of $K$, $n+h+d<N/\pi<X$.
If $\max(U,H/2)\le d<V$, then $V=M/H$ and $HU/M\le1$.
With $m=n+d$ and $K(n,h,d)\ll1$, the estimate following
\eqref{rect:positive} bounds this part by $O(HV/N)=O(M/N)$.

For $V_j=2^jV\le2N$, $j\ge0$, we apply the same estimate
with $V_j$ in place of $V$ and \eqref{K} with exponent $B+1$.
As $HV_j/M\ge2^j\max(1,HU/M)$, we have
\begin{align*}
 \frac1{N^2}\sum_{H/2<h<2H}\sum_{\substack{n\ge1\\V_j\le d<2V_j}}
 |R_4(n,h,d)K(n,h,d)|
 &\ll_B \frac{HV_j}{N}(1+HV_j/M)^{-B-1}\\
 &\ll_B \frac{M}{N}\,2^{-jB}(1+HU/M)^{-B}.
\end{align*}
Summing over $j$ and using $M/N=\sqrt r/Y$ proves \eqref{rect:tail}.

\subsection{Linearization on a common partition}

For $Y\le T^{1/20}$, integrating in $s$ before taking absolute
values in \eqref{rect:block} and using \eqref{rect:tail} with
$U=0$, we obtain $|B_H|\ll\sqrt r/Y$. We use this estimate
for the exceptional scales
\[
 H<H_0\qquad\text{or}\qquad \max(Y,r^{-1})>(\log H)^6,
\]
where $H_0$ is a sufficiently large constant so that
Theorem~\ref{thm:joint} applies for $c=30$ and $H\ge H_0/2$.
There are $O(1+Y^{1/6}+r^{-1/6})$ such dyadic scales.

For the remaining $H$, we have $Y\le(\log H)^6$ and
$r\ge(\log H)^{-6}$. Our choice of $D$ then satisfies
\begin{equation}\label{rect:length}
 D=\frac{M(\log H)^{0.001}}{H},\qquad
 T(\log H)^{-15}\le HD\le4T(\log H)^{0.001},\qquad
 \frac DN\le\frac{2(\log H)^{0.001}}H .
\end{equation}
If $D<H$, then $|m-n|>H/2>D/2$ in \eqref{rect:block}. We apply
\eqref{rect:tail} with $U=D/2$ and $B=3000$ to~obtain
\[
 |B_H|\ll\frac{\sqrt r}{Y}(1+HD/(2M))^{-3000}
 \ll\frac{\sqrt r}{Y}(\log H)^{-3}.
\]
We may therefore suppose $D\ge H$. Since $H\le2N\le4T$, we have
\[
 D\ge\sqrt{HD}\ge\sqrt T(\log H)^{-7.5}
 \ge\sqrt T(\log(4T))^{-7.5}\ge T^{0.4}
\]
for all sufficiently large $T$.

Partition $[1,2N)$ into half-open intervals of length $D$,
shortening the last if necessary. If the intervals containing
$n,m$ are neither equal nor adjacent, then $|m-n|\ge D$, so
the same estimate applies to these pairs. Of the remaining
pairs consider first those for which either interval meets
$[1,T(\log H)^{-2}]$. Let $X=2T(\log H)^{-2}$. Since
\[
 2D\le8T(\log H)^{0.001}/H<X/2,
\]
both intervals lie in $[1,X)$ and $|m-n|\le2D$. By
\eqref{K} and the estimate following \eqref{rect:positive}
with $V=D$ and $H\le D<X$, these pairs contribute
$O(HDX/N^2)$, where
\[
 \frac{HDX}{N^2}
 =\frac XT\sqrt r\,(\log H)^{0.001}
 =2\sqrt r\,(\log H)^{-1.999}.
\]

For the remaining intervals $I$, let
\[
 \Sigma_I(h,s,\xi)=\sum_{n\in I}b_{n,h}(s)e(\xi n).
\]
Since $1-w_1\in C_c^\infty(\RR)$, we have by Fourier inversion
\begin{multline*}
 \sum_{n\in I,\ m\in I'} w_1\left(\frac{m-n}{H}\right)
   b_{n,h}(s)\overline{b_{m,h}(s)}
 =\Sigma_I(h,s,0)\overline{\Sigma_{I'}(h,s,0)}\\*
 {}-\int_\RR\widehat{1-w_1}(\beta)
      \Sigma_I(h,s,-\beta/H)\overline{\Sigma_{I'}(h,s,-\beta/H)}\dd\beta .
\end{multline*}
Each $I$ has at most three partners $I'$, including $I$ itself.
By $2|uv|\le |u|^2+|v|^2$ and $\|\widehat{1-w_1}\|_1<\infty$,
it thus suffices to bound
\begin{equation}\label{rect:separated}
 \frac1{N^2}\sum_I\int_\RR |\omega(s)|\sum_{H/2<h<2H}
                   |\Sigma_I(h,s,\xi)|^2\dd s
\end{equation}
uniformly in $\xi\in\RR/\mathbb Z$, with $I$ ranging over
the intervals disjoint from $[1,T(\log H)^{-2}]$.

For each interval $I$ with midpoint $m_I$, let
\[
 \mathcal S_I=\bigcup_{H/2<h<2H}\ \bigcup_{n\in I\cap\mathbb Z}
              \supp(\omega b_{n,h}).
\]
For $s\in\mathcal S_I$, some $n\in I$ satisfies $1-z_n\asymp r$.
Uniformly for $v\in I$, $0\le u\le2H$, \eqref{rect:length} implies
\[
 z_{v+u}\gg\frac{T(\log H)^{-2}}{N}\gg(\log H)^{-2},\quad
 |z_{v+u}-z_n|\ll\frac{D+H}{N}
      \ll r\frac{(\log H)^{6.001}}{H}.
\]
Thus $1-z_{v+u}\asymp r$ throughout $\mathcal S_I$. For $r<1$
this implies $s=\log(N/(2\pi m_I))+O(r)$, and for $r=1$, we use
$\mathcal S_I\subset\supp\omega$. Hence $|\mathcal S_I|\ll r$.

On $I+[0,2H]$, we use the identities
\[
 \Psi''(z)=z^{-2}G(z)^{-1},\qquad
 \Psi'''(z)=-2z^{-3}G(z)^{-1}+z^{-1}G(z)^{-3}.
\]
Since $THD/N^2=\sqrt r\,(\log H)^{0.001}$, we obtain
\begin{align*}
 HD\sup|F_s''|&\ll (\log H)^{4.001},\\
 HD^2\sup|F_s'''|&\ll (\log H)^{0.001}\frac DN
 \big((\log H)^6+(\log H)^2/r\big)\ll (\log H)^{-10}.
\end{align*}
Let $a=F_s''(m_I)/(2\pi)$. For $H/2<h<2H$ and $v\in I$,
we find
\begin{align*}
 \phi_{s,h}(v)-\phi_{s,h}(m_I)-2\pi ah(v-m_I)
 &=\int_{m_I}^v\int_0^h \big(F_s''(t+u)-F_s''(m_I)\big)\dd u\dd t\\
 &\ll HD^2\sup|F_s'''|\ll (\log H)^{-10}.
\end{align*}
The amplitude may also be evaluated at $m_I$, since
\[
 \left|a_{v+h}(s)\overline{a_v(s)}
       -a_{m_I+h}(s)\overline{a_{m_I}(s)}\right|
 \ll r^{-1/2}\frac D{rN}\ll r^{-1/2}(\log H)^{-10}.
\]
Thus, with
\[
 S_{I,h}(a,\xi)=\sum_{n\in I}
 \widetilde{\lambda}_f(n)\widetilde{\lambda}_f(n+h)e\big((ah+\xi)n\big),
\]
we have
\begin{align*}
 \Sigma_I(h,s,\xi)
 &=a_{m_I+h}(s)\overline{a_{m_I}(s)}
   \exp\big(i\phi_{s,h}(m_I)\big)e(-ahm_I)S_{I,h}(a,\xi)\\
 &\quad+O\big(r^{-1/2}(\log H)^{-10}A_I(h)\big).
\end{align*}
For each $s\in\mathcal S_I$, the same $a$ works for all $h$
and satisfies $|a|HD\le(\log H)^6$. Summing first over $h$
and using $|a_v(s)|\ll r^{-1/4}$ and $|\mathcal S_I|\ll r$,
we obtain
\begin{align*}
 \int_\RR  |\omega(s)|\sum_{H/2<h<2H}|\Sigma_I(h,s,\xi)|^2\dd s
 &\ll\max_{|a|HD\le(\log H)^6}
        \sum_{H/2<h<2H}|S_{I,h}(a,\xi)|^2\\
 &\quad+(\log H)^{-20}\sum_{H/2<h<2H}A_I(h)^2.
\end{align*}
For each $I$ and $\xi$, choose $a_I$ attaining this maximum.
Splitting at $H$ and using \eqref{rect:positive} with $V=D$ and
$X=2N$ for the error, we bound \eqref{rect:separated} by a constant times
\[
 \frac1{N^2}\sum_{H'\in\{H/2,H\}}\sum_I\sum_{H'\le h<2H'}
                 |S_{I,h}(a_I,\xi)|^2
       +\frac{HD}{N}(\log H)^{-20}.
\]
For $H'=H/2$ or $H$, we have $H'\le D\le2N\le4T$,
$D\ge T^{0.4}$ and, by \eqref{rect:length},
\[
 \tfrac12T(\log H)^{-15}\le H'D\le4T(\log H)^{0.001},
 \qquad |a_I|H'D\le(\log H)^6 .
\]
The intervals remaining after the omission of the small $n$ form
a disjoint family in $[1,4T]$, with only the last interval
possibly shorter than $D$. The maximizing $a_I$ is independent
of $h$, since we took the maximum after summing over $h$.
As $\log H'=\log H+O(1)$, Theorem~\ref{thm:joint}
applies to both ranges with $c=30$ and $b_I=\xi$.
By \eqref{eq:joint} the first term is
$O(HDT(\log H)^{-1.04}/N^2)$, uniformly in $\xi$.
Adding the contribution of the omitted pairs and using
$HDT/N^2=\sqrt r\,(\log H)^{0.001}$, we~obtain
\begin{equation}\label{sixfour}
 |B_H|\ll \frac{HDT}{N^2}\big((\log H)^{-1.04}+(\log H)^{-2}\big)
           +\frac{\sqrt r}{Y}(\log H)^{-3}
       \ll\sqrt r\,(\log H)^{-1.039}.
\end{equation}
The sum over powers of two satisfies
\[
 \sum_{H\ge H_0}(\log H)^{-1.039}
 \ll(\log H_0)^{-0.039}.
\]
Including the exceptional $H$, we conclude that for $Y\le T^{1/20}$
\begin{equation}\label{sixfive}
 \cR_{Y,r}\le\sum_H |B_H|
 \ll\sqrt r+\frac{\sqrt r}{Y}(1+Y^{1/6}+r^{-1/6})
 \ll r^{1/3}.
\end{equation}

\subsection{Fixed shifts and the sum over heights}

For fixed $Y,r$, we sharpen \eqref{sixfive} to
\begin{equation}\label{sixsix}
 \cR_{Y,r}\le\sum_H |B_H|=o(1).
\end{equation}
Choose $H_1\ge H_0$ so large that $\max(Y,r^{-1})\le(\log H_1)^6$.
For all sufficiently large $T$, it follows from \eqref{sixfour} that
\[
 \sum_{H\ge H_1}|B_H|\ll\sqrt r\,(\log H_1)^{-0.039}.
\]
Thus we need only prove $B_H=o(1)$ for each of the finitely
many $H<H_1$ and then let $H_1\to\infty$.
Since $1-w_1((m-n)/H)$ vanishes for $|m-n|\ge2H$, we obtain
from \eqref{rect:block}
\[
 B_H=4\sum_{H/2<h<2H}w(h/H)
     \int_\RR \omega(s)\left|\frac1N\sum_n b_{n,h}(s)\right|^2\dd s
     +O_{H,r,\eps}(T^\eps/N).
\]
Indeed, let $d=m-n$. For each of the $O(H^2)$ pairs $(h,d)$ with $|d|<2H$,
H\"older's inequality and \eqref{arith} give
\[
 \sum_{n\ge1,\ n+d\ge1}|b_{n,h}(s)b_{n+d,h}(s)|
 \ll r^{-1}\sum_{n\le 2N/\pi}|\widetilde{\lambda}_f(n)|^4
 \ll_\eps r^{-1}NT^\eps.
\]
The error is $o(1)$ for $0<\eps<1$.

In terms of the measures of Section~\ref{sec:micro}, we have
\[
 \frac1N\sum_n b_{n,h}(s)
 =Y\int_0^\infty a_{Tp+h}(s)\overline{a_{Tp}(s)}
                  \exp(i\phi_{s,h}(Tp))\dd\mu_{h,T}(p).
\]
For $s\in\supp\omega$ and $0<\delta<1/4$, we write $y=Ye^s$ and
insert a smooth cutoff $0\le\vartheta_\delta\le1$ vanishing for
$p\le\delta$ and equal to one for $p\ge2\delta$. Wherever the
integrand is nonzero, Taylor's formula gives
\[
 \phi_{s,h}(Tp)=\sigma T\big(\Phi_y(p+h/T)-\Phi_y(p)\big)
 =\sigma h\frac{\partial \Phi_y}{\partial p}(p)+O_{\delta,Y,r,h}(T^{-1}).
\]
In the next display, we extend each expression by zero
outside the support of its amplitude.
Since $1-z\gg r$ throughout $\supp\zeta_r$ and
$|\gamma_{\sigma,f}|=1$, we have uniformly for
$p\in[\delta,2/(\pi Y)]$
\begin{align*}
 &Y\vartheta_\delta(p)a_{Tp+h}(s)\overline{a_{Tp}(s)}
                \exp(i\phi_{s,h}(Tp))\\
 &\qquad\longrightarrow \frac{\pi^2}6
   \frac{y\vartheta_\delta(p)|\zeta_r(2\pi py)|^2}{G_y(p)}
                 \exp\left(i\sigma h\frac{\partial \Phi_y}{\partial p}(p)\right).
\end{align*}
Since $h\ne0$, \eqref{weak} and the uniform total variation
bound on the common compact support imply that the integral
with $\vartheta_\delta$ is $o(1)$. By Proposition~\ref{prop:weak}, we have
\[
 \limsup_{T\to\infty}\left|\frac1N\sum_n b_{n,h}(s)\right|
 \ll_{Y,r,h}\limsup_{T\to\infty}|\mu_{h,T}|((0,2\delta])
 \ll_{Y,r,h}\sqrt\delta\,(1+|\log\delta|).
\]
Letting $\delta\to0^+$ proves pointwise convergence to zero.
Moreover,
\[
 \left|\frac1N\sum_n b_{n,h}(s)\right|
 \ll_{Y,r}|\mu_{h,T}|((0,2/(\pi Y)])\ll_{Y,r,h}1.
\]
Dominated convergence in $s$ now proves \eqref{sixsix}.
With a fixed smooth multiplier $\vartheta_*(n/T,s)$ in $S$,
the additional factor converges uniformly on the compact support,
\[
 \vartheta_*(p+h/T,s)\overline{\vartheta_*(p,s)}
 \longrightarrow|\vartheta_*(p,s)|^2 .
\]
The same bound near $p=0$ applies since $\vartheta_*$ is bounded.
Thus \eqref{sixsix} holds for the cutoffs of Section~\ref{sec:pair}.

For $Y>T^{1/20}$ and any $h,d\ge1$, H\"older's inequality and
\eqref{arith} give
\[
 \sum_{1\le n\le 2N/\pi-h-d}|R_4(n,h,d)|
 \le\sum_{n\le2N/\pi}|\widetilde{\lambda}_f(n)|^4
 \ll_\eps NT^\eps .
\]
Applying \eqref{K} with $B=3$ and summing first over $d$,
we obtain
\begin{align*}
 \cR_{Y,r}
 &\ll_\eps \frac{T^\eps}{N}
       \sum_{h,d\ge1}(1+hd/M)^{-3}\\
 &\ll_\eps \frac{T^\eps}{N}
       \sum_{h\ge1}\min\big(M/h,(M/h)^3\big)
 \ll_\eps \frac{T^\eps M\log T}{N}
 =\frac{T^\eps\sqrt r\log T}{Y}.
\end{align*}
The sum over $h$ is $O(M^3)$ for $M<1$. For $M\ge1$, we split
at $h=M$ to obtain $O(M(1+\log M))$.

Maximizing over the two signs for each $Y,r$, we obtain
for $0<\eps<1/10$
\begin{align*}
 \sum_{T^{1/20}<Y\le T}\frac1Y
       \left(\sum_r\max_S\cR_{Y,r}^{1/4}\right)^4
 &\ll_\eps T^\eps\log T\sum_{Y>T^{1/20}}\frac1{Y^2}
                     \left(\sum_r r^{1/8}\right)^4\\
 &\ll_\eps T^{\eps-1/10}\log T=o(1).
\end{align*}
By H\"older's inequality, for $Y\le T^{1/20}$, we have
\[
 \left(\sum_r\max_S\cR_{Y,r}^{1/4}\right)^4
 \le\left(\sum_r r^{1/12}\right)^3
          \sum_r r^{-1/4}\max_S\cR_{Y,r}.
\]
From \eqref{sixfive} and \eqref{sixsix} we deduce
\[
 \frac{\max_S\cR_{Y,r}}{Yr^{1/4}}\ll\frac{r^{1/12}}Y,\qquad
 \lim_{T\to\infty}\frac{\max_S\cR_{Y,r}}{Yr^{1/4}}=0
 \quad\text{for fixed }Y,r.
\]
Extend the summands by zero for $r<r_{\min}$ or $Y>T^{1/20}$.
The majorant is summable over dyadic $Y\ge1/2$ and $r\le1$.
By dominated convergence for $Y\le T^{1/20}$ and the bound
above for larger $Y$, we obtain
\begin{equation}\label{roff}
 \sum_{Y\le T}\frac1Y
      \left(\sum_r\max_S\cR_{Y,r}^{1/4}\right)^4=o(1).
\end{equation}
It remains to estimate the diagonal term
$2(\sum_n|c_n(s)|^2)^2$ in \eqref{rect}.

\section{The diagonal terms and the cusp}\label{sec:cusp}

For each diagonal pairing in \eqref{rect}, we need a bound for the
mass of $|\widetilde{\lambda}_f(m)|^2$ in $|m-n|\ll rN$.
We combine a height average with a direct estimate for this mass.
The resulting exponent $3/7$ of $Y$ in the bound for $m_Y$ is
less than $1/2$, which allows us to sum over the heights.

\subsection{The diagonal bound}

We retain the notation $N=T/Y$ and $s=\log(y/Y)$ for
$1/2\le Y\le T$. Let
\[
 \mu_Y(n)=\frac{|\widetilde{\lambda}_f(n)|^2}{N},\qquad
 \mu_Y(I)=\sum_{n\in I}\mu_Y(n),\qquad m_Y=\mu_Y([1,10N]).
\]
Throughout this section $\omega$ denotes the majorant of
Section~\ref{sec:turn} and the integrals in $x$ extend over one
period. Omitting the negative term in \eqref{rect}, we bound
the diagonal contribution by
\begin{align*}
 \cD_{Y,r}
 &=\max_S\frac{2}{N^2}\int_\RR \omega(s)
                \left(\sum_n|c_n(s)|^2\right)^2\dd s\\
 &=2\max_S\sum_{n,m\le10N}\mu_Y(n)\mu_Y(m)
           \int_\RR \omega(s)|a_n(s)a_m(s)|^2\dd s ,
\end{align*}
\begin{samepage}
where the maximum is as in \eqref{roff}. The support in $s$
has length $O(r)$, so
\[
 \int_\RR \omega(s)|a_n(s)a_m(s)|^2\dd s\ll r\,(r^{-1/4})^4=1 .
\]
For $r<1$, the integral vanishes unless $1-r\le z_n,z_m<1$
for some $s\in\supp\omega$. In particular,
\[
 n,m\asymp N,\qquad
 |n-m|=\frac N{2\pi e^s}|z_n-z_m|\ll rN .
\]
\end{samepage}
Summing first over $m$, we obtain for a sufficiently small
absolute constant $c_1>0$
\begin{samepage}
\begin{subequations}\label{diag6}
\begin{equation}\label{diag6:a}
 \cD_{Y,r}\ll m_Y
    \sup_{\substack{I\subset[c_1N,10N]\\|I|\ll rN}}\mu_Y(I)
\qquad (r<1)
\end{equation}
and
\begin{equation}\label{diag6:b}
 \cD_{Y,r}\ll m_Y^2\qquad (0<r\le1).
\end{equation}
\end{subequations}
\end{samepage}

\subsection{Height averages and inversion}

Choose a nonnegative $\varphi_1\in C_c^\infty((-1,1))$ of integral one.
Let $u=u_0+wt$ and suppose that $c\le u\le C'$ on $\supp\varphi_1$
for fixed $0<c<C'$. Define
\[
 \mathcal M(Y,u_0,w)=\int_{\supp\varphi_1}\varphi_1(t)\int_0^1
             |f(x+iYu)|^2\dd x\dd t .
\]

\begin{lemma}\label{lem:height}
For $1/2\le Y\le(\log T)^{10}$ and $(\log T)^{-40}\le w\le1$, we have
\begin{equation}\label{M}
 \mathcal M(Y,u_0,w)\ll_{\varphi_1,c,C'}1+\frac Yw e^{-\mathfrak D},
\end{equation}
where $\mathfrak D$ is defined in \eqref{sie:defect}.
\end{lemma}

\begin{proof}
Choose a nonnegative $\rho\in C_c^\infty((1,6))$ equal to one on
$[2,5]$. The interval $[2Y,5Y]$ contains $\lfloor3Y\rfloor\gg Y$
periods of $f$ in $x$. Thus
\[
 \mathcal M(Y,u_0,w)\ll\frac1{Y^2w}\int_{\HH}
 \rho(x/Y)\varphi_1\left(\frac{y/Y-u_0}{w}\right)
 |f(x+iy)|^2\dd x\dd y .
\]
Writing $-1/z=(U+iV)/Y$ and $R=U^2+V^2$, we find that
$x=-YU/R$, $y=YV/R$ and $\dd x\dd y=Y^2R^{-2}\dd U\dd V$.
The transformed weight and the bound obtained by automorphy are
\[
 K(U,V)=\frac{\rho(-U/R)}{wR^2}
               \varphi_1\left(\frac{V/R-u_0}{w}\right)
\]
and
\[
 \mathcal M(Y,u_0,w)\ll
 \int_{\HH} K(U,V)|f((U+iV)/Y)|^2\dd U\dd V.
\]
On $\supp K$, we have $-U,V\asymp1$ and
$\frac{\partial}{\partial U}(V/R)=-2UV/R^2\asymp1$. For fixed $V$, the support
in $U$ has length $O(w)$ and $\frac{\partial^j K}{\partial U^j}\ll_j w^{-1-j}$.
Two integrations by parts show that
\[
 \left|\int_\RR  K(U,V)e(hU/Y)\dd U\right|\ll(1+|h|w/Y)^{-2}.
\]
Let $J\subset(0,\infty)$ be a fixed compact interval containing the
projection of $\supp K$ onto the $V$-axis. For $h\in\mathbb Z$, let
\[
 I_h=\int_J\left|\int_0^1|f(x+iV/Y)|^2e(-hx)\dd x\right|\dd V.
\]
Expanding $|f|^2$ in a Fourier series in $x$, we obtain
\[
 \mathcal M(Y,u_0,w)\ll I_0+\sum_{h\ge1}(1+hw/Y)^{-2}I_h.
\]

By Lemma~\ref{lem:low}, $I_h\le I_0\ll_J1$. With $X=TY$ and
$H_*=XT^{-3/4}$, the shifts $h>H_*$ contribute
$O_J((Y/w)^2/H_*)=O_J(Yw^{-2}T^{-1/4})=o(1)$.

For $1\le h\le H_*$, we use the Fourier expansion of $f$.
The estimates in Sections~\ref{sec:bessel} and~\ref{sec:turn} imply
\[
 |W(z)|^2\ll
 \begin{cases}
 (|1-z|+T^{-2/3})^{-1/2},&0<z\le2,\\
 \exp(-c_2 Tz),&z>2
 \end{cases}
\]
for some $c_2>0$. In particular, we have uniformly for $p>0$
\[
 \int_J |W(2\pi pV)|^2\dd V\ll_J1,
\]
since only $p\asymp_J1$ can meet the turning region and
$|1-2\pi pV|^{-1/2}$ is locally integrable. For $n\ne0$, we obtain
\[
 |\widehat f_{V/Y}(n)|=|c_f|\sqrt{V/X}\,
 |\widetilde{\lambda}_f(|n|)W(2\pi |n|V/X)|.
\]
In the convolution for the $h$th Fourier coefficient of $|f|^2$,
we may restrict the sum to
$\max(|n|,|n+h|)\le C_J X$ for a sufficiently large $C_J\ge1$.
Since $h=o(X)$, both Bessel factors in the tail decay exponentially.
By Lemma~\ref{lem:primebounds} and $d(n)\ll n^{1/64}$,
$|\widetilde{\lambda}_f(n)|\ll n^{1/8}(\log T)^{1/2}$, so the
tail is $O(e^{-c_3T})$ for some $c_3>0$.

By Cauchy's inequality in $V$, separating equal and opposite signs
of $n,n+h$, we obtain
\begin{align*}
 I_h&\ll\frac1X\sum_{n\le C_JX}
 |\widetilde{\lambda}_f(n)\widetilde{\lambda}_f(n+h)|
 +\frac1X\sum_{1\le n<h}
 |\widetilde{\lambda}_f(n)\widetilde{\lambda}_f(h-n)|+e^{-c_3 T}\\
 &\ll \mathcal W(h)^{C_2}e^{-\mathfrak D}
      +\frac{h^{5/4}\log T}X+e^{-c_3T}
 \ll \mathcal W(h)^{C_2}e^{-\mathfrak D}+T^{-1/4}.
\end{align*}
The last line follows from Lemma~\ref{sie:gain} with $T/2\le C_J X\ll T^2$ and
$H_*^{5/4}/X=X^{1/4}T^{-15/16}\le T^{-7/16}$.
Partial summation and \eqref{sie:Q} with $b=C_2$ give
\[
 \sum_{h\ge1}\frac{\mathcal W(h)^{C_2}}{(1+hw/Y)^2}
 =\frac{2w}Y\int_1^\infty\frac{\sum_{1\le h\le t}\mathcal W(h)^{C_2}}
                                  {(1+tw/Y)^3}\dd t
 \ll\frac wY\int_1^\infty\frac{t\dd t}{(1+tw/Y)^3}
 \ll\frac Yw .
\]
Since $\mathcal W(h)\ge1$, it follows that
\[
 \mathcal M(Y,u_0,w)\ll 1+\frac Yw(e^{-\mathfrak D}+T^{-1/4}).
\]
This proves \eqref{M} since $(Y/w)T^{-1/4}=o(1)$.
\end{proof}

\subsection{Averages near the turning point}

We bound $\mu_Y(I)$ by averaging just below the turning points
of the terms with $n\in I$. By Section~\ref{sec:fouriernorm} and
Parseval's identity, we have
\begin{equation}\label{PS}
 \int_0^1 |f(x+iYu)|^2\dd x
 =2\sum_{n\ge1}|\widehat f_{Yu}(n)|^2
 =\frac{2\pi}{3}(1+e^{-2\pi T})\,u
       \sum_{n\ge1}\mu_Y(n)\,|W(2\pi n u/N)|^2 .
\end{equation}
Let $u=u_0+wt$, $z=2\pi nu/N$. If $1-z\asymp w$ on
$\supp\varphi_1$ and $Tw^{3/2}\to\infty$, then \eqref{wkb} implies
\[
 |W(z)|^2
 =\frac{\pi}{G(z)}\big(1+\sin(2T\Psi(z))\big)
   +O(T^{-1}w^{-2}+T^{-2}w^{-7/2}).
\]
Using $\frac{\partial}{\partial t}\Psi(z)=-wG(z)/u$,
$G(z)^2\asymp w$ and $\frac{\partial}{\partial t}(G(z)^2)=-2wz^2/u\ll w$, we obtain by integration by parts
\[
 \int_{\supp\varphi_1}\frac{\varphi_1(t)}{G(z)}\sin(2T\Psi(z))\dd t
 =-\frac1{2Tw}\int_{\supp\varphi_1}
   \frac{\mathrm d}{\mathrm d t}\left(\frac{u\varphi_1(t)}{G(z)^2}\right)
   \cos(2T\Psi(z))\dd t
 \ll\frac1{Tw^2}.
\]
As $T^{-2}w^{-7/2}\ll T^{-1}w^{-2}$, it follows that
\[
 \int_{\supp\varphi_1}\varphi_1(t)|W(z)|^2\dd t
 =\pi\left(1+O\left(\frac1{Tw^{3/2}}\right)\right)
   \int_{\supp\varphi_1}\frac{\varphi_1(t)}{G(z)}\dd t
 \asymp w^{-1/2}.
\]

For $u_0=3/(200\pi)$ and $w=1/(200\pi)$, $2\pi nu/N\le2/5$
when $n\le10N$. For $Y\le(\log T)^{10}$, positivity in \eqref{PS}
and the estimate \eqref{M} give
\[
 m_Y\ll\mathcal M(Y,3/(200\pi),1/(200\pi))
      \ll1+Ye^{-\mathfrak D}.
\]

Let $I\subset[c_1N,10N]$ have length $O(rN)$, with
$(\log T)^{-40}\le r\le1$. For small $r$, consider the turning points
$u_n^*=N/(2\pi n)$, $n\in I$. Since
\[
 u_n^*\asymp1,\qquad
 |u_n^*-u_m^*|=\frac{N|n-m|}{2\pi nm}\ll r,
\]
we may choose $u_0=\inf_{n\in I}u_n^*-3r$ and $w=r$.
Then $u=u_0+rt\asymp1$ for $|t|\le1$. For every $n\in I$, we have
\[
 2r\le u_n^*-u\ll r,\qquad
 1-2\pi nu/N=(u_n^*-u)/u_n^*\asymp r .
\]
Since $Tr^{3/2}\to\infty$, \eqref{PS} and the Bessel estimate give
\[
 r^{-1/2}\mu_Y(I)
 \ll \sum_{n\in I}\mu_Y(n)\int_{\supp\varphi_1}\varphi_1(t)u|W(2\pi nu/N)|^2\dd t
 \ll\mathcal M(Y,u_0,r).
\]
For $r\gg1$, we use $\mu_Y(I)\le m_Y$. We conclude from \eqref{M} that
for $1/2\le Y\le(\log T)^{10}$,
\begin{equation}\label{turn6}
 m_Y\ll1+Ye^{-\mathfrak D},\qquad
 \mu_Y(I)\ll r^{1/2}+Yr^{-1/2}e^{-\mathfrak D}
 \quad((\log T)^{-40}\le r\le1).
\end{equation}

\subsection{Short intervals}

We next estimate $\mu_Y(I)$ by grouping the small prime factors
of $n$ as in Section~\ref{sec:sieve}. Let $v,q$ be as in
\eqref{sie:exponents} and $\xi=2/v=1-1/q=20/79$.

\begin{lemma}\label{cusp:local}
Suppose $1/2\le Y\le(\log T)^{10}$ and $T^{-2/3}\le r\le1$.
For every interval $I\subset[1,10N]$ of length $O(rN)$, we have
\begin{equation}\label{shortmass}
 \mu_Y(I)\ll r^{1-\xi}\min\big\{(\log T)^\xi,e^{3\mathfrak D/4}\big\}.
\end{equation}
\end{lemma}

\begin{proof}
For $2\le T<2^{200}$, $10N\le20T$, so
$\mu_Y(I)\ll Y\ll1$ by \eqref{second}. Since $r\ge T^{-2/3}$ and
$\mathfrak D\ge0$, the right-hand side of \eqref{shortmass}
is bounded below by a positive constant in this range.

We may therefore assume $T\ge2^{200}$. We use the notation of
the proof of Lemma~\ref{sie:moment} with $\alpha=1$, $X_0=T$
and $C_4=20$. Thus $j_*$ is the least index for which
$z_{j_*}<2$, where $z_j=T^{0.005\,2^{-j}}$. For $0\le j\le j_*$,
let $Z_j=\log z_j$ and define
\[
 w_j(a)=\frac{|\lambda_f(a)|^2}{a^{1-2\beta_j}},\qquad
 A_{j,k}=\sum_{\substack{r_{z_j}(a)=a\\k\le\log a<k+1}}w_j(a),
\]
and
\[
 A_j=\sum_{k\ge0} A_{j,k}=\prod_{p\le z_j}D_p(1-2\beta_j).
\]
We claim that
\begin{equation}\label{cusp:bins}
 \left(\sum_{k\ge0}A_{j,k}^q\right)^{1/q}
 \ll A_j\min\{1,Z_j^{-\xi}e^{3\mathfrak D/4}\}.
\end{equation}
The bound by $A_j$ suffices for $Z_j<1$.

With the notation of \eqref{sie:defect}, let
$\mathcal P_0=\{p\le z_j:|\lambda_f(p)|^2\le8\}$. For $u\ge0$, we use the inequality
\[
 u\ind_{u\le8}+\tfrac34F(u)\ge3/10>\xi.
\]
The minimum of $u+\tfrac34 F(u)$ occurs at $u=(3/7)^{1/(1-q/2)}=(3/7)^{118/39}$ and equals
\[
 \frac34\frac{39}{79}\big(1-(3/7)^{79/39}\big)
 >\frac34\frac{39}{79}\frac{40}{49}>\frac3{10}.
\]
For $u>8$, we have $F(u)\ge F(8)>1$ since $8^{q/2}<5$ and
$2/q<3/2$.

For $a\ge1$ and $R\ge1$, let
\[
 L_j(a)=\max\bigl(\{0\}\cup\{\log p:p\mid a,\ p\in\mathcal P_0\}\bigr),
 \qquad
 A_{j,<R}=\sum_{\substack{r_{z_j}(a)=a\\ L_j(a)<R}}w_j(a).
\]
For $1\le R\le Z_j$, Mertens' formula implies
\begin{align*}
 \log\frac{A_j}{A_{j,<R}}
 &=\sum_{\substack{p\in\mathcal P_0\\\log p\ge R}}
                          \log D_p(1-2\beta_j)\\
 &\ge\sum_{\substack{p\in\mathcal P_0\\\log p\ge R}}\frac{|\lambda_f(p)|^2}p-O(1)
 \ge\frac3{10}\log\frac{Z_j}{R}-\frac34\mathfrak D-O(1),
\end{align*}
since $D_p(1-2\beta_j)\ge1+|\lambda_f(p)|^2/p$ and $|\lambda_f(p)|^2\le8$ in the first sum.
Thus for all $R\ge1$, we have
\[
 A_{j,<R}\ll A_j(R/Z_j)^{3/10}e^{3\mathfrak D/4}.
\]

For dyadic $1\le R\le Z_j$, let
\[
 A_{j,k,R}=\sum_{\substack{r_{z_j}(a)=a\\ k\le\log a<k+1\\ R\le L_j(a)<2R}}w_j(a).
\]
Then $\sum_k A_{j,k,R}\le A_{j,<2R}$. For each $a$ counted in $A_{j,k,R}$, let $p$ be the prime with $\log p=L_j(a)$.
Writing $a=p^i b$ with $p\nmid b$, we have
$w_j(a)=w_j(p^i)w_j(b)$ and $b$ is counted in $A_{j,<2R}$.
For each $b$, the condition on $\log a$ restricts $i\log p$
to an interval of length one. Hence
\[
 \max_k A_{j,k,R}\le A_{j,<2R}\sup_{t\in\RR}
 \sum_{\substack{p\in\mathcal P_0,\ R\le\log p<2R\\
                  i\ge1,\ t\le i\log p<t+1}}w_j(p^i)
 \ll A_{j,<2R}/R .
\]
Indeed, for $i=1$, $w_j(p)\le8e^{0.001}/p$, since
$2\beta_j\log z_j\le10^{-3}$. If the interval $[t,t+1)$ meets
$[R,2R)$, then $t\ge0$ and $t+1\ge R$. By Chebyshev's bound, we obtain
\[
 \sum_{\substack{p\in\mathcal P_0\\ t\le\log p<t+1}}w_j(p)
 \ll e^{-t}\sum_{p\le e^{t+1}}1\ll\frac1{t+1}\le\frac1R .
\]
For $i\ge2$, we use the Kim--Sarnak bound and
$1-2\beta_j-2\theta>3/4$ to obtain
\[
 \sum_{p\ge e^R}\sum_{i\ge2}w_j(p^i)
 \le\sum_{p\ge e^R}\sum_{i\ge2}(i+1)^2p^{-i(1-2\beta_j-2\theta)}
 \ll\sum_{p\ge e^R}p^{-3/2}\ll e^{-R/2}.
\]
Since $1-1/q=\xi$, we have
\[
 \left(\sum_k A_{j,k,R}^q\right)^{1/q}
 \le(\max_k A_{j,k,R})^\xi\left(\sum_k A_{j,k,R}\right)^{1/q}
 \ll A_{j,<2R}R^{-\xi}.
\]
Including the integers counted by $A_{j,<1}$ and summing over $R$,
we obtain
\[
 \left(\sum_k A_{j,k}^q\right)^{1/q}
 \ll A_{j,<1}+ A_j Z_j^{-3/10} e^{3\mathfrak D/4}
         \sum_{1\le R\le Z_j}R^{3/10-\xi}
 \ll A_j Z_j^{-\xi}e^{3\mathfrak D/4}.
\]
This proves \eqref{cusp:bins}.

For $n\in I$, choose the least $j$ with $a=r_{z_j}(n)\le T^{0.01}$
and write $n=ad$. Then $(a,d)=1$, $P^-(d)>z_j$ and
\[
 B_j^2|\lambda_f(a)|^2a^{2\beta_j}g_j(d)^2
 =|\lambda_f(n)|^2
  \left(\frac{r_{z_{j-1}}(n)}{T^{0.01}}\right)^{2\beta_j}
 \ge|\lambda_f(n)|^2,
\]
with equality for $j=0$. For each $0\le j\le j_*$ and $k\ge0$, define
\[
 C_{j,k}=\frac{e^k}{N}\sum_{\substack{d\le10Ne^{-k}\\P^-(d)>z_j}}g_j(d)^v.
\]
Interchanging the sums and using $10N\le20T$, we find
\[
 \sum_{k\ge0}C_{j,k}
 =\frac1N\sum_{\substack{d\le10N\\P^-(d)>z_j}}g_j(d)^v
         \sum_{0\le k\le\log(10N/d)}e^k
 \ll G_j .
\]
For $a\le T^{0.01}$, we have
$rN/a\ge T^{1/3-0.01}(\log T)^{-10}\gg1+z_j^{20}$.
From \eqref{sie:sieve} with $N_0\asymp rN/a$ and Mertens' formula we deduce
\[
 \sum_{\substack{d\in I/a\\P^-(d)>z_j}}1
 \ll\frac{rN}a\prod_{p\le z_j}(1-1/p)\ll\frac{rN}{aZ_j}.
\]
If $k\le\log a<k+1$, then $d\le10Ne^{-k}$ for $d\in I/a$.
Applying H\"older's inequality, we find
\[
 \sum_{\substack{d\in I/a\\P^-(d)>z_j}}g_j(d)^2
 \ll\left(\frac{rN}{a Z_j}\right)^{1-\xi}(Ne^{-k}C_{j,k})^\xi
 \ll\frac Na(r/Z_j)^{1-\xi}C_{j,k}^\xi .
\]
The factor $1/a$ combines with $|\lambda_f(a)|^2a^{2\beta_j}$
to give $w_j(a)$. We may now drop $a\le T^{0.01}$ in the
upper bound and sum over $k\le\log a<k+1$ for each $k$.
By H\"older's inequality with $1/q+\xi=1$, we have
\[
 \sum_{k\ge0} A_{j,k}C_{j,k}^{\xi}
 \le\left(\sum_{k\ge0} A_{j,k}^q\right)^{1/q}
     \left(\sum_{k\ge0} C_{j,k}\right)^\xi .
\]
Using \eqref{cusp:bins} and the bound for $\sum_{k\ge0}C_{j,k}$, we obtain
\begin{align*}
 \mu_Y(I)
 &\ll r^{1-\xi}\sum_{j=0}^{j_*}
    \frac{B_j^2}{L(1,\Ad f)Z_j^{1-\xi}}\sum_{k\ge0}A_{j,k} C_{j,k}^\xi\\
 &\ll r^{1-\xi}\sum_{j=0}^{j_*}
    \frac{B_j^2 A_j G_j^\xi}{L(1,\Ad f) Z_j^{1-\xi}}
         \min\{1,Z_j^{-\xi}e^{3\mathfrak D/4}\}.
\end{align*}

The Kim--Sarnak bound and $2(1-2\beta_j-2\theta)>3/2$ give
\[
 D_p(1-2\beta_j)=1+|\lambda_f(p)|^2 p^{2\beta_j-1}+O(p^{-3/2}).
\]
By \eqref{sie:primeweight} with $\ell=2$ and \eqref{prime:a}, we deduce
\begin{align*}
 \log A_j
 &\le\sum_{p\le z_j}\frac{|\lambda_f(p)|^2 p^{2\beta_j}}p+O(1)
 \le\sum_{p\le T}\frac{|\lambda_f(p)|^2}p+O(1+2^{j/4})\\
 &\le\log L(1,\Ad f)+\log\log T+O(1+2^{j/4}).
\end{align*}
As $(\log T)/Z_j=200\cdot2^j$, we obtain
\[
 \frac{A_j}{L(1,\Ad f) Z_j^{1-\xi}}
       \min\{1,Z_j^{-\xi}e^{3\mathfrak D/4}\}
 \ll 2^j\exp\big(O(1+2^{j/4})\big)
       \min\{(\log T)^\xi,e^{3\mathfrak D/4}\}.
\]
By \eqref{sie:G}, $\log G_j\ll1+2^{79j/80}(1+j)^{1/80}=o(2^j)$,
as $j\to\infty$, uniformly in $T$. Since
$B_j^2=\exp(-0.002\cdot2^j)$ for $j\ge1$, we have
\[
 \sum_{j=0}^{j_*}B_j^2G_j^\xi 2^j\exp\big(O(1+2^{j/4})\big)\ll1.
\]
This proves \eqref{shortmass}.
\end{proof}

\subsection{Summing the diagonal bounds}

Suppose first that $1/2\le Y\le(\log T)^{10}$.
By \eqref{turn6} and Lemma~\ref{cusp:local} with $I=[1,10N]$ and $r=1$, we have
\[
 m_Y\ll\min\{1+Ye^{-\mathfrak D},e^{3\mathfrak D/4}\}
 \le 1+(Ye^{-\mathfrak D})^{3/7}(e^{3\mathfrak D/4})^{4/7}
 \ll Y^{3/7}.
\]
For $I\subset[c_1N,10N]$ of length $O(rN)$ and $r\ge(\log T)^{-40}$,
the same interpolation gives
\begin{align*}
 \mu_Y(I)
 &\ll r^{1/2}+(Yr^{-1/2}e^{-\mathfrak D})^{3/7}
                  (r^{59/79}e^{3\mathfrak D/4})^{4/7}\\
 &= r^{1/2}+Y^{3/7}r^{235/1106}\ll Y^{3/7}r^{1/5}.
\end{align*}
For $T^{-2/3}\le r<(\log T)^{-40}$, we have by \eqref{shortmass}
\[
 \mu_Y(I)\ll r^{1-\xi}(\log T)^\xi\le r^{117/158}\le r^{1/5}.
\]
For $0<r_0\le1$, we deduce from \eqref{diag6} that
\begin{equation}\label{cusp:majorant}
 \cD_{Y,r}^{1/4}\ll Y^{3/14}r^{1/20},\qquad
 \frac1Y\left(\sum_{r\le r_0}\cD_{Y,r}^{1/4}\right)^4
 \ll Y^{-1/7}r_0^{1/5}.
\end{equation}
For $(\log T)^{10}<Y\le T$, we obtain from \eqref{sumharm}
\[
 m_Y\le10\sum_{n\le10N}\frac{|\widetilde{\lambda}_f(n)|^2}{n}
 \ll\log T .
\]
By \eqref{diag6:b} the $O(\log T)$ scales then contribute
\[
 \frac1Y\left(\sum_{r\le1}\cD_{Y,r}^{1/4}\right)^4
 \ll\frac{(\log T)^6}{Y}\ll Y^{-2/5}.
\]

Both bounds are summable over dyadic $Y$. For fixed $Y,r$ and
any fixed interval $J\subset[0,10/Y]$, we have by
Proposition~\ref{prop:weak} with $h=0$
\[
 \mu_Y(TJ)=Y\mu_{0,T}(J)\longrightarrow \frac{6Y}{\pi^2}|J|.
\]
Indeed, away from zero we approximate $\ind_J$ from above and
below by continuous functions of compact support, using positivity
of $\mu_{0,T}$ and the fact that the limiting measure has no atoms at
the endpoints. If $0$ is an endpoint, the part in $(0,\delta]$
contributes at most $O(Y\sqrt\delta\,(1+|\log\delta|))$ to the
limsup by Proposition~\ref{prop:weak}. Letting $\delta\to0^+$
gives the same limit. In particular, $m_Y\to60/\pi^2$.
Partition $[0,10/Y]$ into intervals of length $r/Y$, with the
last possibly shorter. Each $I/T$ in \eqref{diag6:a} meets $O(1)$
members of this fixed finite partition. Hence
\[
 \limsup_{T\to\infty}\sup_{\substack{I\subset[c_1N,10N]\\|I|\ll rN}}
 \mu_Y(I)\ll r,\qquad
 \limsup_{T\to\infty}\cD_{Y,r}^{1/4}\ll r^{1/4}.
\]
Extend $\cD_{Y,r}$ by zero outside the ranges of $Y$ and $r$.
For fixed $Y$, the first estimate in \eqref{cusp:majorant}
holds for all sufficiently large $T$. Using summable domination
first in $r$ and then in $Y$, we obtain for fixed $Z\ge3/8$ and $0<r_0\le1$
\begin{equation}\label{cusp:limit}
 \limsup_{T\to\infty}\sum_{Y>Z/3}\frac1Y
       \left(\sum_{r\le r_0}\cD_{Y,r}^{1/4}\right)^4
 \ll \sum_{Y>Z/3}\frac1Y\left(\sum_{r\le r_0}r^{1/4}\right)^4
 \ll\frac{r_0}{Z}.
\end{equation}

\subsection{Truncating the cusp and the turning region}

Let $3/8\le y\le T$. With $\omega$ as in Section~\ref{sec:turn},
define
\[
 \eta_Y(y)=\frac{\omega(\log(y/Y))}
 {\displaystyle\sum_{1/2\le Y'\le T}\omega(\log(y/Y'))},
\]
where $Y$ and $Y'$ run over powers of two in $[1/2,T]$.
By the choice of $\omega$,
the denominator is at least one, and only $y/3<Y'<2y$
contribute. Thus at most three terms occur. In particular,
\[
 \sum_Y\eta_Y(y)=1,\qquad
 0\le\eta_Y(y)^4\le\eta_Y(y)\le\min\{1,\omega(\log(y/Y))\}.
\]

For an oscillatory sum $S$ at scale $r$ and $s=\log(y/Y)$, this and \eqref{rect} give
\begin{align*}
 \int_{3/8\le y\le T}|\eta_Y(y) S(x,s)|^4\dnu(z)
 &=\frac3{\pi Y}\int_{3/8\le Ye^s\le T}
     e^{-s}\eta_Y(Ye^s)^4 |S(x,s)|^4\dd x\dd s\\
 &\ll\frac1Y\int_\RR\int_0^1\omega(s)|S(x,s)|^4\dd x\dd s
 \ll\frac1Y(\cD_{Y,r}+\cR_{Y,r}).
\end{align*}

\begin{samepage}
For each $Y,r$, let $S$ run over the two sums corresponding to
$\sigma=\pm1$ in Section~\ref{sec:rectangle-identity}. For $0<r_0\le1$, define
\[
 \cV_{r_0}(x,y)=2\Re\sum_Y\eta_Y(y)\sum_{r\le r_0}
                \left(\sum_S S(x,s)+E_{Y,r}(x,s)\right)
\]
and
\[
 E_{\le r_0}(x,y)=2\Re\sum_Y\eta_Y(y)\sum_{r\le r_0}E_{Y,r}(x,s).
\]
\end{samepage}
Both functions are extended by zero for $y>T$. For $3/8\le y\le T$,
at most three weights $\eta_Y(y)$ are nonzero, so by H\"older's inequality we obtain
\[
 |E_{\le r_0}(x,y)|^4\le 16\cdot3^3\sum_Y\eta_Y(y)^4
 \left|\sum_{r\le r_0} E_{Y,r}(x,\log(y/Y))\right|^4.
\]
By the triangle inequality in $L^4$ and \eqref{Etail}, we have
\[
 \sup_{0<r_0\le1}\|E_{\le r_0}\|_{L^4(y\ge3/8,\nu)}^4
 \ll\sum_Y\frac1Y
 \left(\sum_r\|E_{Y,r}\|_{L^4(\dd x\,\dd s)}\right)^4=o(1).
\]
\begin{samepage}
For $y>Z\ge3/8$, only $Y>Z/3$ contribute. By the triangle inequality, we obtain
\[
 \left\|\eta_Y\sum_{r\le r_0}\sum_S S\right\|_{L^4(Z<y\le T,\nu)}
 \ll Y^{-1/4}\sum_{r\le r_0}
      \big(\cD_{Y,r}^{1/4}+\max_S\cR_{Y,r}^{1/4}\big).
\]
\end{samepage}

Using bounded overlap in $Y$ and the estimate for $E_{\le r_0}$, we deduce
\[
 \int_{y>Z}|\cV_{r_0}(x,y)|^4\dnu(z)
 \ll\sum_{Y>Z/3}\frac1Y
      \left(\sum_{r\le r_0}\cD_{Y,r}^{1/4}\right)^4
 +\sum_Y\frac1Y
      \left(\sum_r\max_S\cR_{Y,r}^{1/4}\right)^4+o(1).
\]
By \eqref{roff} the second sum is $o(1)$. Since
$\|f-\cV_1\|_{L^4(y\ge3/8,\nu)}=o(1)$ by Sections~\ref{sec:turn} and~\ref{sec:remainder},
\eqref{cusp:limit} with $(Z,r_0)=(3/8,1)$ gives
$\int_{y\ge3/8}|f(z)|^4\dnu(z)\ll1$. For fixed $Y_0\ge2$ and $0<r_0\le1$,
we obtain from \eqref{cusp:limit} with $(Z,r_0)=(Y_0,1)$ and
then with $Z=3/8$,
\begin{samepage}
\begin{subequations}\label{tailV}
\begin{equation}\label{tailV:a}
 \limsup_{T\to\infty}\int_{y>Y_0}|f(z)|^4\dnu(z)\ll Y_0^{-1}
\end{equation}
and
\begin{equation}\label{tailV:b}
 \limsup_{T\to\infty}
  \|\cV_{r_0}\|_{L^4(y\ge3/8,\nu)}^4\ll r_0 .
\end{equation}
\end{subequations}
\end{samepage}

\section{Pairing of directions and the weighted fourth moment}\label{sec:pair}

Let $\mathcal C=(\RR/\mathbb Z)\times(0,\infty)$ with coordinates
$z=x+iy$, and let $g_1\in C_c^\infty(\mathcal C)$ be supported in
$3/8\le y\le Y_1$.
We first evaluate the fourth moment on this strip and then
unfold to prove Theorem~\ref{goal}. Throughout this section $\|\cdot\|_4$
denotes the $L^4$-norm on $3/8\le y\le Y_1$ with respect to $\dnu$.
The implied constants may depend on $Y_1$.

\subsection{Truncation of the Fourier expansion}

Let $0<\kappa<1/10$ be dyadic. With the cutoff $\vartheta$ from
Section~\ref{sec:turn}, we define
\[
 \vartheta_1(v)=
 \begin{cases}
  1-\vartheta(v/4),&v\ge0,\\
  0,&v<0,
 \end{cases}
 \qquad
 \vartheta_\kappa(p,y)=\vartheta_1(p/\kappa)\vartheta_1((1-2\pi py)/\kappa).
\]
Thus $\vartheta_1$ is smooth, vanishes on $(-\infty,1]$ and equals one
on $[2,\infty)$.
Recall that $G_y(p)=G(2\pi py)$ and $\Phi_y(p)=\Psi(2\pi py)$.
\begin{samepage}
With $p=n/T$, we define
\begin{subequations}\label{amp}
\begin{equation}\label{amp:a}
 a_\sigma(p,y)=\gamma_{\sigma,f}\frac{\pi}{\sqrt6}
            \frac{\sqrt y\,\vartheta_\kappa(p,y)}{\sqrt{G_y(p)}},
 \qquad
 \gamma_{\sigma,f}=\frac{c_f}{|c_f|}\frac{\sigma e(\sigma/8)}{i}
\end{equation}
and
\begin{equation}\label{amp:b}
 S_\kappa(x,y)=T^{-1/2}\sum_{\sigma=\pm1}\sum_{n>0}
   \widetilde{\lambda}_f(n) a_\sigma(p,y)e(nx)\exp(i\sigma T\Phi_y(p)).
\end{equation}
\end{subequations}
\end{samepage}
Each summand is extended by zero outside $0<2\pi py<1$.
The common factor $(1+e^{-2\pi T})^{1/2}$ in the expansion
of \eqref{wkb} in Section~\ref{sec:rectangle-identity} may be omitted.
Indeed, by Cauchy's inequality and \eqref{second}, we have
\[
 \big((1+e^{-2\pi T})^{1/2}-1\big)|S_\kappa(x,y)|
 \ll_\kappa\frac{e^{-2\pi T}}{\sqrt T}
       \sum_{n\ll T}|\widetilde{\lambda}_f(n)|
 \ll_\kappa\sqrt T e^{-2\pi T}.
\]

We approximate $f$ by twice the real part of $S_\kappa$. More precisely,
\begin{equation}\label{pair:truncation}
 \lim_{\kappa\to0^+}\limsup_{T\to\infty}
                 \|f-2\Re S_\kappa\|_4=0.
\end{equation}

By \eqref{Etail} and bounded overlap in $Y$, the remainders
$E_{Y,r}$ together contribute $o(1)$ in $L^4$. For
$v=1-2\pi py>0$ and $r_{\min}<4\kappa$, we have
\[
 \sum_{r\ge4\kappa}\zeta_r(2\pi py)
 =1-\vartheta(v)+\sum_{4\kappa\le r<1}
       \big(\vartheta(v/(2r))-\vartheta(v/r)\big)
 =1-\vartheta(v/(4\kappa))=\vartheta_1(v/\kappa).
\]
Since $N^{-1/2}e^{s/2}=\sqrt{y/T}$ and $\sum_Y\eta_Y=1$,
the oscillatory terms removed by $\vartheta_1(v/\kappa)$ sum to
$\cV_{2\kappa}-E_{\le2\kappa}$. We deduce from \eqref{tailV:b} and \eqref{Etail} that
\[
 \limsup_{T\to\infty}\|\cV_{2\kappa}-E_{\le2\kappa}\|_4^4
 \ll\kappa.
\]

Cover $[3/8,Y_1]$ by finitely many height intervals as in Section~\ref{sec:turn}.
For $0<p\le2\kappa$ and $\kappa$ sufficiently small in terms of $Y_1$,
we have on the support of each majorant
\[
 2\pi py\le\tfrac12,\qquad
 \vartheta_1((1-2\pi py)/\kappa)=\zeta_1(2\pi py)=1.
\]
Thus on these supports, for $0<2\pi py<1$, we have
\[
 \sum_{r_{\min}\le r\le1}\zeta_r(2\pi py)-\vartheta_\kappa(p,y)
 =\sum_{r_{\min}\le r\le2\kappa}\zeta_r(2\pi py)
 +\bigl(1-\vartheta_1(p/\kappa)\bigr)\zeta_1(2\pi py).
\]
It remains to bound the $r=1$ sum with multiplier
$1-\vartheta_1(p/\kappa)$. For fixed $\kappa$ and either sign, the
off-diagonal contribution in \eqref{rect} is $o(1)$ by \eqref{sixsix}.
By \eqref{eq:gsq} with $U=(2\kappa)^{-1}$, the diagonal contribution is at most
\[
 C_{Y_1}\left(\frac1T\sum_{n\le2\kappa T}
              |\widetilde{\lambda}_f(n)|^2\right)^2
 \ll_{Y_1}\kappa(1+|\log\kappa|)^2 .
\]
By the triangle inequality, we obtain
\[
 \limsup_{T\to\infty}\|f-2\Re S_\kappa\|_4
 \ll_{Y_1}\kappa^{1/4}(1+|\log\kappa|)^{1/2}.
\]
By \eqref{pair:truncation} and Section~\ref{sec:cusp},
$\limsup_{T\to\infty}(\|f\|_4+\|2\Re S_\kappa\|_4)\ll1$
for small $\kappa$. By H\"older's inequality, we have
\begin{equation}\label{pair:fourth}
 \left|\int_{\mathcal C} g_1(z)\big(U(z)^4-V(z)^4\big)\dnu(z)\right|
 \le \|g_1\|_\infty\|U-V\|_4(\|U\|_4+\|V\|_4)^3 .
\end{equation}
We may thus work with $2\Re S_\kappa$ for fixed $\kappa$.

\subsection{Separation of directions}

Let $\mathcal Y$ be the union of $[3/8,Y_1]$
and the supports in $y$ of the majorants used above. For
$y\in\mathcal Y$, we have
\[
 \supp\vartheta_\kappa(\cdot,y)\subset
 J_\kappa:=\left[\kappa,\frac{1-\kappa}{2\pi\inf\mathcal Y}\right].
\]
Divide $J_\kappa$ into intervals of lengths between $\eta/2$ and
$\eta$, with $\eta>0$ sufficiently small. On each interval choose
a smooth weight $w$, $0\le w\le1$, supported at distance at least
$\eta^3$ from the endpoints and equal to one at distance at
least $2\eta^3$ from them. Extend $w$ by zero.

Let $\alpha$ index the pairs consisting of a sign $\sigma_{\alpha}$ and
an interval with weight $w_{\alpha}$. Denote by $S_{\alpha}(z)$ the sum in
\eqref{amp:b} for that sign with amplitude
$b_{\alpha}(p,y)=a_{\sigma_{\alpha}}(p,y)w_{\alpha}(p)$. We claim that
\begin{equation}\label{pair:pieces}
 \limsup_{T\to\infty}\|S_{\alpha}\|_4^4\ll_\kappa\eta^2,\qquad
 \limsup_{T\to\infty}\left\|S_\kappa-\sum_{\alpha} S_{\alpha}\right\|_4^4
     \ll_\kappa\eta^4 .
\end{equation}

Let $S_{\sigma,w}$ be the sum in \eqref{amp:b} for one sign $\sigma$
with a smooth multiplier $w(p)$, $|w|\le1$. Let $E\subset J_\kappa$
be a finite union of closed intervals containing the support of
$\vartheta_\kappa(\cdot,y)w$ for every $y\in\mathcal Y$. Since
\[
 \vartheta_\kappa(p,y)w(p)=\sum_{r\ge4\kappa}
       \vartheta_1(p/\kappa)w(p)\zeta_r(2\pi py),\qquad \zeta_r\ge0,
\]
each summand is supported in $E$. For fixed $r,Y$, we insert the
multiplier $\vartheta_1(p/\kappa)w(p)$ in \eqref{rect}. The off-diagonal
terms contribute $o(1)$ by \eqref{sixsix}. For the diagonal terms,
we use $r\ge4\kappa$ and $N=T/Y$ to obtain
\[
 \frac{2}{N^2}\int_\RR \omega(s)
    \left(\sum_n|c_n(s)\vartheta_1(n/(T\kappa))w(n/T)|^2\right)^2\dd s
 \ll_{\kappa,Y_1}
 \left(\frac1T\sum_{n/T\in E}|\widetilde{\lambda}_f(n)|^2\right)^2
 =\mu_{0,T}(E)^2.
\]
Summing the $L^4$ norms over the $O_{\kappa,Y_1}(1)$ pairs
$(r,Y)$, we obtain
\[
 \|S_{\sigma,w}\|_4^4\le C_{\kappa,Y_1}\mu_{0,T}(E)^2+o(1).
\]
The derivatives of $w$ enter only in the $o(1)$ term.
Since $\mu_{0,T}$ is positive and $\partial E$ is finite, we have
by \eqref{weak}
\[
 \limsup_{T\to\infty}\|S_{\sigma,w}\|_4^4
 \ll_{\kappa,Y_1}\lim_{T\to\infty}\mu_{0,T}(E)^2
 =\frac{36}{\pi^4}|E|^2.
\]
For $w=w_{\alpha}$, the corresponding interval has length at most
$\eta$ and serves as $E$. For $w=1-\sum_{\sigma_{\alpha}=\sigma}w_{\alpha}$,
we use the closed $2\eta^3$-neighborhood of the endpoints
in $J_\kappa$.
There are $O_{\kappa,Y_1}(\eta^{-1})$ endpoints, so
$|E|\ll_{\kappa,Y_1}\eta^2$. This proves \eqref{pair:pieces}.
The choice $w=1$, $E=J_\kappa$ also shows that
$\limsup_{T\to\infty}\|S_\kappa\|_4\ll_{\kappa,Y_1}1$.

By \eqref{pair:fourth} and the second estimate in \eqref{pair:pieces}, we obtain
\[
 \limsup_{T\to\infty}
 \left|\int_{\mathcal C}g_1(z)\left\{\bigl(2\Re S_\kappa(x,y)\bigr)^4-
        \left(\sum_{\alpha}\big(S_{\alpha}(z)+\overline{S_{\alpha}(z)}\big)\right)^4\right\}\dnu(z)\right|
 \ll_{\kappa,g_1}\eta .
\]
For the terms involving only one index, the first estimate in \eqref{pair:pieces} gives
\[
 \limsup_{T\to\infty}\sum_{\alpha}
 \left|\int_{\mathcal C}g_1(z)\big(S_{\alpha}(z)+\overline{S_{\alpha}(z)}\big)^4\dnu(z)\right|
 \le 16\|g_1\|_\infty\sum_{\alpha}\limsup_{T\to\infty}\|S_{\alpha}\|_4^4
 \ll_{\kappa,g_1}\eta .
\]

We first treat weights of the form $g_1(x+iy)=e(kx)g_2(y)$
with $k\in\mathbb Z$ and $g_2$ smooth and supported in $[3/8,Y_1]$.
We shall pass to general smooth weights by uniform approximation
after evaluating the limit for each $k$.

For $p=n/T$, the phase of the $n$th term in $S_{\alpha}$ is
$T\Theta_{\alpha}(x,y,p)$, where $\Theta_{\alpha}(x,y,p)=2\pi px+\sigma_{\alpha}\Phi_y(p)$.
Since $y\frac{\partial \Phi_y}{\partial y}(p)=-G_y(p)$, we have
\[
 y\left(\frac{\partial \Theta_{\alpha}}{\partial x}(x,y,p),
         \frac{\partial \Theta_{\alpha}}{\partial y}(x,y,p)\right)
 =(2\pi py,-\sigma_{\alpha}G_y(p)).
\]
This is a unit vector, and conjugation reverses its direction.
We regard $e(kx)$ as part of the weight. At a stationary point
of the sum of the four phases, the corresponding unit vectors
$u_1,\ldots,u_4$ sum to zero. If
$v=u_1+u_2=-(u_3+u_4)\ne0$, then both $u_1-u_2$ and $u_3-u_4$
are perpendicular to $v$, and
\[
 |u_1-u_2|^2=4-|v|^2=|u_3-u_4|^2.
\]
Since both differences lie on the same line through the origin in $\RR^2$, we have $u_1-u_2=\pm(u_3-u_4)$, so
$\{u_1,u_2\}=\{-u_3,-u_4\}$. If $v=0$, then $u_1=-u_2$ and $u_3=-u_4$.

Since $p>0$, opposite vectors must come from a term and a conjugate
term. Their first coordinates force $p=p'$, and their second coordinates
then force $\sigma_{\alpha}=\sigma_{\beta}$, since $G_y(p)>0$. The supports for
the same sign are disjoint, so $\alpha=\beta$.
Thus in each opposite pair the two factors are conjugates
of one another. Among the mixed products only $|S_{\alpha}|^2|S_{\beta}|^2$
with $\alpha\ne\beta$ can have stationary points.

For a summand of any other mixed product $P(z)$, write $p_r=n_r/T$
with $n_r>0$. Let $\epsilon_r=1$ if the $r$th factor is $S_{\alpha_r}$
and $\epsilon_r=-1$ if it is $\overline{S_{\alpha_r}}$. The total phase
is $T\Theta$, where
\[
 \Theta=\sum_{r=1}^4\epsilon_r\Theta_{\alpha_r}(x,y,p_r).
\]
By compactness of the joint support in $y$
and the four normalized frequencies, we have
\[
 \left|y\frac{\partial\Theta}{\partial x}\right|
 +\left|y\frac{\partial\Theta}{\partial y}\right|
 \gg_{\kappa,\eta}1 .
\]
Integration in $x$ against $e(kx)$ leaves only the terms with
$\frac{\partial\Theta}{\partial x}=-2\pi k/T$. For $T$ sufficiently
large in terms of $\kappa,\eta,k$, we thus have
$\left|y\frac{\partial\Theta}{\partial y}\right|\gg_{\kappa,\eta}1$.
Since $\dnu_y=3\dd(\log y)/(\pi y)$, the amplitude with respect to
$\dd(\log y)$ is
\[
 \frac{3g_2(y)}{\pi y}
 \prod_{\epsilon_r=1}b_{\alpha_r}(p_r,y)
 \prod_{\epsilon_r=-1}\overline{b_{\alpha_r}(p_r,y)}.
\]
We integrate by parts using
\[
 y\frac{\partial}{\partial y}\exp(iT\Theta)
 =iT y\frac{\partial\Theta}{\partial y}\exp(iT\Theta).
\]
This amplitude and the reciprocal of $y\frac{\partial\Theta}{\partial y}$
have bounded derivatives in $\log y$ on the support of the
integrand. There are no boundary terms by compact support.
Three integrations therefore give $O_{\kappa,\eta,g_1}(T^{-3})$
for the integral of each oscillatory term before multiplication
by its coefficients. Each of the four sums carries a factor
$T^{-1/2}$ by \eqref{amp:b}. Summing over the nonstationary products and using
Cauchy's inequality and \eqref{second}, we obtain
\[
 \sum_P\left|\int_{\mathcal C}g_1(z)P(z)\dnu(z)\right|
 \ll_{\kappa,\eta,g_1} T^{-5}
             \left(\sum_{n\ll T}|\widetilde{\lambda}_f(n)|\right)^4
 \ll_{\kappa,\eta,g_1}T^{-1}.
\]

\subsection{The sum over shifts for distinct directions}

For $\alpha\ne\beta$, write the frequencies in
$S_{\alpha},\overline{S_{\alpha}},S_{\beta},\overline{S_{\beta}}$ as $n+h,-n,m+l,-m$,
respectively, with $h,l\in\mathbb Z$. The $x$-integral is
\[
 \int_0^1 e\big((h+l+k)x\big)\dd x=\ind_{l=-h-k}.
\]
For each pair of shifts the sums over $n$ and $m$ separate.
Using the definition of $\mu_{h,T}$ in Section~\ref{sec:micro},
we obtain
\begin{equation}\label{trans}
 \int_{\mathcal C}g_1(z)|S_{\alpha}(z)|^2|S_{\beta}(z)|^2\dnu(z)
 =\sum_{h\in\mathbb Z}\int_0^\infty
    H_{\alpha,h,T}(y)H_{\beta,-h-k,T}(y)g_2(y)\dnu_y,
\end{equation}
where for each $\alpha$ and $h$ we define
\[
 H_{\alpha,h,T}(y)=\int_0^\infty
  \exp\big(i\sigma_{\alpha}T(\Phi_y(p+h/T)-\Phi_y(p))\big)
  b_{\alpha}(p+h/T,y)\overline{b_{\alpha}(p,y)}\dd\mu_{h,T}(p).
\]
The integrand is taken to be zero when either amplitude vanishes.

For $p=n/T$ and $p'=m/T$, the phase of the corresponding term is
\[
 \Omega_{h,l}(p,p',y)=\sigma_{\alpha}T\big(\Phi_y(p+h/T)-\Phi_y(p)\big)
           +\sigma_{\beta}T\big(\Phi_y(p'+l/T)-\Phi_y(p')\big).
\]
Let
\[
 A_{\alpha}(p,h,y)=\sigma_{\alpha}\int_0^1
          \frac{\partial G_y}{\partial p}(p+\tau h/T)\dd\tau .
\]
Since $y\frac{\partial\Phi_y}{\partial y}(p)=-G_y(p)$ and $l=-h-k$, we have
\[
 y\frac{\partial\Omega_{h,l}}{\partial y}(p,p',y)
 =-h\big(A_{\alpha}(p,h,y)-A_{\beta}(p',l,y)\big)+kA_{\beta}(p',l,y).
\]
On the support, $v\ge\kappa$ and $2\pi vy\le1-\kappa$ hold
throughout the segments from $p$ to $p+h/T$ and from $p'$ to
$p'+l/T$. Since $y\ge3/8$, we find
\[
 \frac{\partial G_y}{\partial v}(v)=-\frac{(2\pi y)^2v}{G_y(v)}\le-\kappa,\qquad
 \frac{\partial^2G_y}{\partial v^2}(v)=-\frac{(2\pi y)^2}{G_y(v)^3}\le-1 .
\]
If $\sigma_{\alpha}=\sigma_{\beta}$, the two segments lie in distinct
intervals of the partition, each at distance at least $\eta^3$
from the endpoints of its interval. For $v$ on the left segment and
$v'$ on the right segment, we~have
\[
 \frac{\partial G_y}{\partial v}(v)-\frac{\partial G_y}{\partial v}(v')
 \ge v'-v\ge 2\eta^3.
\]
This inequality persists on averaging over the two segments.
If $\sigma_{\alpha}\ne\sigma_{\beta}$, then $A_{\alpha}(p,h,y)$ and $A_{\beta}(p',l,y)$
have opposite signs and absolute values at least $\kappa$. Thus
\[
 |A_{\alpha}(p,h,y)-A_{\beta}(p',l,y)|\ge
 \begin{cases}
  2\eta^3,&\sigma_{\alpha}=\sigma_{\beta},\\
  2\kappa,&\sigma_{\alpha}\ne\sigma_{\beta}.
 \end{cases}
\]
Since $|A_{\beta}(p',l,y)|\ll_\kappa1$, we obtain
\begin{align*}
 \left|y\frac{\partial\Omega_{h,l}}{\partial y}(p,p',y)\right|
 &\ge 2\min\{\eta^3,\kappa\}|h|-|k|\,|A_{\beta}(p',l,y)|\\
 &\ge \min\{\eta^3,\kappa\}|h|
\end{align*}
for $|h|$ sufficiently large in terms of $\kappa,\eta,k$.
Each higher derivative in $\log y$ of order $a$ is
$O_{\kappa,k,a}(1+|h|)$ by differentiation under the integral
defining $A_{\alpha}(p,h,y)$ and $A_{\beta}(p',l,y)$.

For such large $|h|$, the reciprocal of the first derivative and
its first two derivatives in $\log y$ are $O_{\kappa,\eta,k}(|h|^{-1})$.
The amplitude with respect to $\dd(\log y)$ is
\[
 \frac{3g_2(y)}{\pi y}\,
 b_{\alpha}(p+h/T,y)\overline{b_{\alpha}(p,y)}\,
 b_{\beta}(p'+l/T,y)\overline{b_{\beta}(p',y)}.
\]
Its derivatives in $\log y$ are bounded on its support, so two
integrations by parts save a factor of $|h|^{-2}$.
For the finitely many remaining $h$, we take absolute values.
By Cauchy's inequality and \eqref{second}, we have uniformly in $h$
\[
 \sum_{\substack{1\le n\le CT\\1\le n+h\le CT}}
 |\widetilde{\lambda}_f(n)\widetilde{\lambda}_f(n+h)|
 \le\sum_{n\le CT}|\widetilde{\lambda}_f(n)|^2\ll_C T ,
\]
where $C$ depends only on the support. Applying this bound to both
coefficient sums and recalling the factor $T^{-2}$ from the two
measures, we obtain
\[
 \left|\int_0^\infty H_{\alpha,h,T}(y)H_{\beta,-h-k,T}(y)g_2(y)\dnu_y\right|
 \ll_{\kappa,\eta,k,g_2}(1+|h|)^{-2}.
\]

We now let $T\to\infty$ with $h$ fixed. On $\supp b_{\alpha}$,
$p\ge\kappa$ and $2\pi py\le1-\kappa$. For $3/8\le y\le Y_1$ and
$T$ sufficiently large in terms of $h,\kappa,Y_1$, the segment
from $p$ to $p+h/T$ therefore lies in
$\{v\ge\kappa/2:2\pi vy\le1-\kappa/2\}$. By Taylor's formula, we have
uniformly on this support
\begin{samepage}
\[
 T\big(\Phi_y(p+h/T)-\Phi_y(p)\big)
 =h\frac{\partial\Phi_y}{\partial p}(p)+O_\kappa(h^2/T)
\]
and
\[
 b_{\alpha}(p+h/T,y)-b_{\alpha}(p,y)\ll_{\kappa,\eta}|h|/T.
\]
\end{samepage}
The second estimate also holds when $p+h/T$ leaves the support
of $w_{\alpha}$, since we extended $w_{\alpha}$ smoothly by zero.
By Proposition~\ref{prop:weak}, $|\mu_{h,T}|(J_\kappa)\ll_{\kappa,h}1$.
Integrating the two error terms, we obtain uniformly in $y$
\[
 H_{\alpha,h,T}(y)=\int_0^\infty
  \exp\left(i\sigma_{\alpha} h\frac{\partial\Phi_y}{\partial p}(p)\right)
  |b_{\alpha}(p,y)|^2\dd\mu_{h,T}(p)+O_{\kappa,\eta,h}(T^{-1}).
\]
The factor $\gamma_{\sigma_{\alpha},f}$ cancels in $|b_{\alpha}(p,y)|^2$, leaving
a test function independent of $T$. It follows from \eqref{weak} that
\begin{samepage}
\[
 H_{\alpha,h,T}(y)\longrightarrow\ind_{h=0}V_{\alpha}(y),
\]
where
\[
 V_{\alpha}(y)=\frac6{\pi^2}\int_0^\infty|b_{\alpha}(p,y)|^2\dd p
 =\int_0^{1/(2\pi y)}\frac{y\vartheta_\kappa(p,y)^2w_{\alpha}(p)^2}{G_y(p)}\dd p .
\]
\end{samepage}
By the same variation bound, $H_{\alpha,h,T}(y)\ll_{\kappa,h}1$
uniformly for $3/8\le y\le Y_1$. Dominated convergence
in $y$ with $l=-h-k$ fixed now gives
\[
 \lim_{T\to\infty}\int_0^\infty H_{\alpha,h,T}(y)H_{\beta,l,T}(y)g_2(y)\dnu_y
 =\ind_{h=0}\ind_{l=0}\int_0^\infty V_{\alpha}(y)V_{\beta}(y)g_2(y)\dnu_y .
\]
The bound by a constant times $(1+|h|)^{-2}$ for the integral
on the left allows us to sum these limits in \eqref{trans}.
The conditions $h=l=0$ require $k=0$. Since
$\int_0^1e(kx)\dd x=\ind_{k=0}$, we obtain for $\alpha\ne\beta$
\begin{equation}\label{V}
 \lim_{T\to\infty}\int_{\mathcal C} g_1(z)|S_{\alpha}(z)|^2|S_{\beta}(z)|^2\dnu(z)
     =\int_{\mathcal C} g_1(z)V_{\alpha}(y)V_{\beta}(y)\dnu(z).
\end{equation}

\subsection{The main term}

For $\alpha<\beta$, the four factors $S_{\alpha},\overline{S_{\alpha}},S_{\beta},\overline{S_{\beta}}$
occur in $4!=24$ orders. To sum \eqref{V} over $\alpha<\beta$, let
\[
 V_\kappa(y)=2\int_0^{1/(2\pi y)}
                  \frac{y\vartheta_\kappa(p,y)^2}{G_y(p)}\dd p ,
\]
where the factor $2$ accounts for the two signs. For either
sign, $\sum_{\sigma_{\alpha}=\sigma}w_{\alpha}(p)^2\le1$, so that
\[
 0\le\sum_{\alpha} V_{\alpha}(y)\le V_\kappa(y)
 \le 2\int_0^{1/(2\pi y)}\frac{y\dd p}{\sqrt{1-(2\pi py)^2}}
 =\frac1\pi\int_0^1\frac{\dd u}{\sqrt{1-u^2}}=\frac12 .
\]
On $\supp\vartheta_\kappa$ with $3/8\le y\le Y_1$, we have
$p\in J_\kappa$ and $y/G_y(p)\ll_{\kappa,Y_1}1$. Each $w_{\alpha}$
has support of length at most $\eta$, and for either sign
$\sum_{\sigma_{\alpha}=\sigma}w_{\alpha}(p)^2=1$ off the gaps of total length
$O_{\kappa,Y_1}(\eta^2)$. It follows uniformly in $y$ that
\[
 \max_{\alpha} V_{\alpha}(y)\ll_{\kappa,Y_1}\eta,\qquad
 0\le V_\kappa(y)-\sum_{\alpha} V_{\alpha}(y)\ll_{\kappa,Y_1}\eta^2 .
\]
Since $\sum_{\alpha} V_{\alpha}(y)^2\le(\max_{\alpha} V_{\alpha}(y))\sum_{\alpha} V_{\alpha}(y)\ll_{\kappa,Y_1}\eta$, we find
\[
 24\sum_{\alpha<\beta}V_{\alpha}(y)V_{\beta}(y)
 =12\left(\sum_{\alpha} V_{\alpha}(y)\right)^2-12\sum_{\alpha} V_{\alpha}(y)^2
 =12V_\kappa(y)^2+O_{\kappa,Y_1}(\eta).
\]
Summing \eqref{V} over the finitely many pairs for fixed
$\kappa,\eta$ and using \eqref{pair:pieces} and the bound for
the nonstationary terms, we obtain
\[
 \limsup_{T\to\infty}
 \left|\int_{\mathcal C}g_1(z)\bigl(2\Re S_\kappa(x,y)\bigr)^4\dnu(z)
             -12\int_{\mathcal C}g_1(z)V_\kappa(y)^2\dnu(z)\right|
       \ll_{\kappa,g_1}\eta .
\]
Letting $\eta\to0^+$ makes the left-hand side zero.
With $u=2\pi py$, dominated convergence shows that
\[
 V_\kappa(y)=\frac1\pi\int_0^1
 \vartheta_1\left(\frac{u}{2\pi y\kappa}\right)^2
 \vartheta_1\left(\frac{1-u}{\kappa}\right)^2
 \frac{\dd u}{\sqrt{1-u^2}}\longrightarrow\frac12,
 \qquad\text{as } \kappa\to0^+.
\]
Since $V_\kappa(y)\le1/2$, we may let $\kappa\to0^+$
under the $y$-integral. From \eqref{pair:truncation}
and \eqref{pair:fourth} we deduce
\begin{equation}\label{stripres}
 \lim_{T\to\infty}\int_{\mathcal C}g_1(z)f(z)^4\dnu(z)
 =12\left(\frac12\right)^2\int_{\mathcal C}g_1(z)\dnu(z)
 =3\int_{\mathcal C}g_1(z)\dnu(z).
\end{equation}
By linearity, \eqref{stripres} holds for every finite Fourier sum in
$x$ with smooth coefficients supported in $3/8\le y\le Y_1$.
For a smooth $g_1$ with this support, two integrations by parts
give, uniformly in $y$,
\[
 \int_0^1 g_1(x+iy)e(-kx)\dd x\ll_{g_1}(1+|k|)^{-2}.
\]
The error in truncating the Fourier series at $|k|\le K$
is at most $C_{g_1}/K$, uniformly in $y$. By Section~\ref{sec:cusp}, the
resulting error in \eqref{stripres} is at most
\[
 \frac{C_{g_1}}K\int_{y\ge3/8}\big(|f(z)|^4+3\big)\dnu(z)
 \ll_{g_1}\frac1K .
\]
We may therefore let $T\to\infty$ first and then $K\to\infty$.

For continuous $g_1$ supported in $1/2\le y\le Y_1$, choose
a smooth approximation within $\eps$ supported in
$3/8\le y\le2Y_1$. The error in \eqref{stripres} is at most
\[
 \eps\int_{y\ge3/8}(|f(z)|^4+3)\dnu(z)\ll\eps
\]
by Section~\ref{sec:cusp}. A sharp cutoff at any fixed height
$y_0\ge1/2$ is also admissible. Applying \eqref{stripres} to a smooth
majorant of $\ind_{|y-y_0|<\eps}$ of integral $O(\eps)$, we obtain
\[
 \limsup_{T\to\infty}\int_{|y-y_0|<\eps}|f(z)|^4\dnu(z)\ll\eps.
\]
Letting $\eps\to0^+$ removes the smoothing at $y_0$.

\subsection{Unfolding and bounded continuous weights}

To unfold the integral on $\XX$, we use a partition of unity.
Let $0\le\vartheta_2\le1$ be smooth on $(0,\infty)$, vanishing for
$y\le1/2$ and equal to one for $y\ge\sqrt3/2$. Define
\[
 g(z)=\frac{\vartheta_2(y)}
 {\displaystyle\sum_{\gamma\in\Gamma_\infty\backslash\Gamma}
                    \vartheta_2(\Im\gamma z)} .
\]
The denominator is $\Gamma$-invariant and at least one, since
every orbit meets the standard fundamental domain. If a coset
with bottom row $(c,d)$ contributes, we have
\[
 c^2y^2\le |cz+d|^2<2y.
\]
This bounds $c,d$ locally and forces $c=0$ for $y>2$. Thus the
sum is locally finite and $g$ is smooth and periodic in $x$, with
\[
 0\le g(z) \le1,\qquad g(z)=1\quad(y>2),\qquad
 \sum_{\gamma\in\Gamma_\infty\backslash\Gamma}g(\gamma z)=1 .
\]
Unfolding first for $|F|$ and then for $F\in L^1(\XX,\nu)$, we obtain
\begin{equation}\label{strip}
 \int_{\XX}F(z)\dnu(z)
 =\int_{\XX}\sum_{\gamma\in\Gamma_\infty\backslash\Gamma}
       g(\gamma z)F(\gamma z)\dnu(z)
 =\int_{\mathcal C}g(z)F(z)\dnu(z).
\end{equation}

For bounded continuous $\psi$ on $\XX$ and $Y_0\ge2$, choose a smooth
function $0\le\omega_0\le1$ equal to one on $[0,1]$ and zero on $[2,\infty)$.
We unfold by \eqref{strip} and apply \eqref{stripres} with
$g_1(z)=g(z)\omega_0(y/Y_0)\psi(z)$.
Since $g(z)=1$ for $y>Y_0$, we obtain
\[
 \int_\XX\psi(z)\big(|f(z)|^4-3\big)\dnu(z)
 =\int_{y>Y_0}\big(1-\omega_0(y/Y_0)\big)\psi(z)\big(|f(z)|^4-3\big)\dnu(z)
     +o_{\psi,Y_0}(1).
\]
The bound \eqref{tailV:a} implies
\begin{align*}
 \limsup_{T\to\infty}\left|\int_\XX\psi(z)\big(|f(z)|^4-3\big)\dnu(z)\right|
 &\le\|\psi\|_\infty\limsup_{T\to\infty}
        \int_{y>Y_0}(|f(z)|^4+3)\dnu(z)\\
 &\ll \frac{\|\psi\|_\infty}{Y_0}.
\end{align*}
Letting $Y_0\to\infty$ proves Theorem~\ref{goal}.

Finally, let $\psi$ be bounded and Borel measurable with set of
discontinuities $D_\psi$ of $\nu$-measure zero. By linearity,
we may suppose $0\le\psi\le1$. For $E_t=\{z\in\XX:\psi(z)>t\}$,
we have $\partial E_t\subset D_\psi\cup\{z\in\XX:\psi(z)=t\}$.
Since at most countably many level sets have positive measure,
$\nu(\partial E_t)=0$ for almost every $t$. By weak convergence,
$\int_{E_t}|f(z)|^4\dnu(z)\to3\nu(E_t)$ for such $t$.
These integrals are bounded by $3+o(1)$, so by dominated convergence we obtain
\[
 \int_\XX\psi(z)|f(z)|^4\dnu(z)
 =\int_0^1\int_{E_t}|f(z)|^4\dnu(z)\dd t
 \longrightarrow 3\int_0^1\nu(E_t)\dd t
 =3\int_\XX\psi(z)\dnu(z).
\]
Since $D_{\ind_{\mathcal D}}=\partial\mathcal D$, this proves the assertion for Borel sets with $\nu$-null boundary.

\medskip
\noindent\textbf{AI assistance.}
The author used ChatGPT (OpenAI) to check calculations and refine
the exposition. ChatGPT also assisted with the truncated Euler
product argument in Lemma~\ref{lem:primebounds} and with parts of
the proof in Section~\ref{sec:micro}. The author takes full
responsibility for the mathematical correctness of the paper
and the accuracy of its references.

\end{document}